\documentclass[12pt]{article}

\usepackage{amssymb}
\usepackage{epsfig}
\usepackage{amsmath}
\usepackage{amsthm}
\usepackage{subfigure}
\usepackage{url}
\usepackage{color}
\usepackage{graphicx}
\usepackage{makeidx}
\usepackage{relsize}
\usepackage{titlesec}
\usepackage{parskip}
\usepackage{tcolorbox}

\usepackage[margin=1in]{geometry}
\DeclareMathOperator{\transverse}{\cap\kern-7.75pt\top}

\definecolor{titlered}{rgb}{.6,0,0}
\definecolor{titleblue}{rgb}{0,0,0.6}
\definecolor{exerciseblue}{rgb}{0,0,.6}
\definecolor{proofgreen}{rgb}{0.6,0,0}
\definecolor{myblue}{rgb}{0,0,0.7}
\definecolor{mymagenta}{rgb}{0.7,0,0}

\newcommand{\blue}{\color{blue}}

\newcommand{\clos}{\operatorname{clos}}

\newcommand{\diam}{\operatorname{diam}}

\newcommand{\diag}{\operatorname{diag}}

\newcommand{\sign}{\operatorname{sign}}
\newcommand{\re}{\operatorname{re}}
\newcommand{\R}{\Bbb{R}}
\newcommand{\Sp}{\Bbb{S}}

\newcommand{\Hd}{\mathcal{H}}

\newcommand{\myell}{\,\hbox{\vrule height 6pt depth 0pt
\vrule height 0.4pt depth 0pt width 5pt}\,}

\newtheorem{rem}{Remark}[section]

\newtheorem{excse}{Exercise}[section]
\newtheorem{ques}{Question}[section]

\usepackage[bookmarks=true, 
            bookmarksnumbered=false, 
            bookmarksopen=false, 
            colorlinks=true, 
            linkcolor=red]{hyperref}

\begin{document}


\title{\bf {\blue Flows and Maps: A Geometric invitation to Nonlinear Analysis}  
\author{Kevin R. Vixie}
\date{Version 1.0}
}
\maketitle

\newpage

\begin{tcolorbox}
  \textbf{Flows and Maps: A Geometric invitation to Nonlinear Analysis}

  \smallskip
  
  © 2026 by Kevin R. Vixie, is licensed under Creative Commons Attribution-NonCommercial-NoDerivatives 4.0 International.

  \smallskip
  
  To view a copy of this license, visit https://creativecommons.org/licenses/by-nc-nd/4.0/ 
\end{tcolorbox}

\newpage

\small{\tableofcontents}

\newpage

\section{Normal Maps and Flows}

The rich world opened by the action of maps and flows, on sets and
measures in $\R^n$, can be deeply illuminated by the careful study of
two simple examples -- flow of a set along the set of vectors normal
to a smooth, simple closed curve in $\R^2$, and the Gauss map, in
which we map each point on that curve to the unit normal to the curve
at that point. See Figure~\ref{fig:initial-figure}.

In these notes I trace the story that unfolds through that study,
following the generalizations to higher dimensions and the
tools that naturally emerge as important in the quest to
understand. In the course of this study, we will encounter derivatives,
degree theory, mean curvature, Gaussian curvature, tube formulas,
curvature measures, Sard's theorem, as well as the notions of positive
reach and regular level sets.

While the natural structure of the guiding stories (illustrated very
simply in Figure~\ref{fig:initial-figure}), the central technical
tools, and the useful generalizations, is best organized as a graph or
tree with loops (rather than a linear progression), the text is of
course written sequentially. In the next section, I give a less linear
summary of what we will encounter in our explorations, starting with
the simplest examples in order to indicate how things are woven
together and what relates to what. Hopefully, this overview will
enable you, the reader, to know where things go as they are developed
in the following sections.

\begin{rem}
  I will often use the Hausdorff measures $\Hd^k$ even when
  the Lebesgue measures $\mathcal{L}^k$ make sense, because, when
  Lebesgue measure makes sense, the Hausdorff measure and the Lebesgue
  measure are identical.
\end{rem}

\begin{rem}
  These notes are intended to spark an interest in further study of
  the topics exposed, to help the reader begin seeing the connections
  between pieces not always explained in such a way as to make the
  connections clear. I have written an informal exposition that will
  undoubtedly make the more precise souls out there uneasy. The
  solution for them is easy -- look at the references I highlight in
  the last section of the notes and the bibliography. They are all
  less informal.
\end{rem}

\newpage

\section{Two Intertwined Stories}
\label{sec:stories}

We begin our exploration with smooth, closed, non-intersecting curves
in $\R^2$. These curves, which can be seen to be topologically
equivalent to (i.e. continuously equivalent to) circles, will allow us
to explore a small universe of ideas that generalize very naturally to
$n$-$1$-dimensional surfaces in $\R^n$.

\begin{figure}[htp!]
\centering
\includegraphics[width=0.9\textwidth]{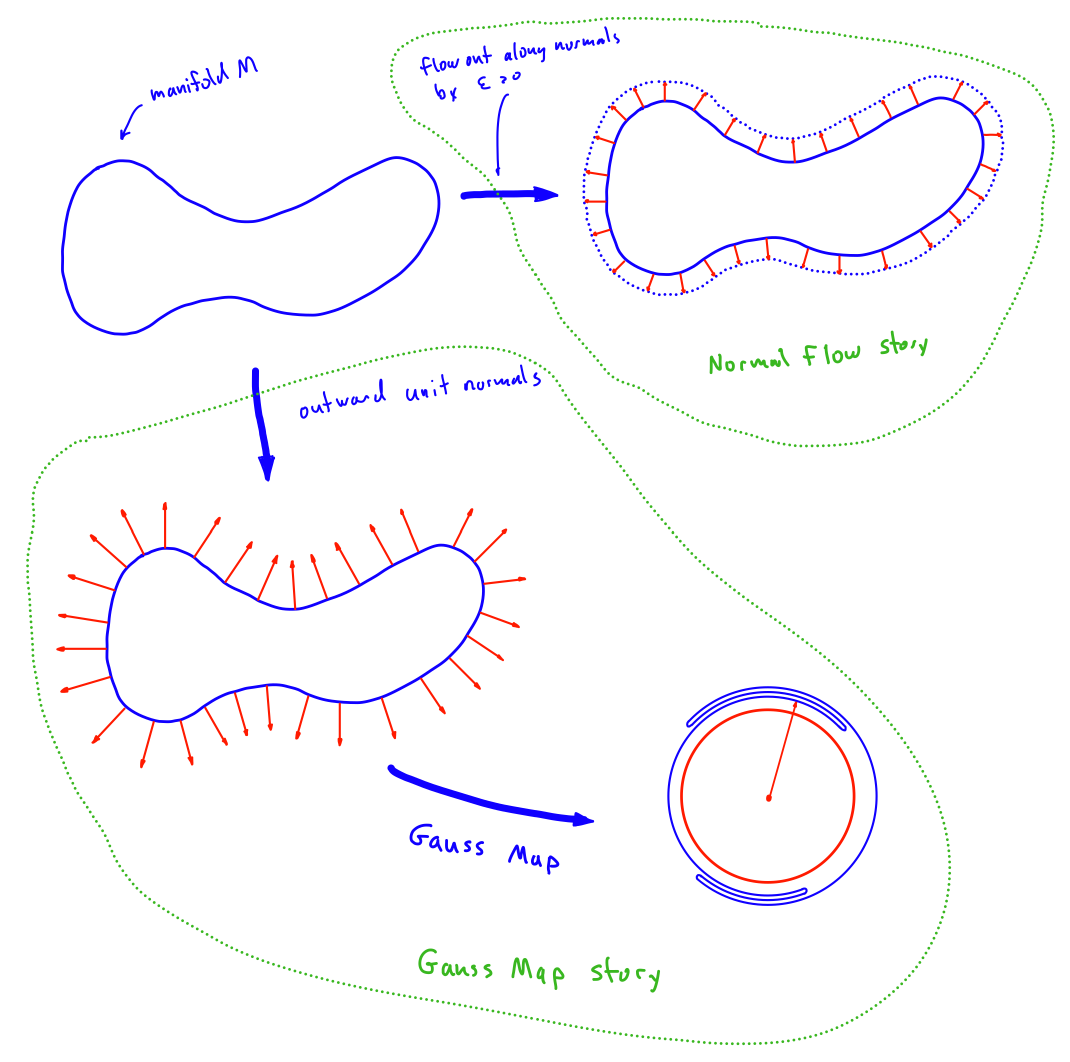} 
\caption{\label{fig:initial-figure} Normal flows and the Gauss map in co-dimension 1.} 
\end{figure}

Now for the curves. Figure~\ref{fig:initial-figure} shows a curve that
is then mapped with one of two mappings - a normal flow, in which it
is pushed out a distance $\epsilon$ along the normal vectors to the
curve and the Gauss map, which maps each point $p$ of the curve to the
outward pointing unit normal vector to the curve at $p$.

\begin{tcolorbox}
  A careful study of these two maps opens a rich set of ideas and
  tools for nonlinear analysis of and on n-1 dimensional submanifolds
  (surfaces) in $\R^n$.  Many of these concepts and tools, are central
  to the study of k-dimensional ``rough'' surfaces called rectifiable
  sets in $\R^n$.
\end{tcolorbox}

\subsection{The Normal Flow of 1-dimensional Sets}
\label{sec:1-d-normal-flow}

Coming back to the closed, non-intersecting curve $M$ (a 1-dimensional
manifold) and to the first story of normal flow, a natural first
question to ask is how the length of the curve changed when we pushed
it out a distance $\epsilon$. To answer this, we first observe that
for a smooth (at least twice differentiable) curve we know that we can
find, at each point $p$ on the curve, a best fitting circle that not
only is tangent to the circle at $p$ but also matches the second order
derivative of the curve.

Let $\gamma:[0,L) \rightarrow M\subset\R^2$ be our unit speed
($|\dot{\gamma}(t)| = 1$ for all $t\in[0,L]$), counterclockwise
parameterization of $M$ (outside is to the right of the forward
direction in the progression around the curve) and notice that in this
case, $\kappa\equiv|\ddot{\gamma}(t)|$ (which we name the
\textit{curvature}) is precisely the rate at which the
tangent vector turns (radians per unit distance) as we move along the
curve.

\begin{tcolorbox}
For any unit speed tangent vector $\gamma(t)$ we have
 \[\frac{ d\;\langle \dot{\gamma}(t),\dot{\gamma}(t)\rangle}{dt} = 0\]
implies \[\langle\dot{\gamma}(t),\ddot{\gamma}(t)\rangle = 0.\]
For a circle of radius $r$, a little bit of thought and a sketch or
two should be sufficient to to convince you that
$\kappa = \frac{2\pi}{2\pi r} = \frac{1}{r}$ and explains why the
center of the osculating circle (circle matching the curve up to
second order) is a distance $\frac{1}{\kappa}$ along the normal in the
\textit{inward} direction.
\end{tcolorbox}  

\begin{figure}[htp!]
  \centering
  \includegraphics[width=0.65\textwidth]{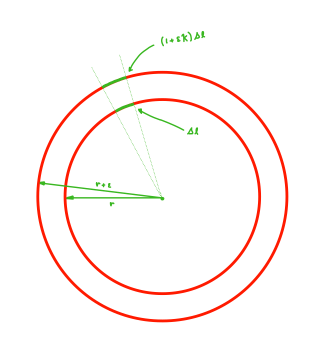}
\caption{\label{fig:curvature-fig-1} Curvature and the length changes under normal flows} 
\end{figure}

\begin{figure}[htp!]
\centering
\includegraphics[width=0.65\textwidth]{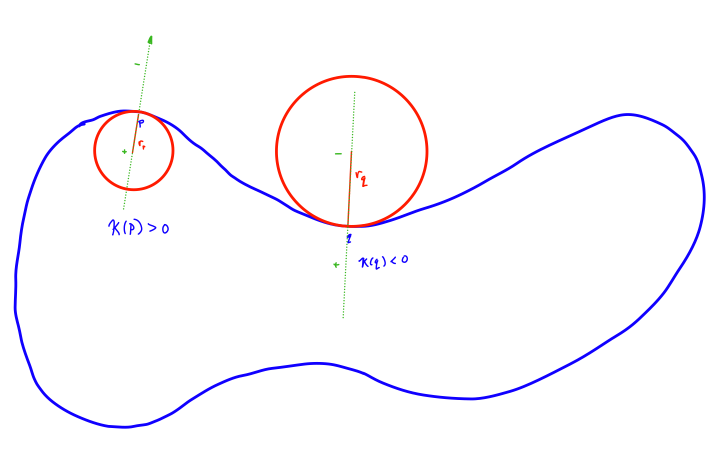} 
\caption{\label{fig:curvature-fig-3} Osculating circles, and positive
  and negative curvatures}
\end{figure}

Now we notice that if we push a piece of a circle of radius $r$ out
along the normals a distance $\epsilon$, its length changes from
$\Delta l$ to
$(\frac{r+\epsilon}{r} )\Delta l = (1+\epsilon\kappa)\Delta l$.
Wherever the osculating circle has its center also along the outward
normal, the curvature is negative since the tangent vector is turning
in the clockwise (as opposed to the counterclockwise) direction at
that point. Accordingly if we push the curve a distance $\epsilon$
towards the center of the osculating circle (which is now in the
outward direction), $\Delta l$ becomes
$(1-\epsilon\frac{1}{r})\Delta l = (1+\epsilon\kappa)\Delta l$. See
Figures~\ref{fig:curvature-fig-1} and \ref{fig:curvature-fig-3} 

Using these factors, we can now easily find the length of the curve after
it has been pushed out along the normal directions a distance $\epsilon$.
Using $N_d(\gamma)$ to denote the piece of curve pushed out a distance d,
we get that
$$ \Hd^1(N_\epsilon(\gamma)) = \int_\gamma (1+\epsilon \kappa(s)) d\Hd^1s$$ 

\begin{figure}[htp!]
\centering
\includegraphics[width=0.65\textwidth]{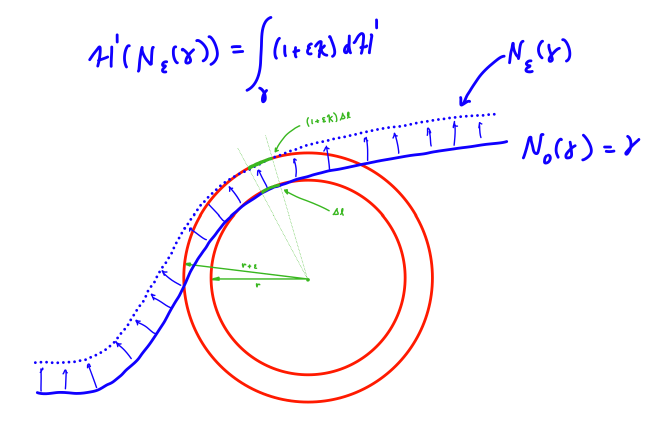} 
\caption{\label{fig:curvature-fig-2} Calculation of changes in length
  using curvatures.}
\end{figure}

See Figure~\ref{fig:curvature-fig-2}.

\begin{tcolorbox}
In summary, we get that the length of the curve $M$, pushed out a distance
$\epsilon$ along the normal lines, is given by a polynomial in $\epsilon$

\begin{eqnarray*}
  \Hd^1(N_\epsilon(M)) & = & \int_\gamma 1 \; d\Hd^1s + \epsilon \int_M  \kappa(s) \; d\Hd^1s\\
                           & = & \Hd^1(M) + \epsilon \; 2\pi   
\end{eqnarray*}

but the last integral is always $2\pi$ for simple closed curves since
it is just a measure of how much we turned and it is clear that we
have made one full rotation (plus, perhaps, a bunch of wild back and
forths) as we go around the circle.
\end{tcolorbox}

\begin{rem}[Positive reach] We assume $M$, the $1$-dimensional set we are
  flowing out, has \textit{positive reach}. At each point of $M$, we
  have an outward directed normal line. Normal lines may intersect. If
  there is a distance $R_M>0$ such that if we are closer to M than
  $R_M$, there is no intersection of normal lines, we say that the reach
  of $M$ is at least $R_M$. The important implication is that the flow
  along the normal lines is well behaved up until an intersection. So,
  when the set has positive outward reach, we know that the
  calculation outlined above is valid.
\end{rem}

\subsection{Normal flow $N_{\epsilon}$ in more than one dimension}
\label{sec:normal-higher-dimensional}

At any point $p$ on an $n-1$ dimensional surface in $\R^n$, we may
choose orthogonal coordinates $\{e_i\}_{i=1}^{n}$ for $\R^n$ so that
$p = 0$, the surface satisfies
\[ x_n = \sum_{i=1}^{n-1} a_i x_i^2, \]
and the outward normal vector is $(0,0,...,0,1)$.

With this choice of coordinates, we get that this implies that the
curvatures in each of the $n-1$ directions are given by
$\kappa_i = -2a_i$ for $i = 1,...,n-1$ so that
\[ x_n = \sum_{i=1}^{n-1} -\frac{\kappa_i}{2} x_i^2. \]

The important thing to note (either by careful geometric observation
or calculation) is that the derivative of the normal vector field in
the directions of $\{e_i\}_{i=1}^{n-1}$ has the property that
\[\left\langle \frac{dN}{de_i}, e_j\right\rangle = \kappa_i\delta_i^j
  \text{ or, equivalently } \frac{dN}{de_i} = \kappa_i e_i\]
It also means that the derivative of the normal map, which sends a
point to the the point plus $\epsilon$ times the normal
\[N_{\epsilon}:x\rightarrow x + \epsilon N_x,\]
is given by
\begin{eqnarray*}
  D_xN_{\epsilon} &=& I_{n-1} + \epsilon \diag (\kappa_1,\kappa_2,...,\kappa_{n-1})\\
                  &=&  \left[
\begin{array}[htp!]{llll}
 1 & 0 & \cdots & 0\\
 0 & 1 & \cdots & 0\\
  \vdots & \vdots & & \vdots \\
 0 & 0 & \cdots & 1
\end{array}
                  \right] +   \epsilon \left[
\begin{array}[htp!]{llll}
 \kappa_1 & 0 & \cdots & 0\\
 0 & \kappa_2 & \cdots & 0\\
  \vdots & \vdots & & \vdots \\
 0 & 0 & \cdots & \kappa_{n-1}
\end{array}
\right]\\
                  & = & \left[
\begin{array}[htp!]{llll}
 1+ \epsilon\kappa_1 & 0 & \cdots & 0\\
 0 & 1+\epsilon\kappa_2 & \cdots & 0\\
  \vdots & \vdots & & \vdots \\
 0 & 0 & \cdots & 1+\epsilon\kappa_{n-1}
\end{array}
\right]
\end{eqnarray*}

\bigskip

\begin{figure}[htp!]
  \centering
  \includegraphics[width=0.65\textwidth]{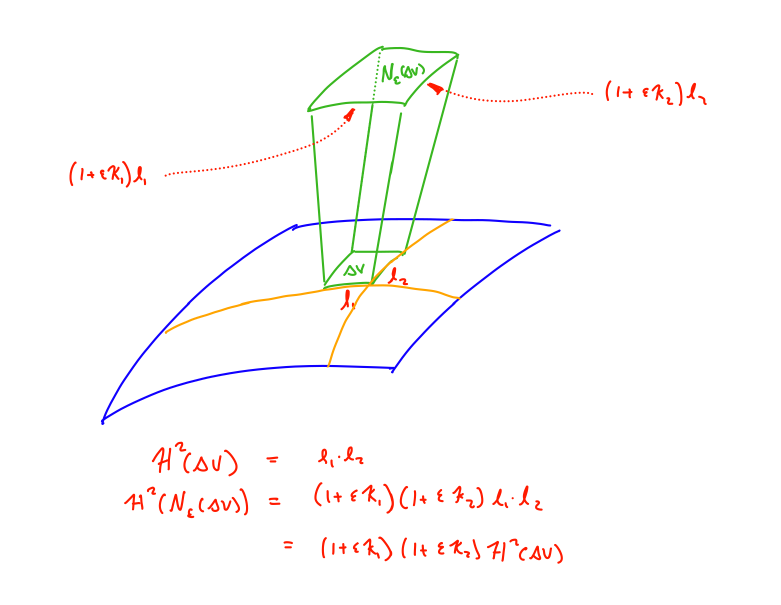}
  \caption{\label{fig:normal-flow-determinent-fig-1} Using the
    principal curvature directions as a basis, the expansion of the
    area is given by the product of the dilation in each direction.}
\end{figure}

\begin{tcolorbox}
  We conclude that the determinant of the derivative of $N_{\epsilon}$ is given by
  \[ \det(DN_{\epsilon}) = \Pi_{i=1}^{n-1} (1+\epsilon \kappa_i) \]
  See Figure~\ref{fig:normal-flow-determinent-fig-1} for the case in
  which $n=3$.
\end{tcolorbox}

\subsection{Gauss Map $G$ for 1-dimensional manifolds}
\label{sec:gauss-in-1-dim}

The Gauss map sends a point on a co-dimension 1 submanifold of $\R^2$
to the outward normal vector at that point (here we are thinking of
simple closed curves dividing the plane into two regions, one bounded,
the other - the outside - unbounded).

In one dimension the determinant of that map is simply the curvature
at that point. This can be seen by observing that the rate at which
the tangent vector turns is the same rate at which the normal vector
is turning. Moving $\Delta l$ along the curve, causes the angle of the
tangent vector (and the normal vector) to change by $\Delta
\theta$. As the length of the piece of curve goes to zero, the ratio
$\frac{\Delta \theta}{\Delta l}$ approaches that ratio for motion on
the osculating circle. Supposing that the radius of the osculating
circle is r, we have that this ratio is
$\frac{2\pi}{2\pi r} = \frac{1}{r} = \kappa$, the curvature of the
circle. 

\begin{figure}[htp!]
\centering
\includegraphics[width=0.65\textwidth]{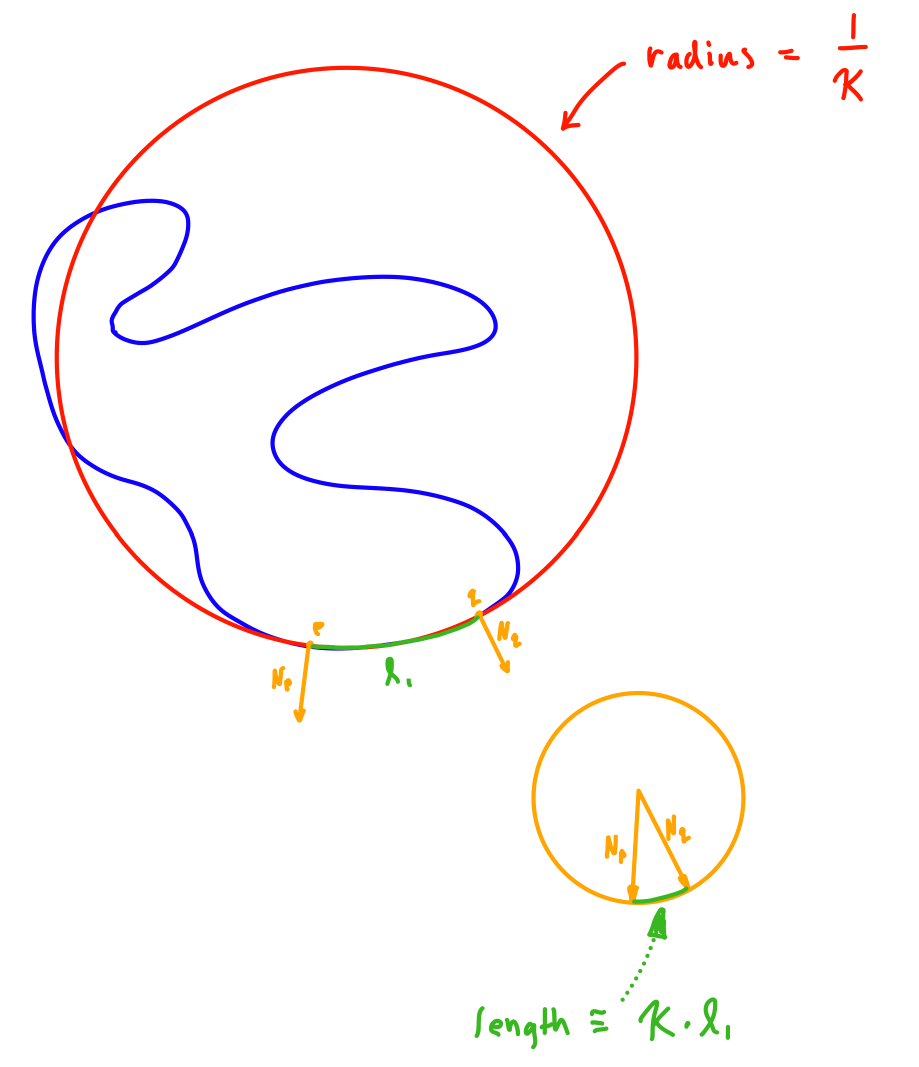} 
\caption{\label{fig:Gauss-map-determinant-fig-1} The determinant of
  the Gauss map for a 1-dimensional curve is simply the curvature of
  the curve. The normals, shown in yellow are mapped to the unit
  circle (also shown in yellow).}
\end{figure}

\begin{tcolorbox}
  We conclude for Gauss map $G:M\rightarrow \mathcal{S}^1$, $\det(DG)$ is given by
\[ \det(DG) = \kappa   \]
See Figure~\ref{fig:Gauss-map-determinant-fig-1}.
\end{tcolorbox}

\subsection{Gauss Map for higher dimensional manifolds}
\label{sec:gauss-in-n-dim}

In higher dimensions, we may, as we did in the normal flow, find the
local coordinates defined by the orthogonal principal curvature
directions. In the case, supposing that the surface is $n-1$-dimensional
in $\R^n$, the determinant of the normal map is simply the product of
the determinants of the one dimensional maps in each of the principal
directions, i.e. $\Pi_{i=1}^{n-1} \kappa_i$ which is the Gauss curvature
of the surface.

\begin{tcolorbox} In Summary: Suppose that $M$ is an n-1 dimensional
  manifold in $\R^n$. Then the determinant of the derivative of the
  Gauss map $G:M\rightarrow\mathcal{S}^{n-1}$ is given by
  \[ \det(DG) = \Pi_{i=1}^{n-1} \kappa_i. \] This is also known as the
  Gauss curvature.
\end{tcolorbox}

\begin{figure}[htp!]
\centering
\includegraphics[width=0.65\textwidth]{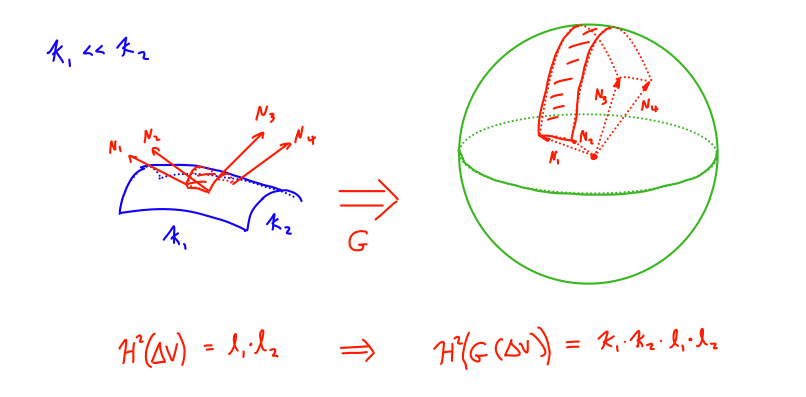} 
\caption{\label{fig:Gauss-map-determinant-fig-2} An example in $\R^3$
  illustrating the fact that the determinant of the Gauss map is the
  product of the curvatures. In each of the orthogonal directions, we
  use the 1-dimensional intuition to get the size of the arc we get on
  the unit sphere. (Here, the normal vectors are shown in red and the
  unit 2-dimensional sphere is shown in green.)}
\end{figure}

\begin{rem}[Shape Operator]
  If you know what the shape operator is ...
  \[ S(v) \equiv \frac{dN_x}{dv} \text{ for } v\in T_xM, \text{ where } N_x
    \text{ is the normal vector at } x\] ... you of course already know the
  derivative of the Gauss map, because
  \[ DG = S.\] Given coordinates on $M$ giving a basis
  $\{e_i\}_{i=1}^{n-1}$ for $T_xM$, we get that the matrix $[s_{i,j}]$
  for $S$ at $x$ is given by $s_{i,j} = \langle S(e_i), e_j \rangle$.
\end{rem}

\subsection{Up Next ...}
\label{sec:deriv-intro}

To move ahead in our mission to let the normal flow and the Gauss map
illuminate all sorts of pieces of nonlinear analysis, we take a closer
look at the derivative.

\newpage

\section{The Derivative Path}

\subsection{Finding the Right Definition}
\label{sec:right-derivative}

We begin at the beginning, with the usual first definition of derivative that everyone sees
first
\[ f'(x) \equiv \lim_{h\rightarrow 0} \frac{f(x+h) - f(x)}{h}.\] which
is valid for functions from $\R$ to $\R$. Let's transform this into
something equivalent but much more convenient.  Here each line is
equivalent to every other line. The last line is the convenient
expression we are looking for.
\begin{eqnarray*}
  f'(x) & \equiv & \lim_{h\rightarrow 0} \frac{f(x+h) - f(x)}{h}\\
  f'(x) & = & \frac{f(x+h) - f(x)}{h} + k(h) \text{ where }\lim_{h\rightarrow 0} k(h) = 0\\
  (f'(x))h & = & f(x+h) - f(x) + h(k(h)) \\
  f(x+h) - f(x) & = & (f'(x))h  + g(h) \text{ where } g(h) \equiv -h(k(h)) \text{ and }\lim_{h\rightarrow 0} \frac{|g(h)|}{|h|} = 0
\end{eqnarray*}

\subsection{Understanding the Right Definition}
\label{sec:understand-right}

Now, recall that every linear function from $\R$ to $\R$ is of the
form $L_a:h \rightarrow ah$ for some real number $a$. Also, any
function $g(h)$ that satisfies
$\lim_{h\rightarrow 0} \frac{|g(h)|}{|h|} = 0$ is said to be ``in
little $o$ of $h$'' and is written $g(h) \sim o(h)$ or $g(h) \in o(h)$

Looking closely at the last line
\[  f(x+h) - f(x) =  (f'(x))h  + g(h)\]
where $g(h)\in o(h)$ we see that this is
saying that $f$ is differentiable if and only if
\[ f(x+h) - f(x) = L_a(h) + g(h)\]
for some real number $a$ and some
function $g(h)\in o(h)$ and that when this is true, the derivative is
the map $L_{f'(x)}$. In other words, a map is differentiable at $x$ if
and only if it is well approximated by a linear map at $x$.

\begin{figure}[htp!]
\centering
\includegraphics[width=0.65\textwidth]{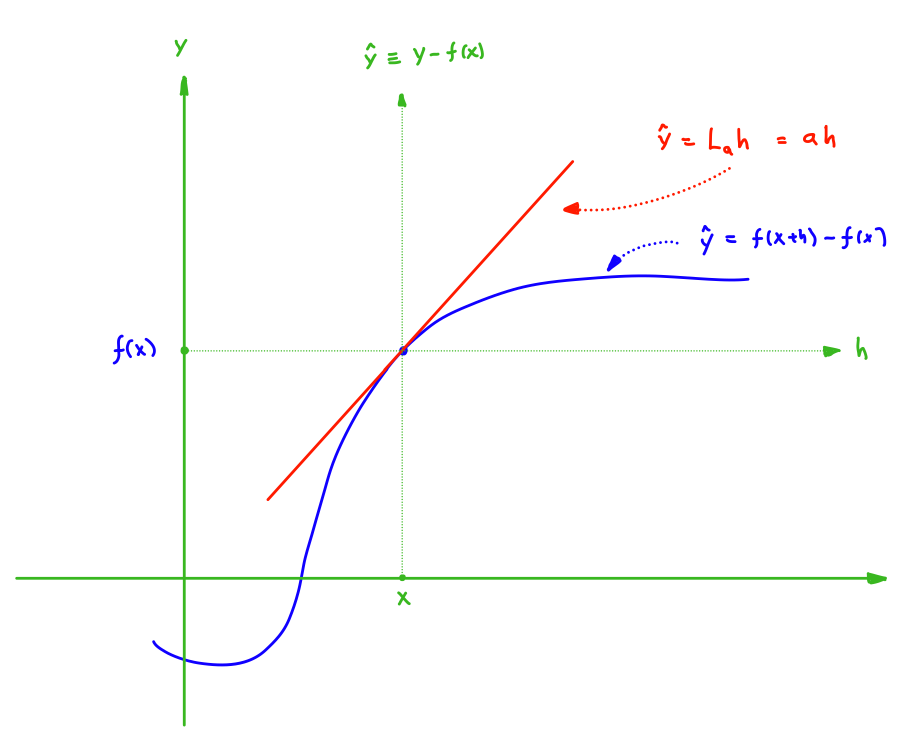} 
\caption{\label{fig:derivatve-fig-2} Illustration of the linear approximation of functions from $\R$ to $\R$.} 
\end{figure}

\begin{tcolorbox}

  \textbf{Derivatives Done Right: 1-dimensional Case}

  \bigskip
  
\{$f:\R\rightarrow\R$ is differentiable at $x$\} $\;\;\;\Leftrightarrow\;\;\;$ \{$f$ is
  well approximated by a linear function at $x$.\}
  
  \bigskip

 More precisely, $f$ is differentiable if and only if
  \[f(x+h) - f(x) = L_{a}(h) + g(h)\] where  $L_{a}(h) \equiv ah$ for some real $a$ and
  $g(h)\in o(h)$. We define $f'(x) \equiv a$. See Figure~\ref{fig:derivatve-fig-2}.
\end{tcolorbox}

This definition is the right one, because now it is clear that as long as $f:X\rightarrow Y$ where $X$ and $Y$ are vector spaces with norms, we can define the derivative at $x\in X$ to be (if it exists!) the linear approximation to $f$ at $x$.

\begin{tcolorbox}
  \textbf{Derivatives in Vector Spaces}

  \bigskip
  
  Suppose $f:X\rightarrow Y$, where $X$ and $Y$ are normed linear
  (i.e. vector) spaces, with norms $|\cdot|_X$ and $|\cdot|_Y$,
  respectively. Then we say that $f$ is differentiable at $x\in X$ if
  there is a linear map $A_x:X\rightarrow Y$ and a function
  $g:X\rightarrow Y$ with
  $\lim_{|h|\rightarrow 0}\frac{|g(h)|_Y}{|h|_X} =  0$
  (i.e. $g(h) \in o(h)$) such that
  \[f(x+h) - f(x) = A_x(h) + g(h).\] The linear map $A_x$ that makes
  this true is the derivative. We usually denote $A_x$ by either
  $D_xf$ or $d_xf$, though sometimes we suppress the $x$ to get $Df$
  or $df$.
\end{tcolorbox}

\subsection{The $D_xf$ vs. $\det(D_xf)$}
\label{sec:deriv-determinant}

\begin{rem}
  The derivative of $f:\R\rightarrow\R$ is the map
  $L_{f'(x)}:h\rightarrow (f'(x))h$, not(!) the number $f'(x)$, which
  is the slope. 
\end{rem}

\begin{figure}[htp!]
  \centering
  \includegraphics[width=0.65\textwidth]{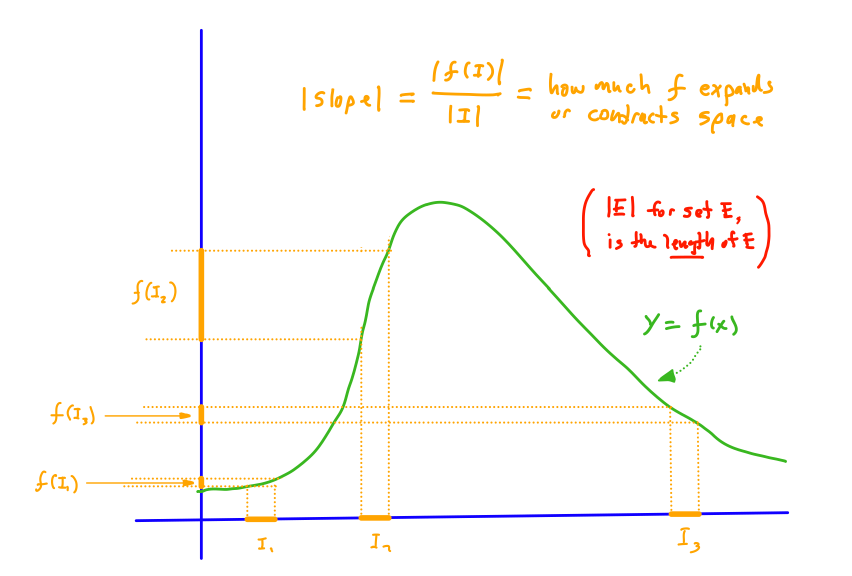}
  \caption{\label{fig:slope-scale-fig} The slope tells us by what
    fraction the length of a set changes.}
\end{figure}

\begin{figure}[htp!]
  \centering
  \includegraphics[width=0.65\textwidth]{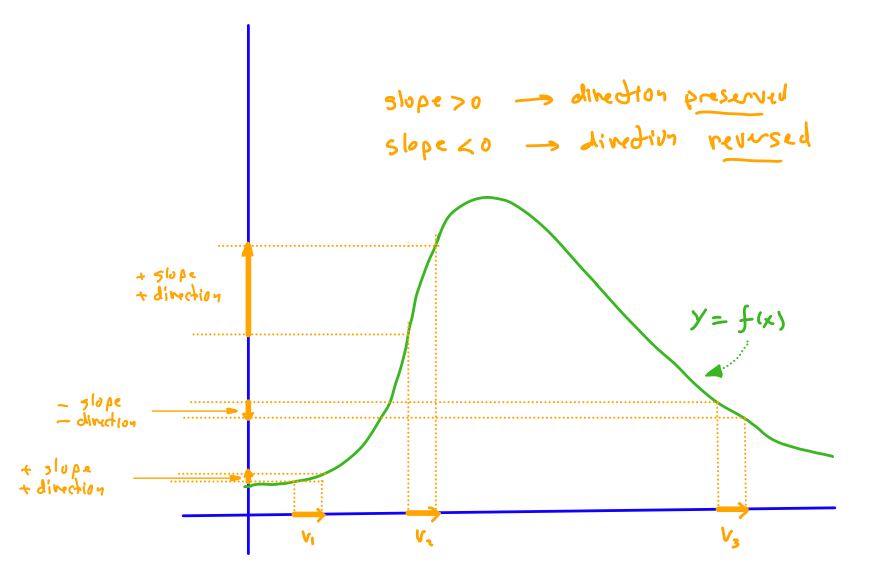}
  \caption{\label{fig:slope-sign-fig} The sign of the slope tells us when the map
    reverses direction (i.e. orientation).}
\end{figure}

So,
\begin{ques}
  If the slope is not the derivative, what is it?
\end{ques}
To see this, we look more closely at what the slope is in the
1-dimensional case.  In Figures~\ref{fig:slope-scale-fig} -
\ref{fig:slope-sign-fig} we illustrate that the slope gives us both
(1) the magnitude of the local change in length under the mapping and
(2) the change in direction or orientation of the pieces of the domain
that are getting mapped to the range.

\begin{figure}[htp!]
\centering
\includegraphics[width=0.95\textwidth]{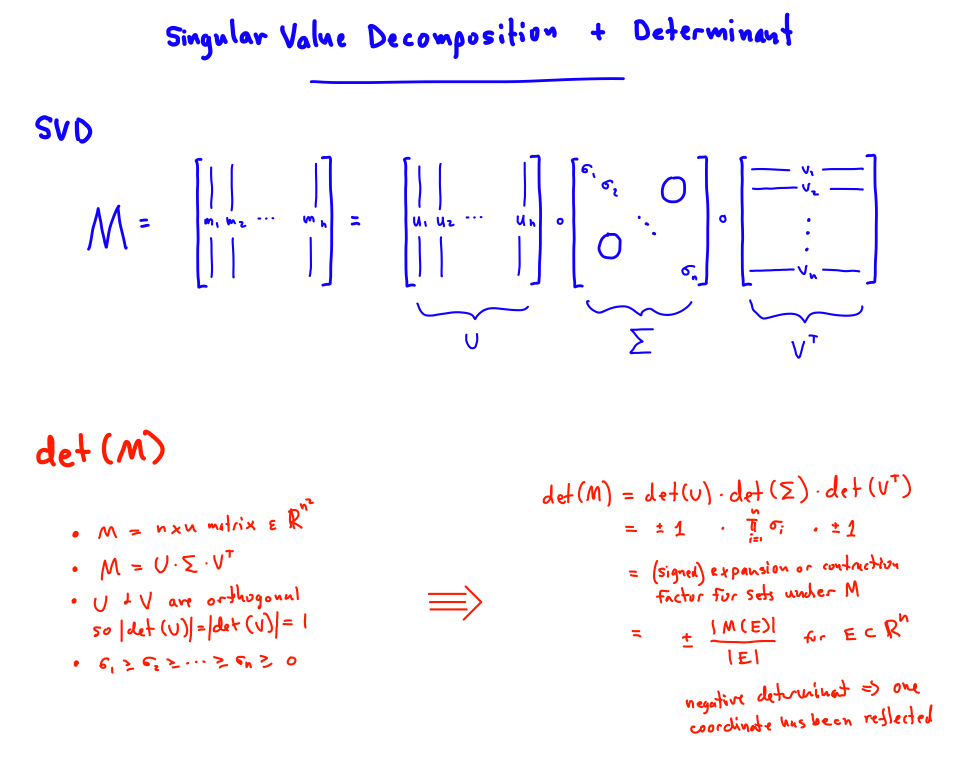} 
\caption{\label{fig:svd-fig-n-by-n} The determinant of a matrix tells
  us about how the linear map scales volume and whether or not it
  (locally) reverses the orientation of the space as it maps it to the
  range.}
\end{figure}

To move back to the case of $f:\R^n\rightarrow\R^n$ with $n >
1$, recall the singular value decomposition (SVD) for an $n\times n$
matrix (see Figure~\ref{fig:svd-fig-n-by-n}).
Using the facts that
\begin{itemize}
\item the determinant of a product of matrices is the product of the
  determinants of those matrices,
\item the determinant of an Orthogonal matrix is 1 or -1,
\item the determinant of a matrix and its transpose are the same,
\item and a diagonal matrix scales volume by the product
of the diagonal entries, i.e. the determinant of the diagonal matrix,
\end{itemize} we see that,
\begin{tcolorbox}

\textbf{The Determinant $\det(D_xf)$ gives Local Scaling and Orientation Changes}

\bigskip
  
When $n>1$, the number that, like the slope, gives us (1) the scaling
of volume and (2) whether or not the orientation is preserved or
reversed, is the \textit{determinant of the derivative matrix},
$\det(D_xf)$.
\end{tcolorbox}

\begin{rem}
  Of course, even when $n=1$ this is the case because the determinant
  of an $1\times 1$ matrix is just the single scalar defining that
  matrix, which in our case, is the slope!
\end{rem}

\subsection{Plumbing the Depths of  $\int_a^b f' = f(b) - f(a)$}
\label{sec:revisit-fnd-thm}

\begin{figure}[htp!]
\centering
\includegraphics[width=0.85\textwidth]{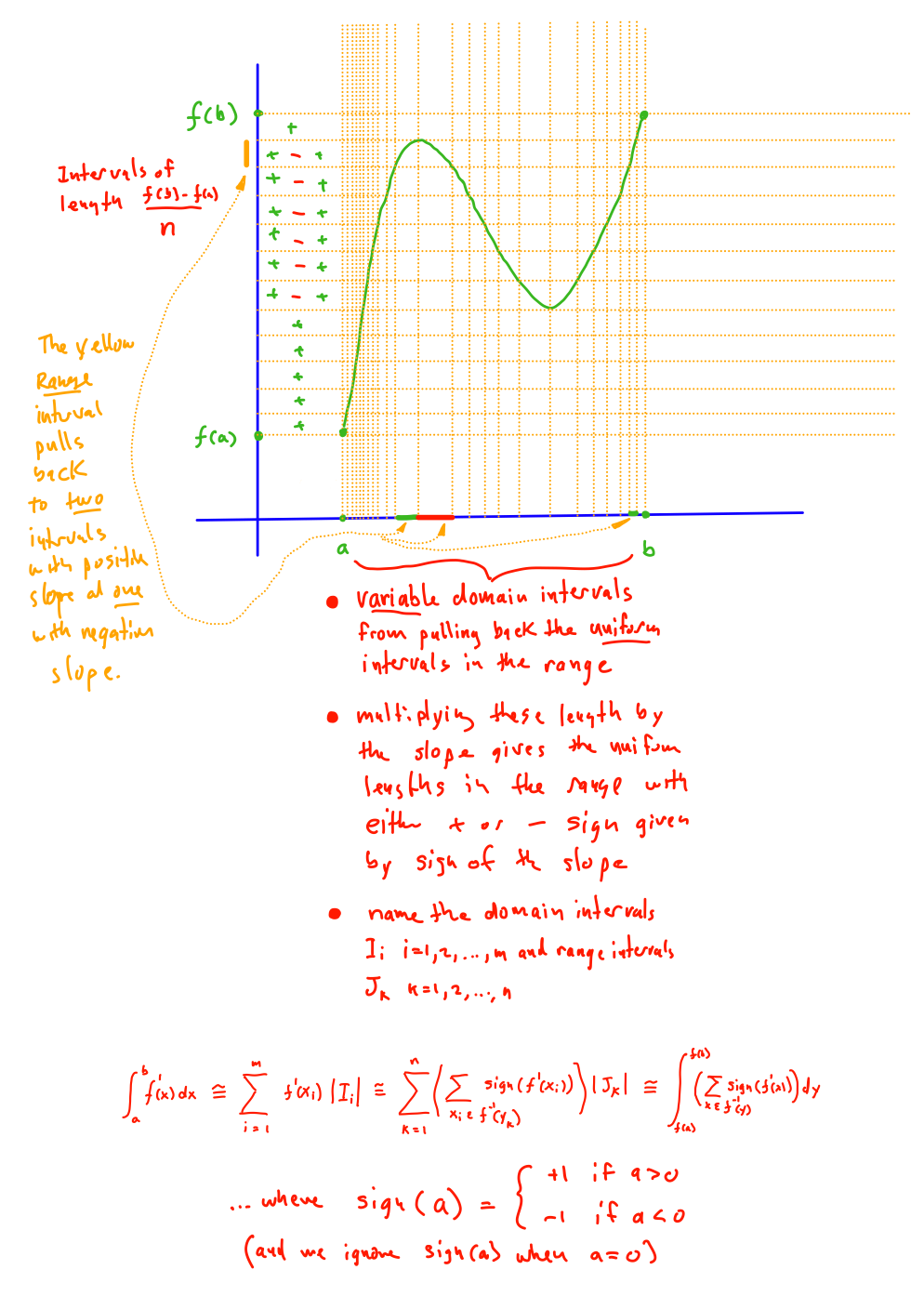} 
\caption{\label{fig:slope-deg-fig-1} A different take on integration
  of the slope. The integral of the determinant of a map $f$ (which in
  the 1-dim case is the slope) over a set $\Omega$ is the same as the
  integral over $f(\Omega)$ of the \{sum of the signs of the derivative
  determinants on $f^{-1}(y)$ for $y \in f(\Omega)$\}. This
  will be important in the Gauss Map story!}
\end{figure}

While, when $n>1$, you may be immediately
ready to rewrite the left hand side of the following expression (that makes sense when $n=1$)
\[\int_a^b f' = f(b) - f(a)\]
as $\int_\Omega \det(D_xf) dx$ for some $\Omega\subset\R^n$, the right
hand side is probably more challenging. To get a sense for what we
might do, we look at the $n=1$ case in detail. At this point
please study Figure~\ref{fig:slope-deg-fig-1} very carefully.

Once you understand the figure, it should be pretty clear
that what we want for the higher dimensional versions of
\[\int_a^b f' = f(b) - f(a)\]
is
\[ \int_\Omega \det(D_xf) dx = \int_{f(\Omega)} \left( \sum_{x\in
      f^{-1}(y)} \sign(\det(D_xf)) \right) dy \]

\begin{rem}[Stokes Theorem]
  For those of you who know what forms and exterior derivatives are,
  you may already know that there is a completely different
  generalization of $\int_a^b f' = f(b) - f(a)$ called Stokes
  theorem. In $\R^n$, for any $n-1$-form $\omega$ and (nice enough)
  set $E$ with boundary $\partial E$, we get
  $\int_{\partial E} \omega = \int_E d\omega$. (It turns out that
  $\int_a^b f' = f(b) - f(a)$ is just stokes theorem for a
  $0$-dimensional form (i.e. a function) $f$ and set $E = [a,b]$, in
  $\R$.)
\end{rem}

\subsection{Arriving at Two Versions of the Area formula}
\label{sec:two-area-formulas}

So, we have arrived at
\begin{tcolorbox}
  \textbf{Alternate Version of the Area formula}

  \bigskip
  
  \[ \int_\Omega \det(D_xf) dx = \int_{f(\Omega)} \left( \sum_{x\in
      f^{-1}(y)} \sign(\det(D_xf)) \right) dy \]
where $\Omega\in\R^n$ and $f:\R^n\rightarrow\R^n$ is differentiable everywhere (actually, all we really need is that $f$ is Lipschitz, but that is a longer story)
\end{tcolorbox}
Going back to the figure for the one dimensional case for help, see if you can convince yourself that
\begin{tcolorbox}
  \textbf{The Original Area formula in the case of $f:\R^n\rightarrow\R^n$}

  \bigskip
  
  \[ \int_\Omega |\det(D_xf)| dx = \int_{f(\Omega)} \Hd^0(f^{-1}(y))
    dy \] where $\Hd^0(E)$, the $0$-dimensional Hausdorff measure of
  $E$, is the number of points in $E$, $\Omega\in\R^n$ and
  $f:\R^n\rightarrow\R^n$ is differentiable everywhere. (Though again,
  all we need is that $f$ is Lipschitz!)
\end{tcolorbox}

\subsection{Next Stories to Follow}
\label{sec:next-stories-from-deriv}

At this point there are two branches to follow forward, as well as the
ability to now answer questions in the Normal Flow and Gauss Map
sagas. The first branch forward is motivated by the question, Why
exactly we can ignore the fact that the $\sign$ was not defined when
its argument was zero and won't this cause a problem for the
``Alternate Version of the Area formula''? This will lead to a degree
theory exploration and generalization to $n$-manifolds. The next branch
forward asks, What happens for the ``Original Area formula'' in the
case of $f:\R^n\rightarrow\R^m$ when $n > m$, $n < m$, and
$f$ is merely Lipschitz? This leads to a more general version of
the area formula as well as the co-area formula.
\begin{tcolorbox}
\textbf{Where To Go from Here}
At this point there are four tasks or explorations we can move ahead with. Here they are,
very succinctly.
\begin{description}
\item[Branch Forward] Degree Theory 
\item[Branch Forward] General Area and Co-area Formulas 
\item[Gauss Map Saga]   Integrating the Gaussian Curvature 
\item[Normal Flow Saga] Evolving the Volume
\end{description}
\end{tcolorbox}

\newpage

\section{Degree Theory}
\label{sec:degree-theory}

\subsection{A Motivating Exercise}
\label{sec:motivate-exercise}

\begin{figure}[htp!]
\centering
\includegraphics[width=0.45\textwidth]{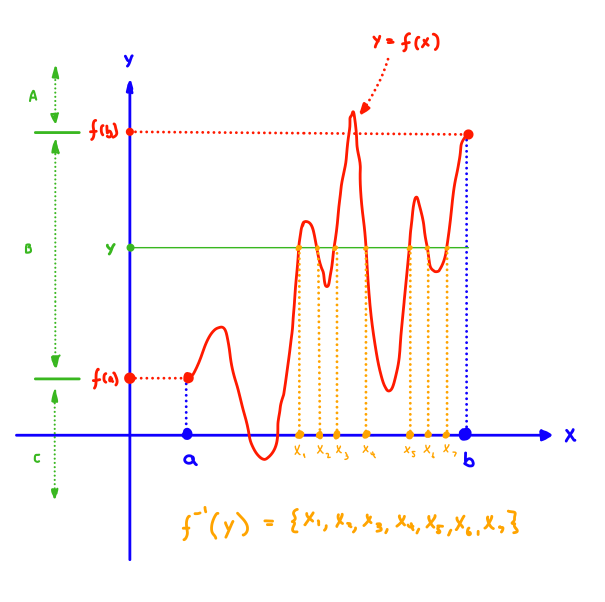} 
\caption{\label{fig:degree-fig-1} To begin to explore degree theory,
  we consider the relatively simple, yet informative example of maps
  from $\R$ to $\R$.}
\end{figure}

\begin{figure}[htp!]
\centering
\includegraphics[width=0.55\textwidth]{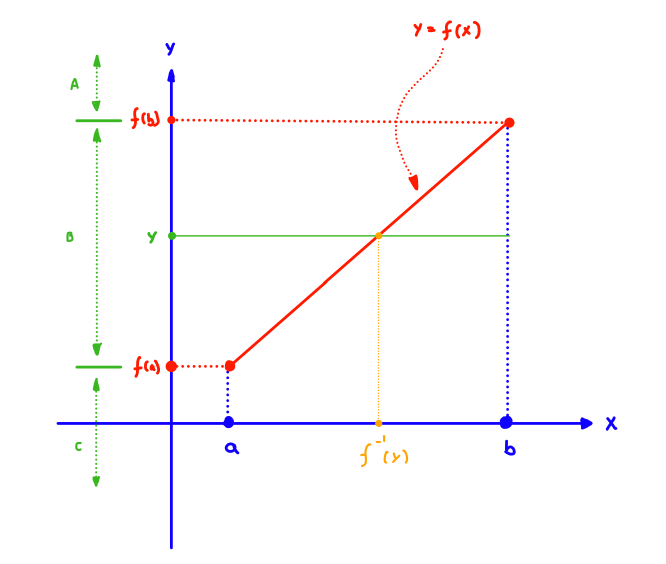} 
\caption{\label{fig:degree-fig-2} Different function than the function
  in Figure~\ref{fig:degree-fig-1}, but with the same values $f(a)$
  and $f(b)$}
\end{figure}

Suppose that $f$ is the function shown in
Figure~\ref{fig:degree-fig-1}. What happens to
\[ \sum_{x\in f^{-1}(y)} \sign(f'(x))\] as you smoothly deform $f$ and
avoid $y$'s where the graph has a zero derivative?  Can you deform the
function in Figure~\ref{fig:degree-fig-1} enough to get the function
in Figure~\ref{fig:degree-fig-2} without changing that sum? Can you
find any smooth deformation at all of $f$ that results in a different
value for that sum? (Again, with the assumption that $f'(x) \neq 0$
for all $x\in f^{-1}(y)$)

\begin{rem}
  This section will perhaps require a bit more thinking and doodling
  on paper than the previous sections since there are both more
  detailed proofs and appeals to geometric intuition that for some
  readers, is just beginning to form. Anyway, patience and taking time
  to think and visualize will probably help you push through.
\end{rem}

\subsection{Topologies and Equivalence}
\label{sec:topology}

Now we take a closer look at the somewhat mysterious
\[ \sum_{x\in f^{-1}(y)} \sign(\det(D_xf)) \] that we have encountered
several times now. It turns out that this is a topological invariant
that is not changed by smooth homotopies. \footnote{While we will
  (mostly) focus on smooth maps, a deeper look (that we will give
  references to) extends this quantity to continuous maps (though it
  is not obvious how to do that from this expression!)}

\textbf{What do I mean by the phrase ``not changed by smooth homotopies''?}

Beginning at the beginning, recall that one simple definition of
continuity is that $f:\R^1\rightarrow\R^1$ is continuous if you can
draw the graph on two dimensional graph paper without lifting the
pencil. This definition is intuitively appealing and can easily be
turned into the usual $\epsilon-\delta$
definition\footnote{$f:\R^1\rightarrow\R^1$ is continuous at $x$ if,
  for any $\epsilon > 0$, there is a $\delta > 0$ such that
  $|y-x|<\delta$ implies $|f(y)-f(x)| < \epsilon$. If $f$ is
  continuous at all $x$ in the domain, we simply say that $f$ is a
  continuous function.}, but there is a very general definition that
is also very simple.

This definition assumes only that you are considering maps between
topological spaces.  A topological space $T$, is a space in which you
have a class of subsets $\mathcal{T}$ of $T$ called ``open''
sets. This $\mathcal{T}$ is called the \textit{topology} for $T$. Any
collection of subsets $\mathcal{T}$ of $T$ containing (1) the empty
set, (2) the whole space, (3) arbitrary unions of sets in
$\mathcal{T}$ and (4) finite intersections of sets in $\mathcal{T}$,
is a topology.  Now, finally we can get to that very general
definition of continuity.

\begin{tcolorbox}

  \textbf{Continuity and Open Sets}
  
  A map from one topological space to another, $f:T\rightarrow \tilde{T}$,
  is continuous if,
  \[ \tilde{O}\subset\tilde{T} \text{ is open } \Rightarrow
    f^{-1}(\tilde{O}) \subset T \text{ is open}\] In other words, the
  inverse image of open sets are open.
\end{tcolorbox}

If a mapping $f$ between spaces $T$ and $\tilde{T}$ is (1) invertible
(i.e. one to one and onto) and (b) both the map $f$ and its inverse
$f^{-1}$ are continuous, then we have a one to one correspondence
between open sets. It follows that anything that can be defined in
terms of open sets is preserved by $f$. For example, because
connectedness is defined in terms of open sets, both $f$ and $f^{-1}$
map connected sets to connected sets.  We call such a map a
\textit{homeomorphism}. Any property or quantity that is preserved by
homeomorphisms is called a \textbf{topological invariant}.

There is also a notion of equivalence between maps $f$ and $g$
called \textbf{homotopy equivalence}.  We will define it for maps that map
$\Omega\subset\R^n$ into $\R^n$.

\begin{tcolorbox}
\textbf{Homotopic Equivalence for Maps}

If $h:\Omega\times [0,1] \rightarrow \R^n$ is continuous
and $h(x,0) = f(x)$ and $h(x,1) = g(x)$, we say that $f$ and $g$
are \textit{homotopically equivalent}.

\bigskip
In other words, $f$ can be continuously deformed into $g$.
\end{tcolorbox}
Notice that we are not assuming invertibility of $h$ (or $f$ and $g$) and
the objects of comparison are maps, not spaces.

We have finally arrived at the notion of invariance that we become
involved with as we look for a deeper understanding of the quantity 
\[ \deg(f,\Omega,y) \equiv \sum_{x\in f^{-1}(y)} \sign(\det(D_xf)) \]
where $f:\Omega\subset\R^n\rightarrow\R^n$.
\begin{tcolorbox}
  \textbf{Looking Ahead - $\deg(f,\Omega,y)$ is a Homotopy Invariant!}

  \bigskip
  
  As we will soon see, $\deg(f,\Omega,y)$ is invariant under homotopies -- if
  f and g are homotopically equivalent\footnote{It is also necessary
    to use the extension of the quantity (called the degree of the map
    at y) to all of $\R^n$ and to disallow homotopies such that
    $y\in h(\partial\Omega, t)$ for some $t\in [0,1]$}, then
\[  \deg(f,\Omega,y) =  \deg(g,\Omega,y).\]
\end{tcolorbox}

\begin{rem}[Metric Spaces]
The zoo of topological spaces is enormous, containing all manner of
wild beasts. To tame this a bit, we focus on a narrower collection of
topological spaces called metric spaces. A metric space is a
topological space, $M$, with a distance (a \textit{metric}) $\rho$,
where, for $x,y \in M$, $\rho(x,y)$ is the distance from $x$ and
$y$. This metric is used to generate the topology -- in $M$, a subset
$O$ is open if and only if, for any $x\in O$, there is an
$\epsilon > 0$ so that $B(x,\epsilon)\subset O$ where
$B(x,\epsilon) \equiv \{y\in M \; | \;\rho(x,y) < \epsilon \}$.
These spaces include a rich variety of spaces ranging from $\R^n$ with
the usual Euclidean metric (or any other vector space norm) to Hilbert
spaces and Banach spaces.
\end{rem}

\subsection{Degree Theory in 1 Dimension}
\label{sec:degree-dim-1}

\begin{figure}[htp!]
\centering
\includegraphics[width=0.45\textwidth]{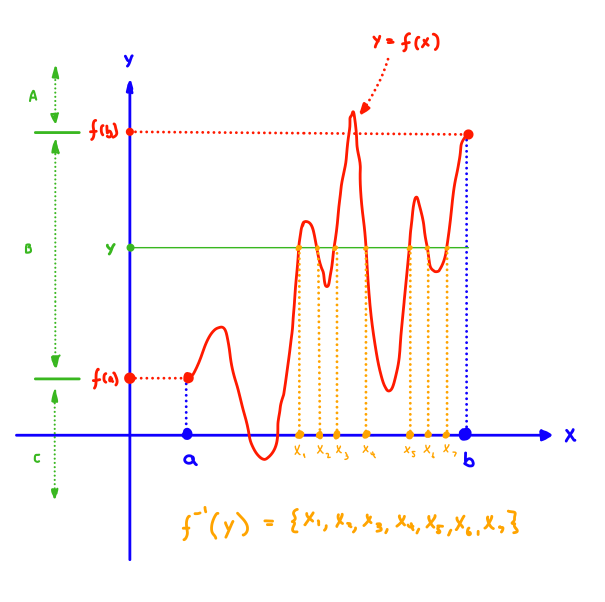} 
\caption{\label{fig:degree-fig-1-again} Computing the degree, $\deg(f,[a,b],y)$.}
\end{figure}

Returning now to the motivating exercise above for functions
$f:[a,b]\subset\R\rightarrow\R$, we will now take a much closer look at
the calculation of the degree, $\deg(f,[a,b],y)$,
using the function shown in Figure~\ref{fig:degree-fig-1-again}.
It is probably clear to you now that there are two important
questions we have not addressed and they are,

\begin{tcolorbox}
  \textbf{Technical Questions inspired The Definition of Degree of a Map}

  \bigskip
  
\begin{description}
\item[Question 1] How big is the set of $y$'s such that
  $f'(x)=0$ for some $x\in f^{-1}(y)$
  \bigskip
\item[Question 2] Is the sum $\sum_{x\in f^{-1}(y)} \sign(f'(x))$ always a finite sum?
\end{description}  
\end{tcolorbox}

Answering these (and the answer to (1) is very small and (2) is yes!)
will free us to ask and answer the homotopy invariance question that
was anticipated at the end of the last subsection.

To proceed with answering the Question 1, we need to define what a regular value is.

\begin{tcolorbox}

\textbf{Regular Values}

\bigskip
  
We define $\mathcal{R}_f$ to be the set of values $y$ such that
$x\in f^{-1}(y) \Rightarrow f'(x) \neq 0$. The $y\in\mathcal{R}_f$ are
referred to as \textit{regular values} of $f$.  
\end{tcolorbox}
We now answer to Question 1 by proving a special case of Sard's theorem.

\subsubsection{Sard's Theorem for Maps from $\R$ to $\R$}
\label{sec:sard-1}

In order to show

\begin{tcolorbox}
  \textbf{Sard's Theorem for $f:[a,b]\subset\R\rightarrow\R$}

  \bigskip
  
  If $f:\Omega\subset\R\rightarrow\R$ is differentiable everywhere,
  then $\Hd^1(f([a,b])\setminus \mathcal{R}_f) = 0$ 
\end{tcolorbox}

\begin{figure}[htp!]
\centering
\includegraphics[width=0.65\textwidth]{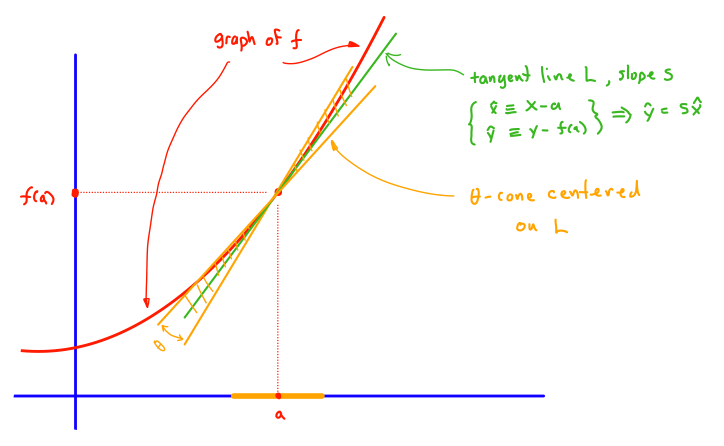} 
\caption{\label{fig:cone-property-fig} The cone property: If $f$ is
  differentiable at $a$ and $\theta> 0$, we can choose $\delta$ small
  enough that $I_{\delta} = [a-\delta,a+\delta]$ is mapped into $\theta$-cone
  centered on $L$, the tangent line at $a$.}
\end{figure}

We will use the cone property for derivatives. This is illustrated in
Figure~\ref{fig:cone-property-fig}. The facts in the figure are straightforward consequences of the fact that, if $f$ is differentiable at a, then
\[[f(a+h) - f(a)] - f'(a)h = k(h)h \;\;\text{ where } \lim_{|h|\rightarrow 0} k(h) = 0.\]

\textbf{Proof of Sard's Theorem in 1 dimension}

\begin{enumerate}
\item Define $W_f \equiv \{x\in [a,b] | f'(x) = 0\}$.
\item We will prove Sard's theorem by proving that $\Hd^1(f(W_f)) = 0$.
\item  To do that we use the cone
property to cover $W_f$ with intervals that shrink as much as we like
when mapped to the range.
\item\label{sard-dim-1-shrink} Since the derivative is $0$ at each
  point in $W_f$, the cone property implies that for any $\alpha > 0$,
  we can choose a $\theta$ such that the aspect ratio of the cone is
  $\alpha$ and consequently, the symmetric intervals $I_{\delta}$ that
  map completely inside the cone, satisfy
\[  \frac{\Hd^1(f(I_\delta))}{\Hd^1(I_\delta)} < \alpha. \]
See Figure~\ref{fig:cone-property-horizontal-fig}.
\begin{figure}[htp!]
\centering
\includegraphics[width=0.65\textwidth]{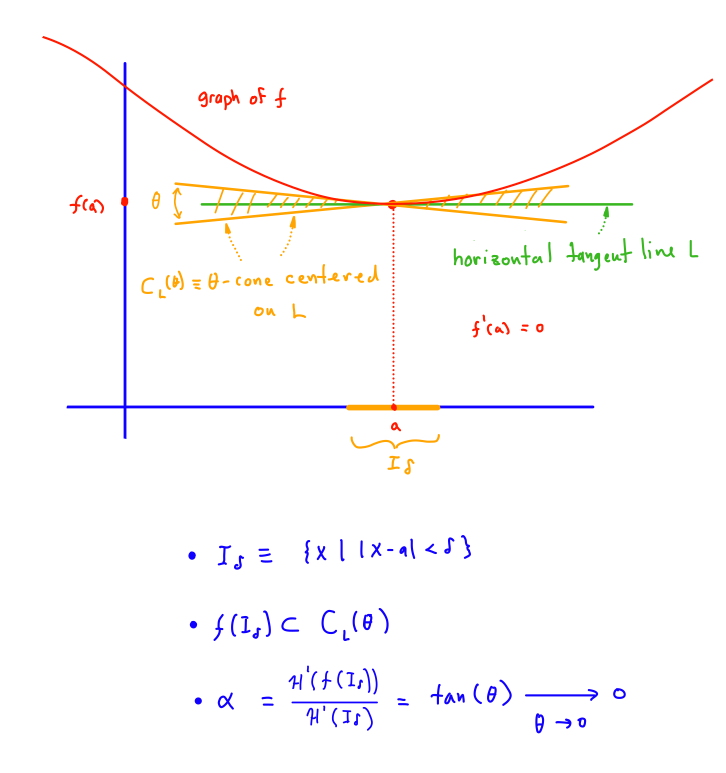} 
\caption{\label{fig:cone-property-horizontal-fig} Arbitrarily thin, horizontal cones imply as much shrinkage as you like!}
\end{figure}
\item Use the previous step to find symmetric intervals
  $I_{\delta_x} = [x-\delta_x,x+\delta_x]$, $\delta_x < 1$, for every
  point in $x\in W_f$, small enough that the cone with aspect ratio
  $\alpha$ contains the image of $I_{5\delta_x}$ and consequently, we
  have
  \[ \frac{\Hd^1(f(I_{5\delta_x}))}{\Hd^1(I_{5\delta_x})} < \alpha.\]
  The collection $\mathcal(C)_f \equiv I_{\delta_x}$'s is a
  covering of $W_f$.
\item Now we use Vitali's covering Lemma for $\R^1$
  \begin{tcolorbox}

 \textbf{Vitali's covering Lemma for $\R^1$}

 \bigskip
    
  Let $\mathcal{C}$ be a family of intervals in $\R$ such that
  \[\sup_{I\in\mathcal{C}}\left(\diam(I)\right) < \infty.\] Then there is a
  countable subcollection
  $\mathcal{I} \equiv \{I_i\}_{i=1}^{N} \subset \mathcal{C}$,
  $N \leq \infty$ such that

  \bigskip
  
  \begin{enumerate}
  \item $I_i \cap I_j = \emptyset$ when $i \neq j$ and
  \item $\cup_{I\in\mathcal{C}} I \subset \cup_{I\in\mathcal{I}} \; 5I$
  \end{enumerate}
where $5I$ is the interval with the same center as $I$, but $5$ times the diameter. (I recommend Evans and Gariepy's proof of Vitali in the first chapter of their wonderful book~\cite{evans-2025-1}. You can also read the proof in the first chapter of Stein's book~\cite{stein-1970-1} which is also very highly recommended and should be in the library of everyone working in the proximity of the intersection of analysis and geometry.)
\end{tcolorbox} 
\item So, because we have a uniformly bounded collection of intervals
  $\mathcal{C}_f$ which cover $W_f$, we can apply Vitali to get
  $\mathcal{I}_f = \{I_{\delta_{x_i}}\}_{i=1}^N$, $N\leq \infty$
  such that
  \begin{enumerate}
  \item   $ I_{\delta_{x_i}}\cap I_{\delta_{x_j}} = \emptyset$ for $i \neq j$ and
  \item $W_f \subset \cup_{I\in\mathcal{C}_f} I \subset \cup_{i=1}^N I_{5\delta_{x_i}}$
  \end{enumerate}
\item Calculating, we get that
  \begin{eqnarray*}
    \Hd^1(f(W_f)) & \leq & \sum_{i=1}^N \Hd^1(f(I_{5\delta_{x_i}}))\\
                  & \leq & \alpha \sum_{i=1}^N \Hd^1(I_{5\delta_{x_i}})\\
                  &  =   & \alpha 5 \sum_{i=1}^N \Hd^1(I_{\delta_{x_i}})\\
                  & \leq & \alpha 5 \Hd^1([a,b])
  \end{eqnarray*}
  and because $\alpha$ is arbitrary, we get that $\Hd^1(f(W_f)) = 0$.
\end{enumerate}


\subsubsection{The Sum in question is finite for $y\in \mathcal{R}_f$}
\label{sec:finite-sums}

\textbf{Step 1: the Cone Property implies elements of $f^{-1}(y)$ are
  isolated if $y\in\mathcal{R}_f$}

\begin{enumerate}
\item Suppose that $x\in f^{-1}(y)$.
\item If $f'(x)$ is not zero, there there is a cone centered on the
  tangent line and on the point $(x,f(x))$ (i.e. $(x,y)$), that is
  skinny enough that the only place the cone intersects the horizontal
  line defined by the value $y$, is at the point $(x,y)$.
\item Because we know that for some perhaps tiny interval centered at
  $x$, the entire graph is in the cone, it says that there are no
  other solutions to $f(x) = y$ in that interval.
\item Thus, when $y$ is a regular value, every $x\in f^{-1}(y)$ is an
  isolated point of the set $f^{-1}(y)$.
\end{enumerate}

\textbf{Step 2: Compactness + Step 1 gives us our result}

\begin{enumerate}
\item Suppose that $y$ is a regular value and that
$f^{-1}(y) \subset \Omega$ is an infinite set.
\item Because $\Omega$ is
compact there must be a point $x^*\in\Omega$ and an infinite sequence
$\{x_i\}_{i=1}^\infty\subset f^{-1}(y)$ such that
$\lim_{i\rightarrow\infty} x_i = x^*$.
\item 
  But $f$ is continuous, so the
fact that $f(x_i) = y$ for all $i$ implies that $f(x^*) = y$.
\item We conclude that $x^*\in f^{-1}(y)$ and $x^*$ is clearly not
  isolated, which is impossible.
\end{enumerate}

\subsubsection{Homotopies that do not move $\partial[a,b]$ leave the degree invariant}
\label{sec:1-d-homotop-invariance}

Now we return to the question of what happens to the the degree
$\deg(f,[a,b],y)$ when we deform f smoothly without changing the
values of the function at $a$ and $b$ (i.e. we do not disturb where
the boundary of $[a,b]$ gets mapped!).

\begin{enumerate}
\item If $f(a) < f(b)$ and $y < f(a)$, we know that every time the
  curve crosses $y$ downwards it must next cross it moving upwards, so
  the sum of signs (i.e. $\deg(f,[a,b],y)$) has to be $0$ for
  $y < f(a)$
\item Very similar arguments yield the conclusions that for $f(a) < y < f(b)$,
  $\deg(f,[a,b],y) = 1$ and for $f(b) < y$, $\deg(f,[a,b],y) = 0$
\item If $f(a) > f(b)$ then for $f(b) < y < f(a)$,
  $\deg(f,[a,b],y) = -1$
\item If we have $\Omega\subset\R$ that is more complicated - for
  example $[a,b]\cup[c,d]$ with $a<b<c<d$, we can get more complicated
  answers for $\deg(f,\Omega,y)$, but the invariance of the degree for
  homotopies that fix the boundaries of $\Omega$ should seem pretty
  clear at this point.
\item For any $y \in f(W_f) \cap \{\R\setminus f(\partial\Omega)\}$,
  we define $\deg(f,\Omega,y)$ to be $\deg(f,\Omega,\hat{y})$ for any
  $ \hat{y}\in B(y,\epsilon)\cap\mathcal{R}_f$, where $\epsilon$ is
  chosen small enough that
  $B(y,\epsilon)\cap f(\partial\Omega) = \emptyset$. This implicitly
  uses the fact that the degree is constant in the connected
  components of $\R\setminus f(\partial\Omega)$.
\end{enumerate}

This ends the quasi-rigorous outline of the proof of homotopy invariance
of $\deg(f,\Omega,y)$ for differentiable $f:\Omega\subset\R\rightarrow\R$
and $y\not\in f(\partial\Omega)$.

\subsection{Degree Theory in Higher Dimensions}
\label{sec:degree-dim-n}

As in the $1$-dimensional, we define a \textit{regular value} of a map
$f:\Omega\subset\R^n\rightarrow\R^n$, $n > 1$ to be a point
$y\in f(\Omega)$ such that $\det(D_xf) \neq 0$ for all
$x\in f^{-1}(y)$. 

\subsubsection{Sard's Theorem for Maps from
  $f:\Omega\subset\R^n\rightarrow\R^n$, $n > 1$}
\label{sec:sard-n}

In the case of $f:\Omega\subset\R^n\rightarrow\R^n$ we again get
Sard's theorem relatively easily. (We will assume that $\Omega$ is
compact, implying, among other things, that $\Hd^n(\Omega) < \infty$.)

\textbf{Step 1: Balls are compressed into arbitrarily short cylinders}

\begin{enumerate}
\item The core idea is that, if for a linear map
$A:\R^n\rightarrow\R^n$ we have $\det(A) = 0$, then the image of $\R^n$
under $A$, $A(\R^n)$, is contained in some $n-1$ dimensional subspace
$L\subset\R^n$,
\[ A(\R^n) \subset L\subset\R^n\]
\item From this it follows that the image
of an $\epsilon$ ball under $A$ is contained in the intersection of
(a) the ball of radius $|A|\epsilon$ centered on
the origin\footnote{$|A|$ is the operator
  norm of $A$ and equals the $\sup_{x\in\Bbb{S}^n}|A(x)|$} and (b) $L$,

\[A(B(0,\epsilon)) \subset \left(B(0,|A|\epsilon) \cap L\right).\]
Note that $\left(B(0,|A|\epsilon) \cap L\right)$ is the ball of radius
$|A|\epsilon$, centered at the origin, inside $L$.
\item In the case that $f$ is given by
\[ f(a+h) = f(a) + Ah + g(h) \text{ where } g(h) \sim o(h)\] the above
observations yield the facts in
Figure~\ref{fig:cone-property-in-higher-dimensions-fig-1} 
where $S = L + f(a)$.
\begin{figure}[htp!]
\centering
\includegraphics[width=0.65\textwidth]{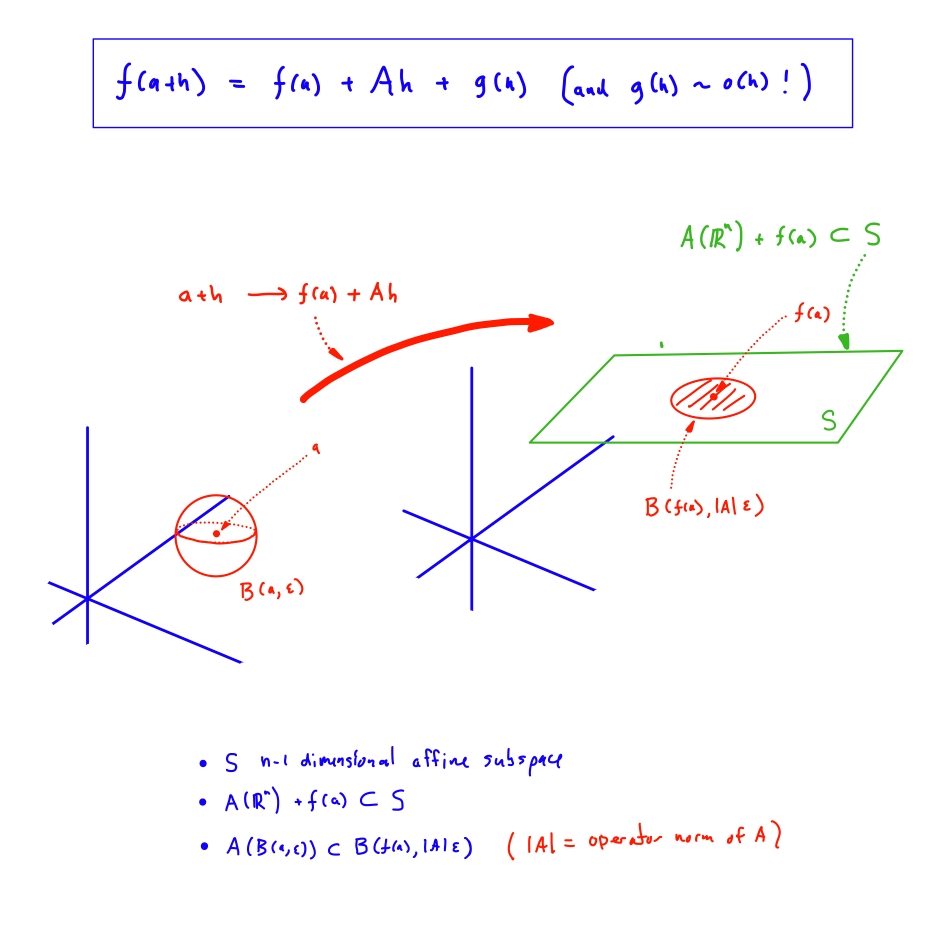} 
\caption{\label{fig:cone-property-in-higher-dimensions-fig-1} The
  linear approximation maps balls into a lower dimensional affine
  subspace.}
\end{figure}
\item Next we observe that since $g(h) \sim o(h)$, we get that
\[\hat{g}(w) \equiv \sup_{|h|<w} |g(h)|\]
is also in $o(w)$. This allows us to use the observational facts
recorded in Figure~\ref{fig:cone-property-in-higher-dimensions-fig-2}
to get that
\begin{enumerate}
\item $f(B(a,\epsilon)) \subset C_{\delta,\eta} \Rightarrow
\Hd^n(f(B(a,\epsilon))) \leq \omega_{n-1} (|A|\epsilon)^{n-1} \cdot
2\hat{g}(\epsilon)$
\item Because $\hat{g}(w) \sim o(w)$, given any $\alpha > 0$ there is an $\epsilon > 0$ such that $\hat{g}(\epsilon) < \alpha \epsilon$.
\item So, we get that
  \begin{eqnarray*}
    \Hd^n(f(B(a,\epsilon))) &\leq& \alpha\frac{2\omega_{n-1}|A|^{n-1}}{\omega_n} \omega_n\epsilon^n\\
                            & = & \left(\alpha\frac{2\omega_{n-1}|A|^{n-1}}{\omega_n}\right) \Hd^n(B(a,\epsilon))
  \end{eqnarray*}
\item Since $\alpha$ is arbitrary, we get that
  $\frac{\Hd^n(f(B(a,\epsilon)))}{\Hd^n(B(a,\epsilon))}$ can be made
  arbitrarily small by choosing $\epsilon$ small enough.
\end{enumerate}
\begin{figure}[htp!]
\centering
\includegraphics[width=0.65\textwidth]{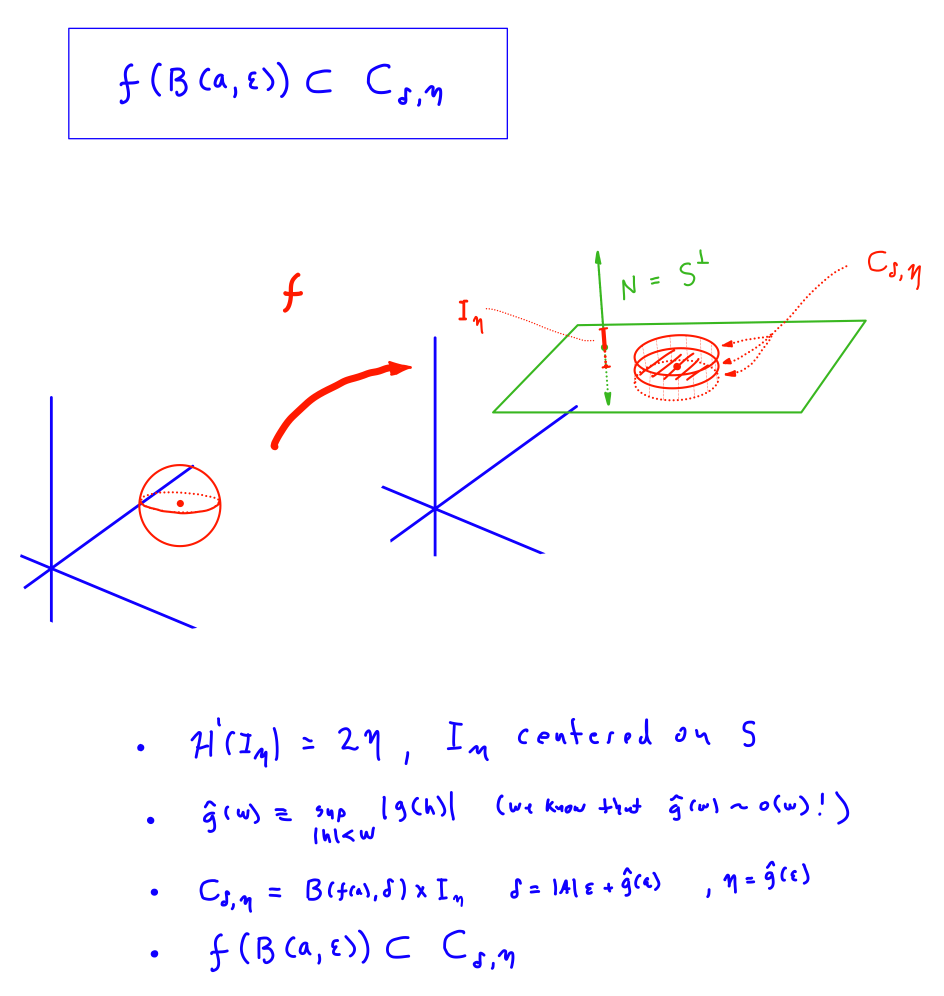} 
\caption{\label{fig:cone-property-in-higher-dimensions-fig-2} The fact
  that the linear approximation differs from the truth by a term that
  is $o(h)$ permits us to see that the nonlinear map, maps balls into
  thin cylinders.}
\end{figure}
\end{enumerate}

\textbf{Step 2: Apply this to get a cover by balls, each of which compresses by any global factor $0 < \lambda$}

\begin{enumerate}
\item Choose any $0<\lambda$.
\item Now, for each point in
$W_f \equiv\{x\in\Omega \; | \; \det(D_xf) = 0 \}$, use Step 1 to
choose an $\epsilon_x<1$ such that
\[\frac{\Hd^n(f(B(a,5\epsilon_x)))}{\Hd^n(B(a,5\epsilon_x))} < \lambda.\]
\item We now have a collection of balls $\mathcal{C}_f$ which cover $W_f$ with a bound on the diameter of the balls.
\end{enumerate}

\textbf{Step 3: Use the Vitali covering Lemma to get Sard's Theorem!}

Notation: for any ball $B$, let $5B$ denote the ball with same center as $B$ and $5$ times the radius. Now we apply the Vitali covering lemma. 

\begin{tcolorbox}
\textbf{Vitali Covering Lemma in $\R^n$}

\bigskip
  
  Let $\mathcal{C}$ be a family of balls in $\R^n$ such that
  \[\sup_{B\in\mathcal{C}}\left(\diam(B)\right) < \infty.\] Then there is a
  countable subcollection
  $\mathcal{B} \equiv \{B_i\}_{i=1}^{N} \subset \mathcal{C}$,
  $N \leq \infty$ such that

  \bigskip
  
  \begin{enumerate}
  \item $B_i \cap B_j = \emptyset$ when $i \neq j$ and
  \item $\cup_{B\in\mathcal{C}} B \subset \cup_{B\in\mathcal{B}} \; 5B$
  \end{enumerate}
\end{tcolorbox}

Apply Vitali to $\mathcal{C}_f$ to get the countable subcollection
$\mathcal{B}_f$.

\begin{enumerate}
\item We have that $W_f \subset \cup_{i=1}^N 5B_i$ and
  $B_i\cap B_j = \emptyset$ for $i\neq j$.
\item This implies that
  \begin{eqnarray*}
    \Hd^n(f(W_f)) &\leq& \sum_{i=1}^N \Hd^n(f(5B_i))\\
                  &\leq& \lambda\sum_{i=1}^N \Hd^n(5B_i)\\
                  & = & \lambda 5^n  \sum_{i=1}^N \Hd^n(B_i)\\
                  &\leq& \lambda 5^n \Hd^n(\Omega) 
  \end{eqnarray*}
\item Because $\lambda$ was arbitrary, we conclude that $\Hd^n(f(W_f)) = 0$.
\end{enumerate}

\begin{tcolorbox}
  \textbf{Regular Values of Differentiable maps}

  \bigskip

  As was the case for $f:\Omega\subset\R\rightarrow\R$, we
  conclude that if $f:\Omega\subset\R^n\rightarrow\R^n$ is
  differentiable everywhere and $\mathcal{R}_f$ is the
  set of regular values of $f$, $\Hd^n(f(\Omega)\setminus \mathcal{R}_f) = 0$.
\end{tcolorbox}

\begin{rem}[This works for Lipschitz maps!]
  Actually, the proof we give above for differentiable maps, also works
  for any Lipschitz map $F:\R^n\rightarrow\R^n$ because
  \begin{enumerate}
  \item Rademacher's theorem tells us that $F$ is differentiable
    everywhere except a set $N$ and $\Hd^n(N) = 0$.
  \item Then, because $F$ is Lipschitz, with some Lipschitz constant
    $K<\infty$, we know that $\Hd^n(F(N)) \leq K^n\Hd^n(N) = 0$.
  \item Now we have that $F$ is differentiable for all
    $x\in D\equiv\R^n\setminus N$ and we can partition $D$ into a
    countable collection of sets of finite measure,
    $D = \cup_{i=1}^{\infty} D_i$ with $\Hd^n(D_i) \leq 1$.
  \item For each of these the steps above gives us that
    $\Hd^n(F(W_f\cap D_i)) = 0$.
  \item   Putting all this together, defining $\mathcal{ND}_f$ to be the set
  of values $y$, such that at some point in $x\in\{F^{-1}(y)\}$ either
  \begin{enumerate}
  \item $F$ is not differentiable or 
  \item it is and $\det(D_xF) = 0$
  \end{enumerate}
  we get that $\Hd^n(\mathcal{ND}_f) = 0$. 
  \end{enumerate}
\end{rem}
\subsubsection{Finite Sums, Again}
\label{sec:finite}
The proof that $|\{ f^{-1}(y)\}| < \infty$ for $y\in\mathcal{R}_f$ is
identical to the proof in the 1 dimensional case.

\subsubsection{Homotopy Invariance of Degree in Higher Dimensions}
\label{sec:homotopy-invariance-n-dimensions}

In the 1-dimensional case, it was easy to see that the degree is a
homotopy invariance because a line divides the plane into two
disconnected pieces. While for the full proof that $\deg(f,\Omega,y)$
is invariant to homotopies that fix $\partial\Omega$ (or even more
generally, such that $y$ never encounters the mapped boundary) I will
refer you to Deimling's book (see section on references below), we can
see that is true for homotopies that are projections of
non-self-intersecting deformations.

\begin{figure}[htp!]
\centering
\includegraphics[width=0.65\textwidth]{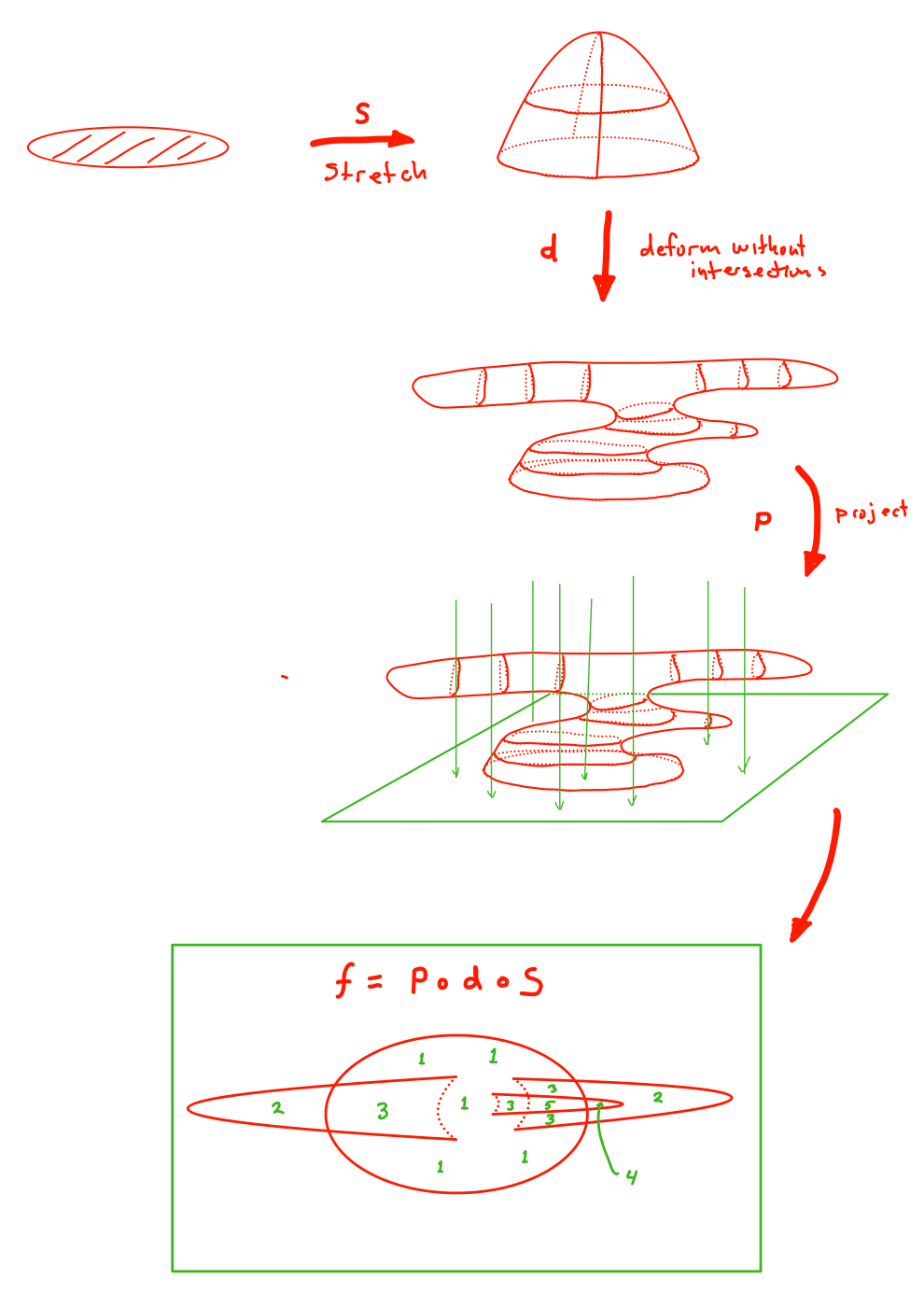} 
\caption{\label{fig:homotopy-of-disk-fig-1} The degree is invariant
  because the orientation of the domain is alternately preserved and
  reversed as we trace the points in the preimage of any $y$. See the
  explanation in the text above. }
\end{figure}

Follow along with the construction of the transformations by studying
Figure~\ref{fig:homotopy-of-disk-fig-1}.  In the terminology
illustrated in that figure, we can create $H(x,t)$ by composing three
maps, the second of which is a function of t,
\[H(x,t) = P\circ d\circ S = P(d(S(x),t))\] where
$S:\Omega\subset\R^n\rightarrow \R^n\times\{\R\geq 0\}$,
$d: \R^{n+1}\times[0,1]\rightarrow \R^{n+1}$, and
$P:\R^{n+1}\rightarrow\R^n$ projects out last coordinate, all of these
are smooth in all its variables, and all but $P$ is a
diffeomorphism onto its image.

An important observation is that for all $t$, $d(S(\Omega),t)$ is a
non-self-intersecting surface and that the set of $x$ that map to y
under H(x,t) is given by the intersection of the vertical line through
y and the surface generated by $d\circ S$,
\[H^{-1}(\cdot,t)(y) = \left(d(S(\cdot),t)\right)^{-1}\circ
  d(S(\Omega),t)\cap\{y\times\R\}.\]  Convince yourself that
$D_xH$ alternately reverses and preserves the orientation of $\R^n$ as
we move along the vertical line gathering the points in
$H(\cdot,t)^{-1}(y)$. (See
Section~\ref{sec:orientation-and-mapping}.) So, for the scenario
modeled with this composition of functions, it will always turn out
that, for all $t\in[0,1]$, $\deg(H(\cdot,t),\Omega,y) = 0$ for $y$ in
$\Omega^c$ (complement of $\Omega$) and $\deg(H(\cdot,t),\Omega,y) =1$
in the interior of $\Omega$.

In fact, this homotopy invariance is true for \textit{any} homotopy,
not just those constructed in the way we illustrated.
\begin{tcolorbox}
  \textbf{Degree Invariance for maps $f:\Omega\subset\R^n\rightarrow\R^n$}

  \bigskip

  Suppose that $H:\Omega\times[0,1]\rightarrow\R^n$ is a smooth
  homotopy between the maps $g:\Omega\rightarrow\R^n$ and
  $f:\Omega\rightarrow\R^n$, i.e. $H(\cdot,0) = g$ and
  $H(\cdot,1) = f$. Then, for all $y$ in the range space $\R^n$ such
  that $y\not\in H(\partial\Omega,t)$ for any $t\in [0,1]$, we have
  that
  \[ \deg(H(\cdot,t),\Omega, y) \text{ does not depend on }
    t \] (Here we have assume that we have extended the degree to
  values that are not regular as suggested at the end of
  section~\ref{sec:1-d-homotop-invariance} so that the degree is
  defined for all $t$ on all of the complement of
  $\cup_{t\in[0,1]}H(\partial\Omega,t)$ )
\end{tcolorbox}

\subsubsection{Orientation and Mappings in Co-Dimension 1}
\label{sec:orientation-and-mapping}

We pause for a brief look at how orientation interacts with mappings
of manifolds. In the construction we are giving for the higher
dimensional maps between orientable manifolds or pieces of manifolds,
we are choosing an orientation (an order to the basis) of points in
both the domain and range that can be most simply determined in
the following way.

Since we are working with orientable $n$-dimensional
manifolds/surfaces in $\R^{n+1}$, (the manifolds are co-dimension 1)
we will always be able to continuously choose a unit normal vector
field.  At any point $x$ on the manifold $M$, start with the normal
unit vector $N_x\in\R^{n+1}$ and choose a basis of vectors
$\{e_i\}_{i=1}^n\subset \R^{n+1}$ for the tangent space of $M$ at $x$,
$T_xM$, such that, expressed in the global basis we have for
$\R^{n+1}$, the $n+1\times n+1$ matrix with columns
$[e_1 e_2 ... e_n N_x]$ has a positive determinant. This process works
for any orientable $n$-manifold in $\R^{n+1}$\footnote{If you are
  bothered by the fact that at different points of a manifold, these
  n+1 dimensional local bases are not directly comparable, remember
  that pure rotations (reflection free transformations that preserve
  lengths) are represented by orthogonal matrices whose determinant is
  1. Therefore, any two bases can be transformed onto a standard basis
  at the origin in $\R^{n+1}$. When we do that either the (n+1)th
  basis vector will equal (0,...,0,1) or (0,...,0,-1). Using the fact
  that the transformation did not change the sign of the determinant
  of the transformed set of columns, we see that we have a Canonical
  way to determine of the orientation is consistent over the
  submanifold.}

Now suppose that we have two $n$-manifolds in $\R^{n+1}$, $M_1$ and
$M_2$ and a map $F: M_1\rightarrow M_2$ with tangent map (i.e. derivative)
$D_xF:T_xM_2\rightarrow T_{F(x)}M_2$.
Choosing positively ordered\footnote{By ``positively ordered'', I mean that the
  basis $\{e_i\}_1^n$ for $M_1$ and the basis $\{\hat{e}_i\}_1^n$ for
  $M_2$ are both ordered so that $[e_1,e_2,...,e_n]$ and
  $[\hat{e}_1,\hat{e}_2,...,\hat{e}_n]$ are positive orientations of
  $M_1$ and $M_2$, respectively.} bases for both $T_xM_1$ on the
domain manifold and $T_{F(x)}M_2$ on the range manifold,
$\det(D_xF) > 0$, tells us that the orientation is preserved, whereas
$\det(D_xF) < 0$ indicates the orientation is reversed.

\begin{figure}[htp!]
  \centering
  \includegraphics[width=0.65\textwidth]{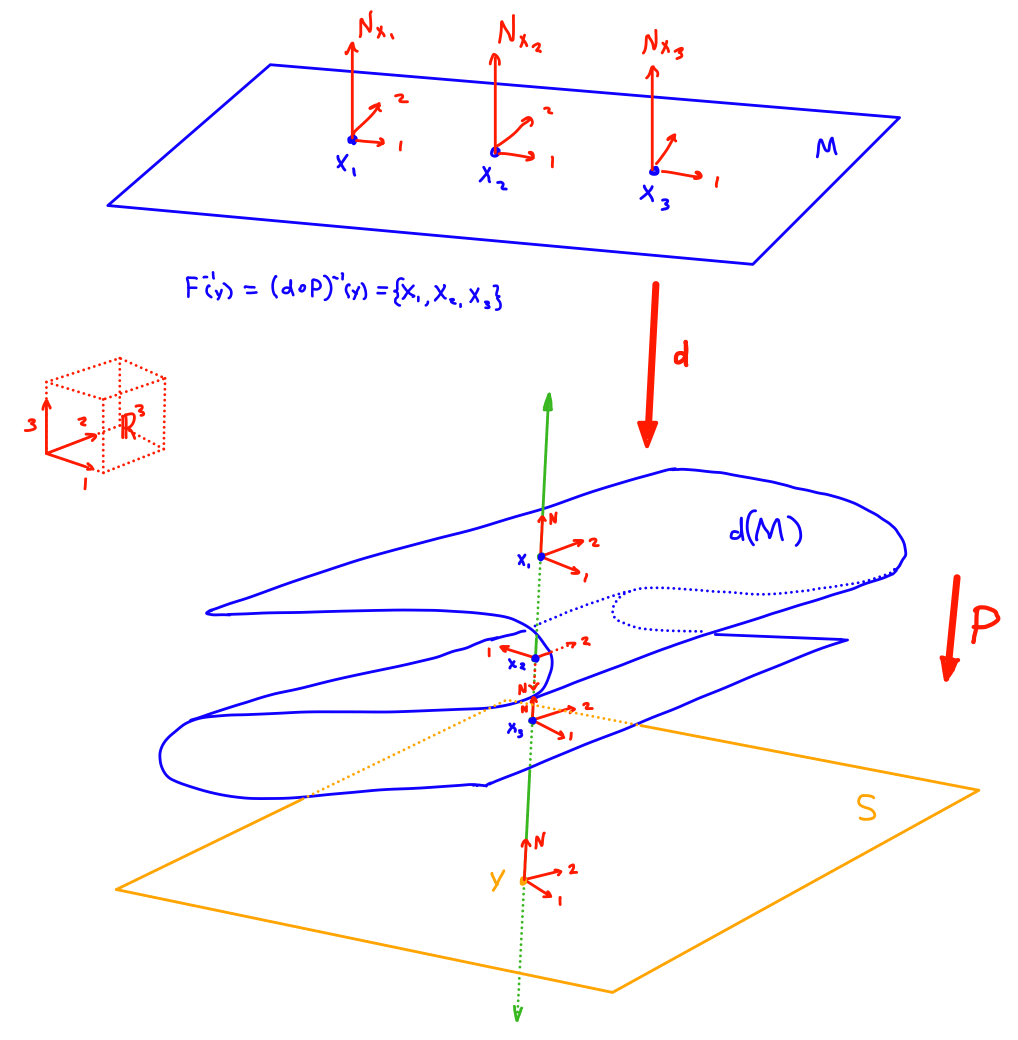}
\caption{\label{fig:orientation-fig-1} In this figure a
  2-manifold $M\subset\R^3$ (in blue) is projected onto a piece of
  another 2-manifold $S\subset\R^3$ (in yellow).}
\end{figure}

Figure~\ref{fig:orientation-fig-1} illustrates this for
two, 2-dimensional submanifolds of $\R^3$. 

To make the calculations simple, we assume that in the vicinity of
$F^{-1}(y) = d\circ P^{-1}(y) \subset M$, the derivatives are
isometries. It is clear from the figure that
  \begin{equation} D_{x_1}F = \left[
    \begin{array}[htp]{ll}
      1 & 0 \\
      0 & 1
    \end{array}
  \right]
\;\;\;
  D_{x_2}F = \left[
    \begin{array}[htp]{ll}
      -1 & 0 \\
      0 & 1
    \end{array}
  \right]\;\;\;
 D_{x_3}F = \left[
    \begin{array}[htp]{ll}
      1 & 0 \\
      0 & 1
    \end{array}
  \right]
\end{equation}
So that
\[\sign(D_{x_1}F) = 1, \;\; \sign(D_{x_2}F) = -1, \text{ and }
\sign(D_{x_3}F) = 1\] and we get that
$\sum_{x\in F^{-1}(y)}\sign(\det(D_xF)) = 1$

The fundamental point here is that projections which encounter a point
where the normal is pointing away from the target manifold preserve
orientation while projections which encounter a point where the normal
is pointing towards the target manifold reverse orientation.

\begin{rem}
When the sub-manifolds we are mapping have no boundary, they divide
space into a bounded component and an unbounded component, and we see
that at every regular point the projection generates an alternating
sequence where the beginning and ending maps both preserve the
orientation. So, we have that the degree is $1$ for all the
regular (and by the extension already discussed, all) points.  
\end{rem}

\subsubsection{Manifolds: Degree for maps between manifolds.}
\label{sec:c11-spheres}

In there notes, we are especially interested in the Gauss map, so we
are interested in homotopy invariance of the degree for maps between
manifolds that are diffeomorphic to the Sphere $\Bbb{S}^{n}$ in
$\R^{n+1}$. For these manifolds, which we will assume are $C^2$, I
illustrate the simple intuition that the degree is $1$ everywhere. For
the full proof of homotopy invariance of degree for maps between
manifolds, I refer the reader to Milnor's book~\cite{milnor-1965-1}
(see the comments below, in Section~\ref{sec:degree-ref}).

\begin{rem}
  Because we want the Gauss map to be differentiable, we need the
  normal field (which is the first derivative of the embedding mapping
  the Sphere to the manifold) to be differentiable in order to use the
  arguments we have made so far to conclude degree invariance. We
  therefore require the map mapping the sphere to $M$ to be
  $C^2$.\footnote{Recall that a function or mapping is said to be
    ``$C^k$'' or ``in $C^k$'' if it has $k$ continuous derivatives.}
  But because of the observation above that we really only need
  Lipschitz for our results to go through, we really only need that
  the embedding map for $M$ is $C^{1,1}$ - i.e. the derivatives exist
  and are Lipschitz continuous. In fact, as already also noted, degree
  theory works for maps that are merely continuous, so even if $M$ is
  merely $C^1$, it works!
\end{rem}

\begin{figure}[htp!]
\centering
\includegraphics[width=0.65\textwidth]{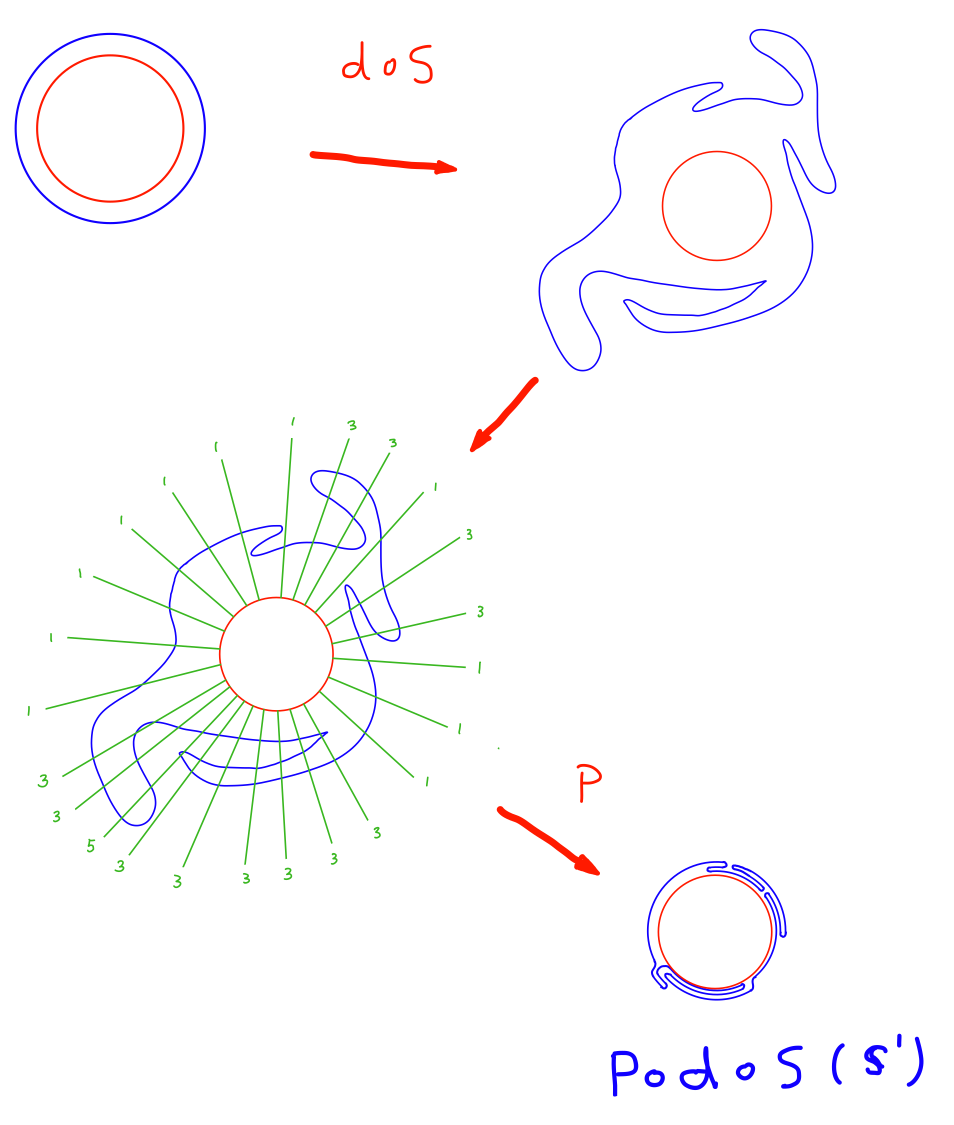} 
\caption{\label{fig:manifold-homotopy-fig-1} Here we illustrate a
  map generated as suggested in the last section, but now for maps
  between Spheres (in this case $\Bbb{S}^1$). It is easy to see that,
  except at values in the target manifold ($\Bbb{S}^1$) that are not
  regular values, there is an odd number of crossings of the blue curve
  to get to the red sphere from outside the blue curve. Thus the
  degree is $1$ almost everywhere and of course this can be exploited
  to define it to be $1$ everywhere.}
\end{figure}

We begin by illustrating, in Figure~\ref{fig:manifold-homotopy-fig-1},
a simple map $f = P\circ d\circ S$, built by smoothly deforming
$\Bbb{S}^1$ and then projecting to $\Bbb{S}^1$, (i.e. constructed via
the method used in
Section~\ref{sec:homotopy-invariance-n-dimensions}). The projection
step now projects along the normal field to the sphere. (This is also
the closest point projection.) Again, at every regular value $y$, we
have an odd number of elements in $f^{-1}(y)$.  Since we want the
generated map to be homotopically equivalent to the identity, the
diffeomorphism $d\circ S$ must preserve orientation. This implies that
the degree of the map is $1$ everywhere.

Since it is clear by inspection that we can generate a homotopy
$\hat{H}:\Bbb{S}^1\times[0,1] \rightarrow \R^2$ such that
$\hat{H}(\cdot,0) = I_{\Bbb{S}^1}$ and $\hat{H}(\cdot,1) = d\circ S$,
adding the projection P gives us the overall homotopy
$H \equiv P\circ \hat{H}$ such that $H(\cdot,0) = I_{\Bbb{S}^1}$ and
$H(\cdot,0) = P\circ d\circ S$.

Observe that the degree of both endpoint maps of the homotopy is $1$
everywhere.

\begin{figure}[htp!]
\centering
\includegraphics[width=0.65\textwidth]{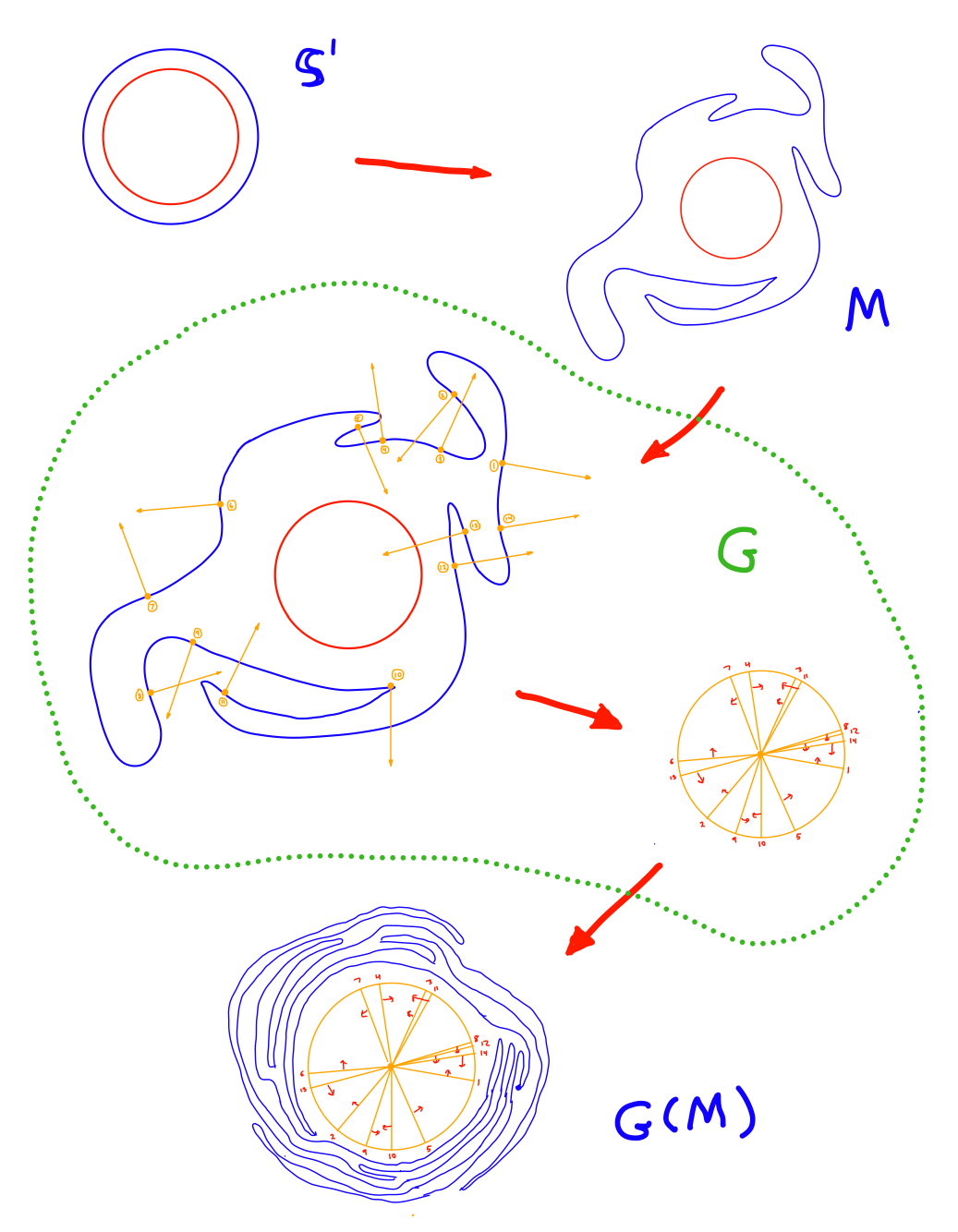} 
\caption{\label{fig:manifold-homotopy-gauss-map-fig-1} We use the same
  manifold generated as a part of the last figure,
  $M = d\circ S (\Bbb{S}^1)$, to illustrate the Gauss map which maps
  each point of $M$ to its outer unit normal. As can be seen, there
  are seven intervals of negative curvature and seven intervals of
  positive curvature, making for a fairly complex looking
  correspondence, shown in blue in the last part of the figure,
  between the blues points in $M$ and the yellow target manifold,
  $\Bbb{S}^1$. The lines in the yellow unit sphere, show where the
  curvature reverses sign. One can easily verify again that the path
  from outside the blue to the unit sphere always generates an odd
  number of crossings (except at points that are not regular values of
  the map, where we use the extension by approximation encountered over and over already).}
\end{figure}

In the second figure,
Figure~\ref{fig:manifold-homotopy-gauss-map-fig-1} we begin with the
embedded manifold used in the first figure,
$M = d\circ S (\Bbb{S}^1)$, and compute the Gauss map for this
manifold, This is more intricate, but again, there are an odd number
of preimages in $G^{-1}(y)$ for every regular value $y$ and since we
have that both the starting $\Bbb{S}^1$ (and therefore $M$) and the
target $\Bbb{S}^1$ are oriented in the usual counterclockwise
direction, we get that the degree of this map is $1$ at all $y$
excluding the $14$ points where the curvature reverses sign
(i.e. where the determinant of the Gauss map is $0$). After the
extension encountered several time already, we have that the degree is
$1$ for all $y\in\Bbb{S}^1$.

Now, because $d\circ S$ is an orientation preserving diffeomorphism,
we have that $G\circ d\circ S$ and $G$ have the same degree for all
$y\in\Bbb{S}^1$.  And because (1) it is not too hard to see that we can
create a homotopy from $I_{\Bbb{S}^1}:\Bbb{S}^1\rightarrow\Bbb{S}^1$
to $G\circ d\circ S:\Bbb{S}^1\rightarrow\Bbb{S}^1$ and because (2) the
degree of the identity map is clearly 1 everywhere, the previous
observations imply again that this homotopy preserves the degree.

 \subsection{References on Degree Theory}
 \label{sec:degree-ref}
 
The best reference I know of is Deimling's book, now published by
Dover, titled ``Nonlinear Functional Analysis''. While, when I worked
through the first chapter, I had the opinion I could improve the
exposition, what I have written here does not replace that reference
and I recommend his first chapter without reservation for an
exposition of the development of degree for maps that are merely
continuous.

For degree on manifolds, there is Chapter 5 of Milnor's beautiful
``Topology from the Differentiable Viewpoint''. This beautiful little
book (only 64 pages!) also contains a proof of Sard's theorem for
smooth maps from $\R^n$ to $\R^m$, for any integers $n$ and $m$.

\subsection{Next Steps}
\label{sec:next-steps-gauss-bonnet}

The next steps for this thread are taken up again in
Section~\ref{sec:gauss-bonnet}, where we use the alternate version of
the area formula as discussed in Section~\ref{sec:two-area-formulas}
as well as the content of Sections~\ref{sec:gauss-in-1-dim}-\ref{sec:gauss-in-n-dim} to prove the Gauss Bonnet theorem for $n-1$-manifolds in $\R^n$ which
are homotopically equivalent to the $n-1$-sphere. (It is then easy to
see that what we prove there applies to any smooth $2$-manifold in
$\R^3$.)

\newpage

\section{The Co-area Formula: Lipschitz Maps, Rectifiability, and Calculus in the Wild}
\label{sec:area-coarea}

We now take a much closer look at the area formula and its
generalization to the case in which we are mapping from a higher
dimension to a lower dimension. As a part of this, we also take a
short tour through the wild lands that open up when we relax the
constraints on the mappings and sets we do calculus on. By looking at
the titles of the subsection of this section, you already know that
those are \textit{Lipschitz Mappings} and \textit{Rectifiable
  Sets}.

Here are some examples of very natural reasons to study these objects
instead of the smooth ones you are probably accustomed to.

\begin{description}
\item[Minimal Surfaces] Plateau's problem is the problem of finding a
  $k$-dimensional surface spanning a given $k-1$-dimensional boundary
  in $\R^n$. While the first theoretical results (for the case in which
  the spanning set was assumed to be a mapping of a $k$-dimensional
  disk) were given by Douglas in the 1930's (and for which he received
  the first Fields medal), the definitive results for much more
  general surfaces were obtained independently in three separate works
  in 1960/61. Ennio De Giorgi used the idea of \textit{sets of finite
    perimeter}, Federer and Fleming used the \textit{integral
    currents} which Reifenberg used sets with finite $k$-dimensional
  Hausdorff measure that were locally, topologically flat
  $\Hd^k$-almost everywhere. The first two depended rather explicitly
  on rectifiable sets and Lipschitz maps.
\item[Image Analysis] In 1992, Rudin, Osher and Fatemi (ROF) introduced the
  use of total variation into a variational image denoising functional
  \[ \min_{u} F(u) \equiv \int_\Omega |\nabla u| dx + \lambda
    \int_\Omega |u-f|^2 dx\] where $f:\R^2\rightarrow\R$ represented
  the noisy grayscale image, $u:\R^2\rightarrow\R$ was the
  ``denoised'' image representation and $\lambda$ was chosen to let
  the denoised image differ from the noisy data by an amount
  consistent with the known noise levels. Two authors, Alliney and
  Nikolova, independently, and in the context of discrete data,
  considered using an $L^1$ data fidelity instead of the $L^2$ term
  used by ROF. Chan and Esedoglu were the first to study the functional
  in its continuum form,
  \[ \min_{u} F(u) \equiv \int_\Omega |\nabla u| dx + \lambda
    \int_\Omega |u-f| dx.\] Both of these functionals use the total
  variation term $\int_\Omega |\nabla u| dx$ which immediately brings
  in sets of finite perimeter, which are sets whose measure theoretic
  boundary (the boundary that integration ``sees'') is a rectifiable
  set of finite length. Therefore, in order to really understand what
  is going on with minimizers we have to go quite deeply into the
  theory of rectifiable
  sets. Figure~\ref{fig:total-variation-gives-perimeter-fig} is an
  intuitive explanation why the total variation calculates the length
  of the boundary of a set $E$ when we compute the total variation of
  $\chi_E$, $\int |\nabla \chi_E| dx$. The key idea (intuitively) is
  that we can approximate the characteristic function with functions
  that converge to the characteristic function, but whose gradients we
  can integrate. We integrate in the direction orthogonal to the
  boundary and then integrate the result around the boundary to get
  the length of the boundary.
\begin{figure}[htp!]
\centering
\includegraphics[width=0.85\textwidth]{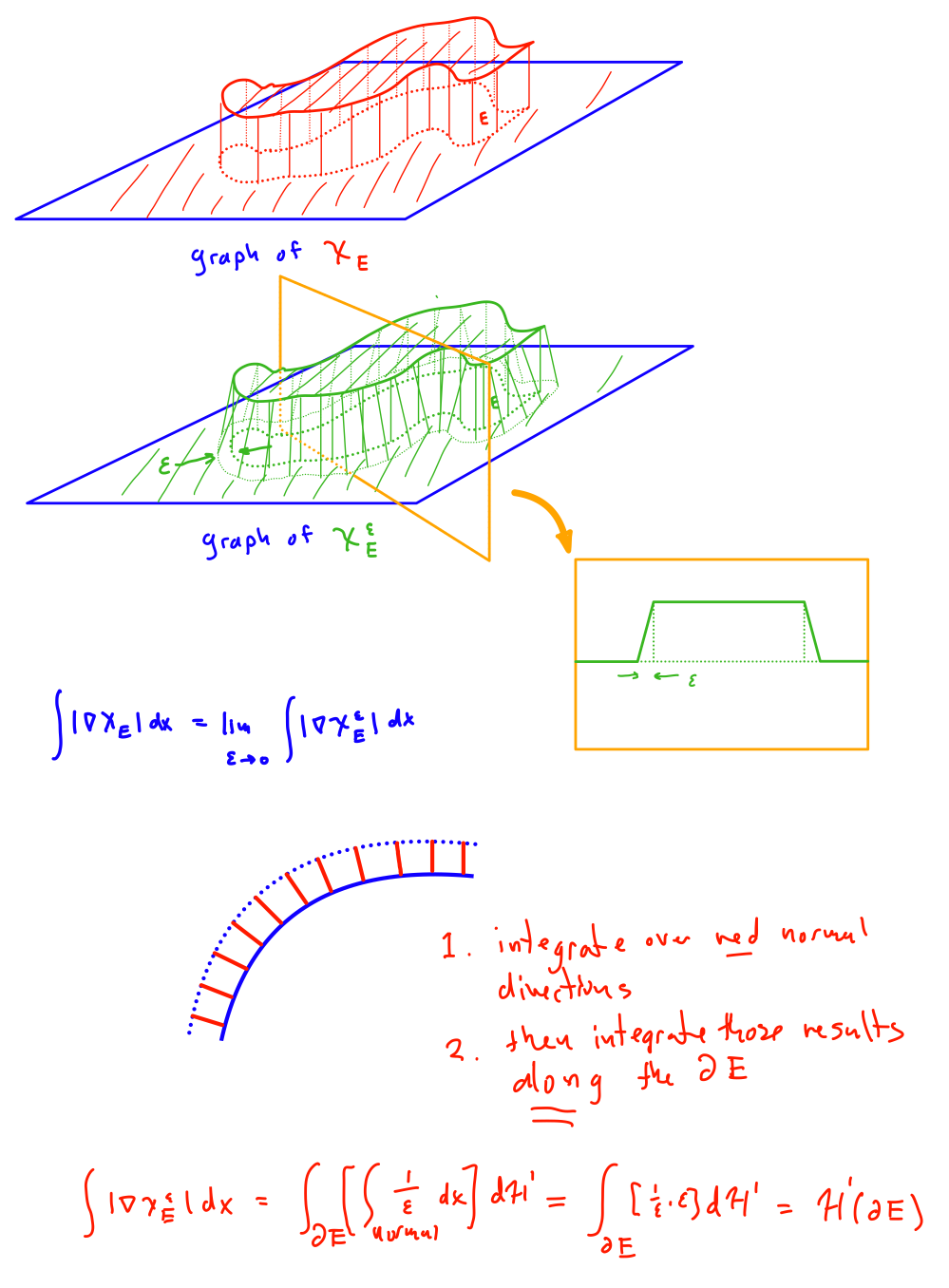} 
\caption{\label{fig:total-variation-gives-perimeter-fig} The total
  variation of the characteristic function of the set E (having finite
  perimeter!) returns the length of the (reduced) boundary.}
\end{figure}
\item[Divergence Theorem] One can ask, ``How wild can $\partial E$,
  the boundary of $E\subset\R^n$, be and still be able to make
  sense of
  \[ \int_{\partial E}\vec{v}(y)\cdot \vec{n}(y) \;d\Hd^{n-1}y =
    \int_{E} \nabla\cdot \vec{v}(x) \;dx\] where $\vec{v}$ is a
  vectorfield?''
  The answer, again is, it can be the measure theoretic boundary of a
  set of finite perimeter, which again, is a rectifiable set.
\end{description}

\begin{rem}
  The $n-1$ dimensional boundary that is typically used in the case of
  a $n$-dimensional set of finite perimeter is the \textit{reduced
    boundary}, but this is always only different from the measure
  theoretic boundary on a set with $n-1$-dimensional measure $0$. And
  because there is a decent chance somebody can guess a definition of
  measure theoretic boundary, I use that in this quick introduction to
  the problems. See Chapter 5 of Evans and Gariepy's \cite{evans-2025-1} for all the
  details.
\end{rem}

All of these lead very naturally to the focus on Lipschitz maps and
rectifiable sets. In the process of studying those, we often need to
understand how the measure of sets is mapped around, so we find it
very natural to use the area and co-area formulas in that study.

But we will also find that rectifiable sets by themselves present
fascinating challenges, some of which are, in fact, answered by the
Lipschitz map/rectifiable set version of the co-area formula.  We begin
our tour aimed at this wilder side of calculus by recalling the area
formula for maps from $\R^n$ to $\R^n$.

\subsection{Review of the Area Formula for $f:\R^n\rightarrow\R^n$}
\label{sec:area-review}

Recall, from Section~\ref{sec:two-area-formulas}, that the area formula for
maps from $\R^n$ to $\R^n$ is given by 

\begin{tcolorbox}
  \textbf{The Original Area formula in the case of $f:\R^n\rightarrow\R^n$}

  \bigskip
  
  \[ \int_\Omega |\det(D_xf)| dx = \int_{f(\Omega)} \Hd^0(f^{-1}(y))
    dy \] where $\Hd^0(E)$, the $0$-dimensional Hausdorff measure of
  $E$, is the number of points in $E$, $\Omega\in\R^n$ and
  $f:\R^n\rightarrow\R^n$ is differentiable everywhere. (Though again,
  all we need is that $f$ is Lipschitz!)
\end{tcolorbox}

We also know that in the case of $f:\R^n\rightarrow\R^n$, if we remove
the absolute value from the determinant, we instead get

\begin{tcolorbox}
  \textbf{Alternate Version of the Area formula}

  \bigskip
  
  \[ \int_\Omega \det(D_xf) dx = \int_{f(\Omega)} \left( \sum_{x\in
      f^{-1}(y)} \sign(\det(D_xf)) \right) dy \]
where $\Omega\in\R^n$ and $f:\R^n\rightarrow\R^n$ is differentiable everywhere (again, all we really need is that $f$ is Lipschitz).
\end{tcolorbox}

which, we now write more simply as 

\begin{tcolorbox}
  \textbf{Mapping Degree Version of the Area formula}

  \bigskip
  
  \[ \int_\Omega \det(D_xf) dx = \int_{f(\Omega)} \deg(f,\Omega,y)  dy \]
where $\Omega\in\R^n$ and $f:\R^n\rightarrow\R^n$ is Lipschitz.
\end{tcolorbox}

It turns out though that the area formula works just as well when $f:\R^n\rightarrow\R^m$, $n \leq m$.
\subsection{Extension of the Area Formula to $f:\R^n\rightarrow\R^m$,
  $n < m$}
\label{extension-area-to-n-m}

\begin{figure}[htp!]
\centering
\includegraphics[width=0.9\textwidth]{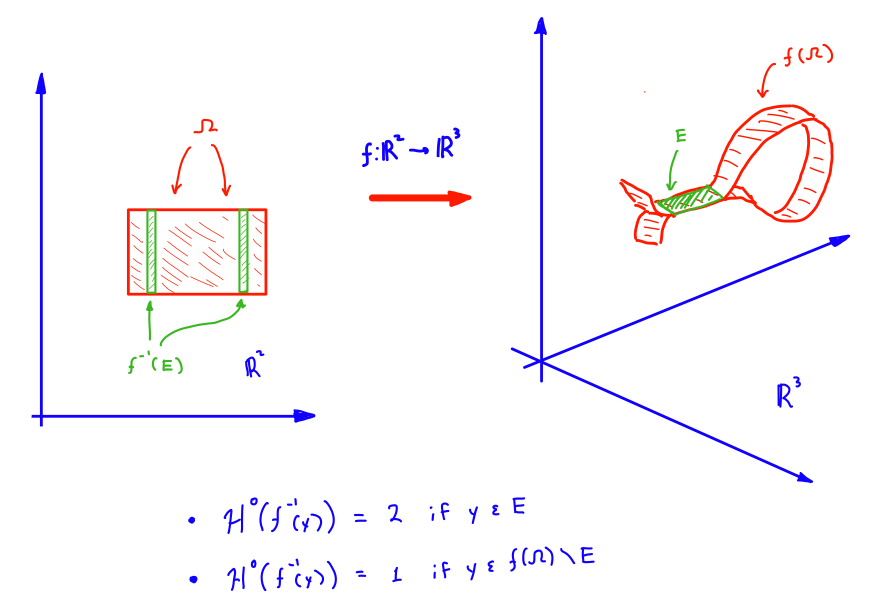} 
\caption{\label{fig:area-formula-2-to-3-fig} }
\end{figure}

In the case of $f:\R^n\rightarrow\R^m$, we need something like
$|\det(D_xf)|$ that measures the expansion and contraction of volume
under mapping, but of course, the determinant will not work because
now $D_xf$ is not a square matrix. But, this is no problem because once again, the SVD illuminates
the way. The idea is again that because
\[D_xf = U\circ \Sigma \circ V^t\] (where $V$ is an $n\times n$
orthogonal matrix, $\Sigma$ is an $m\times n$ diagonal matrix and $U$
is an $m\times m$ orthogonal matrix), if $D_xf$ is full rank we know
that $D_xf$ is mapping the volume from $n$ dimensions to an
$n$-dimensional subspace of $\R^m$ and the expansion or contraction is
given by the product of the $\sigma$'s down the diagonal of $\Sigma$.
We see that 

\begin{eqnarray*}
  D_xf^t\circ D_xf &=&   V\circ \Sigma^t \circ  U^t \circ U\circ \Sigma \circ V^t\\
  &=&   V\circ \Sigma^t \circ \Sigma \circ V^t\\
  &=&   V\circ \diag(\sigma_1^2,\sigma_2^2,...,\sigma_n^2)\circ V^t
\end{eqnarray*}
which implies that this product of the diagonal entries of $\Sigma$ is just
 \[J_xf \equiv \sqrt{\det(D_xf^t\circ D_xf)}\]

 so that now we have
\begin{tcolorbox}
  \textbf{Area formula for $f:\R^n\rightarrow\R^m$, $n \leq m$}

  \bigskip

  If $f:\R^n\rightarrow\R^m$ is smooth, $\Hd^0(E)$, the
  $0$-dimensional Hausdorff measure of $E$, is the number of points in
  $E$, $\Omega\subset\R^n$, and
  $J_xf \equiv \sqrt{\det(D_xf^t\circ D_xf)}$, then
  \[ \int_\Omega J_xf \; dx = \int_{f(\Omega)} \Hd^0(f^{-1}(y)\cap\Omega) \; d\Hd^ny \]
\end{tcolorbox}
Figure~\ref{fig:area-formula-2-to-3-fig} illustrates this in the case
that $n = 2$ and $m = 3$.

So far, this should not be very new - given what you learned in the
sections on derivatives and degree, you could guess all these
things. But what about the case in which $f:\R^n\rightarrow\R^m$,
$n > m$? It turns out that this is a very interesting, very powerful
case that opens up subtle things having to do with rectifiable sets
which we will also introduce.

\subsection{The Co-area Formula: the case of $f:\R^n\rightarrow\R^m$, $n > m$}
\label{sec:coarea-1}

\begin{figure}[htp!]
\centering
\includegraphics[width=0.85\textwidth]{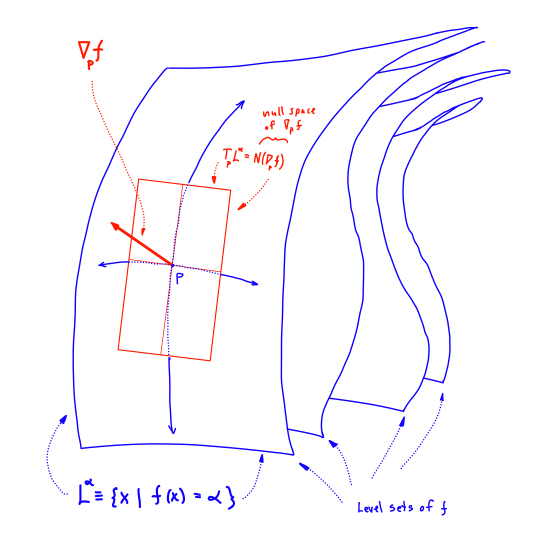} 
\caption{\label{fig:full-rank-null-set-tangent-plane-fig} The smooth
  mapping $f:\R^3\rightarrow\R$ has level sets
  $L^\alpha = f^{-1}(\alpha)$ that are submanifolds whenever the
  derivative is full rank at every point in $L^{\alpha}$. In this
  case, full rank is equivalent to $D_pf = \nabla_p f \neq 0$.}
\end{figure}

\begin{figure}[htp!]
\centering
\includegraphics[width=0.9\textwidth]{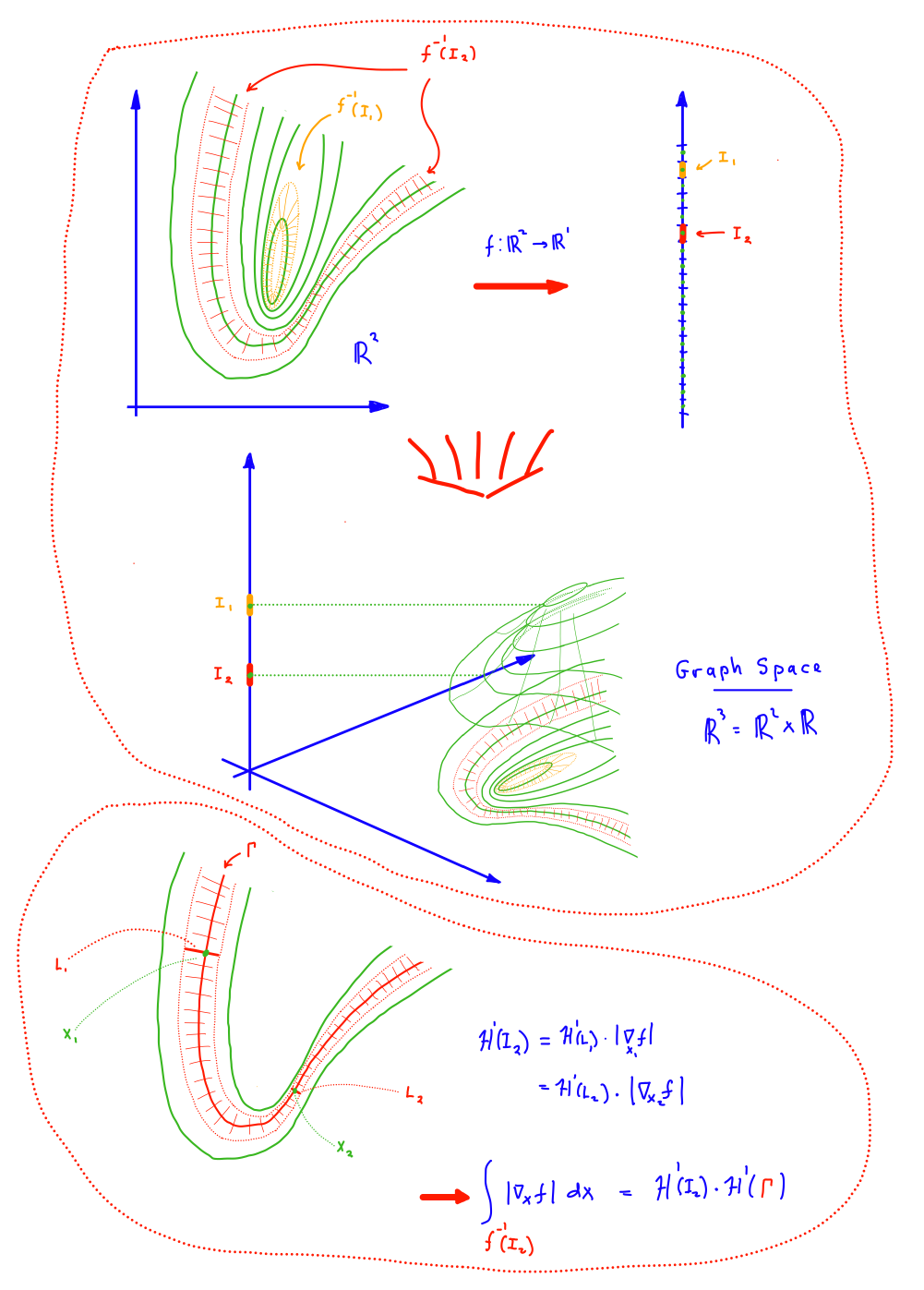} 
\caption{\label{fig:co-area-formula-2-to-1-fig} A visual, intuitive
  idea of the proof of the smooth co-area formula.}
\end{figure}

When we are mapping from a higher to a lower dimensional space, the
derivative will have a non-trivial null space, so the level sets
$f^{-1}(y)$ for $y\in f(\Omega)$ will be $n-m$-dimensional
submanifolds of $\R^n$ whenever $y$ is a regular value of a smooth
mapping from $\R^n$ to $\R^m$. (i.e. whenever $f$ is at least $C^1$
and $D_xf$ is full rank for every $x\in f^{-1}(y)$.)  That this is
true should seem reasonable since $N_x$, the null space of $D_xf$, is (1) 
$n-m$ dimensional, (2) tangent to the level sets and (3) varies smoothly
as we move around the
domain. Figure~\ref{fig:full-rank-null-set-tangent-plane-fig}
illustrates this for a map from $\R^3$ to $\R$.
We gather then, that, for $D_xf$ full rank,
$D_xf(N_x \times N_x^\perp) = D_xf(N_x^\perp) = \R^m$ and that the expansion
or contraction that $D_xf$ imposes on $\subset N_x^\perp$ can be extracted from 
\begin{eqnarray*}
  D_xf\circ D_xf^t &=&   U\circ \Sigma \circ V^t \circ  V\circ \Sigma^t \circ  U^t  \\
  &=&   U\circ \Sigma \circ \Sigma^t \circ U^t\\
  &=&   U\circ \diag(\sigma_1^2,\sigma_2^2,...,\sigma_m^2) \circ U^t
\end{eqnarray*}
where now $\Sigma$ is an $m\times n$ matrix, and $U$ and $V$ are,
respectively, $m\times m$ and $n\times n$ orthogonal matrices. So, the
quantity we want giving the expansion or contraction -- the product of
the diagonal entries of $\Sigma$ -- is just
 \[J_xf \equiv \sqrt{\det(D_xf\circ D_xf^t)}\]
 so that we are now ready to state several versions of the co-area formula.
\begin{tcolorbox}
  \textbf{Co-area formula for smooth $f:\R^n\rightarrow\R^m$, $n > m$: Version I}

  \bigskip

  If $f:\R^n\rightarrow\R^m$ is smooth, $\Omega\subset\R^n$, and
  $J_xf \equiv \sqrt{\det(D_xf\circ D_xf^t)}$, then
  \[ \int_\Omega J_xf \; dx = \int_{f(\Omega)} \Hd^{n-m}(f^{-1}(y)\cap\Omega) \; dy \]
\end{tcolorbox}
This is illustrated in
Figure~\ref{fig:co-area-formula-2-to-1-fig}. The details in the figure
are important since they lead you to the key insights behind the proof
of the theorem. Briefly (do study the figure!) ...
\begin{enumerate}
\item The inverse image of a small m-cube in the range -- in the figure
  the range is m = 1, and 1-cubes a intervals $I_y$ -- is,
  $f^{-1}(I_y)$, a band around the level set of $y$, where we are 
  defining $I_y = [y-\epsilon,y+\epsilon)$.
\item In the directions orthogonal to the level set, the derivative
  expands or contracts the volume so that all these orthogonal slices
  map forward to $I_y$. That is, for every $x\in f^{-1}(y)$,
  $J_xf \;\Hd^1(L_x) = \Hd^1(I_{y})$.
\item And so, if we integrate $J_xf$ over the little band
  $f^{-1}(I_y)$, doing this first in the direction orthogonal to the
  level set and then that result along the level set (a sort of gently
  nonlinear Fubini's theorem style of integration) we get that the
  result is $\Hd^1(f^{-1}(y)\cap\Omega)\cdot\Hd^1(I_y)$. (In the
  general case we would have
  $\Hd^{n-m}(f^{-1}(y)\cap\Omega)\cdot\Hd^m(C_y)$ for a tiny $m$-cube
  $C_y$.)
\end{enumerate}
The full version of the smooth co-area formula, which allows us to integrate
$g$ over the whole domain or just over level sets (separately) and put
the results together in the range, is given by
\begin{tcolorbox}
  \textbf{Co-area formula for $f:\R^n\rightarrow\R^m$, $n > m$: Version II}

  \bigskip

  If $f:\R^n\rightarrow\R^m$ is smooth, $g:\Omega\rightarrow\R$ is integrable, $\Omega\subset\R^n$, and
  $J_xf \equiv \sqrt{\det(D_xf\circ D_xf^t)}$, then
  \[ \int_\Omega g(x) \; J_xf \; dx = \int_{f(\Omega)} \left( \int_{f^{-1}(y)\cap\Omega} g(x) \; d\Hd^{n-m}x \right) \; dy \]
\end{tcolorbox}

It turns out that all this works perfectly well for the cases in which
$f$ is Lipschitz and we are mapping from an $n$-rectifiable set to an
$m$-rectifiable set. So we now look at Lipschitz maps and Rectifiable
sets after which we state the co-area formula (it is essentially the
same) for the Lipschitz case and discuss several interesting
implications.

\subsection{Lipschitz Maps}
\label{sec:lipschitz-maps}

A Lipschitz map is not only continuous, but also bounded in terms of
how far things are stretched. To be more quantitative, here is the
precise definition.
\begin{tcolorbox}
  \textbf{Lipschitz Continuous Maps}

  \bigskip

  Suppose that $f$ maps a metric space $X$ into another metric space
  $Y$. Then we say that $f$ is Lipschitz continuous if there is a
  constant $K < \infty$ such that

  \[ \rho_Y(f(x), f(y)) \leq K \; \rho_X(x,y)  \;\;\forall x,y,\in X\]
where $\rho_X$ and $\rho_Y$ are the metrics on $X$ and $Y$ respectively.
\end{tcolorbox}
In these notes $f:\Omega\subset\R^n\rightarrow\R^m$ so $f$ is
Lipschitz if and only if $|f(x)- f(y))| \leq K |x-y|$
$\forall x,y,\in X$, where the norms on each side are the Euclidean
norm of the range (left side) and domain (right side).

\begin{figure}[htp!]
\centering
\includegraphics[width=0.65\textwidth]{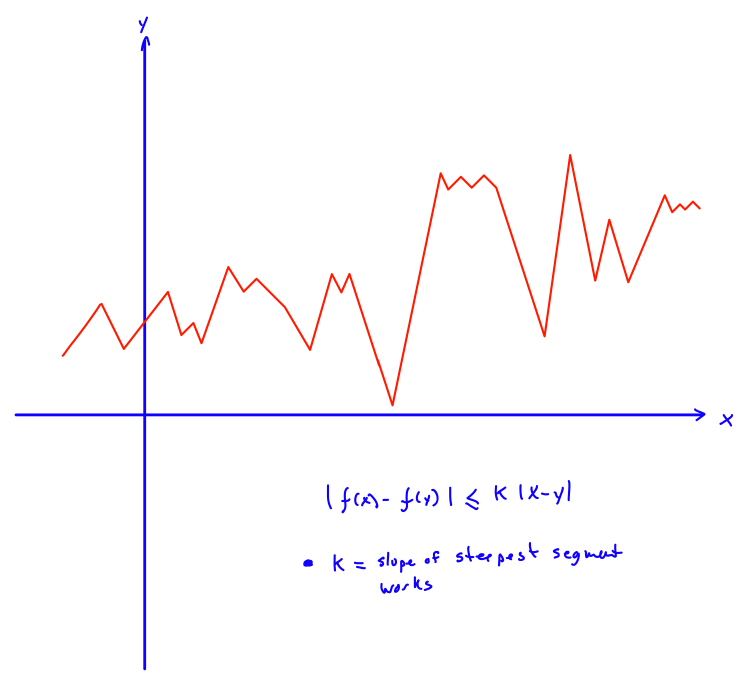} 
\caption{\label{fig:simple-lipschitz-function-fig} Lipschitz does not mean smooth!}
\end{figure}

\begin{figure}[htp!]
\centering
\includegraphics[width=0.85\textwidth]{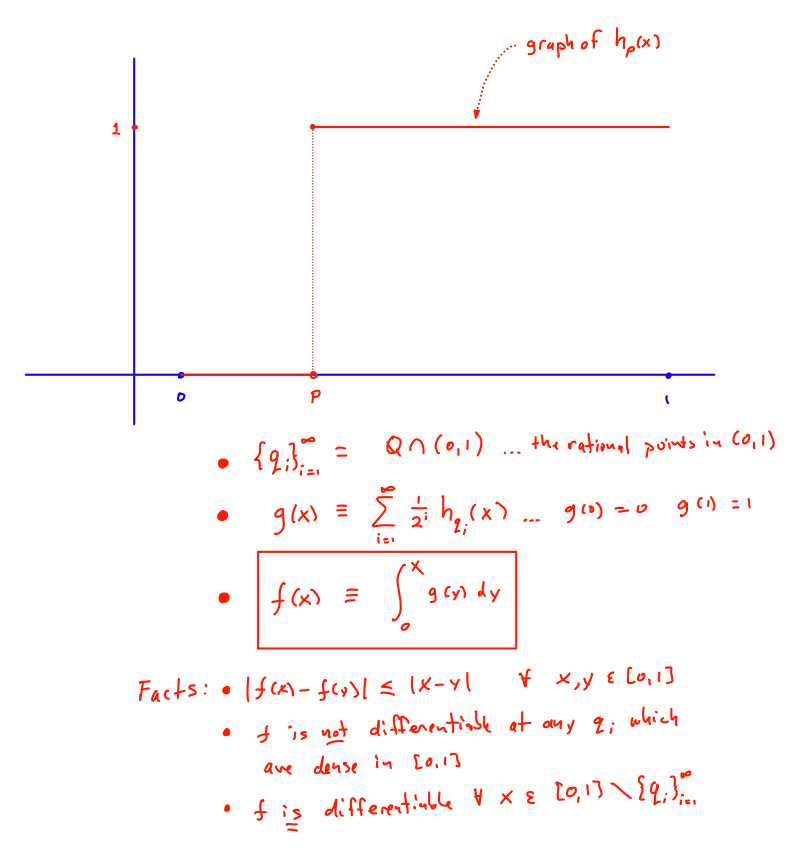} 
\caption{\label{fig:dense-non-smoothness-fig} This is really an
  implicit exercise - prove the statements made in the figure!}
\end{figure}

Lipschitz functions can be non-smooth as can be seen in
Figure~\ref{fig:simple-lipschitz-function-fig} because the only thing
that is necessary is that all secant line slope magnitudes
$\frac{|f(y)-f(x)|}{|x-y|}$ be bounded by some $K < \infty$.
In fact, with a little work, we can create an example of a Lipschitz
$f:[0,1]\rightarrow\R$ that is not differentiable on a dense subset of
$[0,1]$! See Figure~\ref{fig:dense-non-smoothness-fig} for one such
construction.

But Rademacher's Theorem tells us that no matter how hard we try,
we cannot introduce so many kinks and turns that the points in the
domain where $f$ fails to be differentiable has positive measure!

Because of this key result, we immediately know that the left hand
side of the co-area formula can be calculated since $J_xf$ is defined
almost everywhere! What about the right hand side of the formula? A
key result tells us almost every level set of $f:\R^n\rightarrow\R^m$,
$n > m$ is an $n-m$-rectifiable set. We will show this to be true
later, as a result of something we are calling ``Almost Sard's Theorem''
that follows from the co-area formula (see
Section~\ref{sec:almost-sards}), though it should already seem
plausible that the level sets minus points in those sets where the
derivative does not exist or is not full rank should be manifold like.

But before we get there, we have to explain what a rectifiable set is,
give the more general area and co-area formulas and discuss the
ramifications of the theorem including the things the theorem asserts
about Lipschitz maps.

\subsection{Rectifiable Sets}
\label{sec:rectifiable-sets}

\begin{figure}[htp!]
\centering
\includegraphics[width=0.9\textwidth]{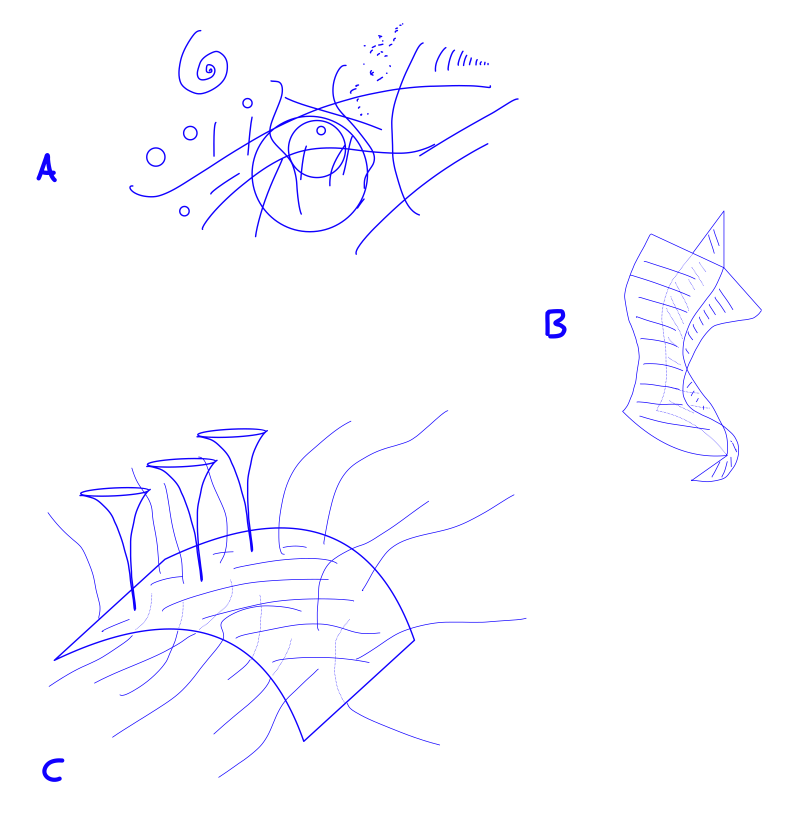} 
\caption{\label{fig:example-rectifiable-sets-fig} Here are three
  examples of rectifiable sets. $A$ is $1$-rectifiable set in $\R^2$ and
  both $B$ and $C$ are $2$-rectifiable sets in $\R^3$. In $B$, every point in
  the depicted set, except those that are in the $1$ dimensional
  ``hairs'' (which are in the $N^2_0$ for that set) have approximate tangent planes.}
\end{figure}

We finally come to the definition of rectifiability
\begin{tcolorbox}

  \textbf{Rectifiable Sets: Version I}

  \bigskip
  
  A set $M\subset\R^n$ is said to be $k$-rectifiable if
  \[M \subset \cup_{i=1}^{\infty} f_i(\R^k) \cup N^k_0\] where each of
  the $f_i$'s are Lipschitz maps from $\R^k$ into $\R^n$ and
  $\Hd^k(N^k_0) = 0$.
\end{tcolorbox}
It is a theorem that the following definition is equivalent
\begin{tcolorbox}

  \textbf{Rectifiable Sets: Version II}

  \bigskip
  
  A set $M\subset\R^n$ is said to be $k$-rectifiable if
  \[M \subset \cup_{i=1}^{\infty} f_i(\R^k) \cup N^k_0\] where each of
  the $f_i$'s are $C^1$ maps from $\R^k$ into $\R^n$ and
  $\Hd^k(N^k_0) = 0$.
\end{tcolorbox}
See Figure~\ref{fig:example-rectifiable-sets-fig} for examples of rectifiable sets.
\begin{rem}
We often work under the assumption that a $k$-rectifiable set $M$ also
satisfies $\Hd^k(M) < \infty$ or even that $M$ is both closed and
$\Hd^k(M) < \infty$.   
\end{rem}
As mentioned in previous sections, because of the ``almost-everywhere
differentiable'' property, many results -- including the area and co-area
formulas -- also hold for Lipschitz maps. There is huge amount in and around
the theory of rectifiable sets in $\R^n$ (and on manifolds and in metric spaces ...).
The references in Section~\ref{sec:reference-comments} include places to go to
begin the exploration of these ideas.

Before moving to the generalized co-area formula and its very interesting implications,
we mention one very important theorem.
\begin{tcolorbox}
  \textbf{Rectifiability = measure-theoretically flat}

  \bigskip
  
  A set $M\subset\R^n$ satisfying $\Hd^k(M\cap K) < \infty$ for any
  compact $K\subset\R^n$ is $k$-rectifiable if and only it it has
  approximate $k$-dimensional tangent planes at $\Hd^k$-almost every
  point in $M$
\end{tcolorbox}
What is an approximate tangent plane?

\begin{tcolorbox}
  \textbf{Approximate Tangent Planes}

  \bigskip

We will say that $M\subset\R^n$ has the $k$-dimensional subspace
$T\subset\R^n$ as an approximate tangent plane at the point $p$ if
\[\int_{\eta_{p,r}(M)} \phi(x) d\Hd^kx \rightarrow_{r\rightarrow 0} \int_T \phi(x) d\Hd^kx\]
where
\[ \eta_{p,r}(M) = \frac{M-p}{r}. \]
and $\phi$ is an compactly supported $C^\infty$ function mapping
$\R^n$ to $\R$.  
\end{tcolorbox}

This takes a bit to grok\footnote{From the Wikipedia article on grok: Grok is
  a neologism coined by the American writer Robert A. Heinlein in his
  1961 science fiction novel Stranger in a Strange Land. The Oxford
  English Dictionary summarizes the meaning of grok as ``to understand
  intuitively or by empathy, to establish rapport with'', and ``to
  empathize or communicate sympathetically (with); also, to experience
  enjoyment''} if you have not already seen it. The thing to focus your
effort on is understanding the map $\eta_{p,r}$. This is the zooming
into $M$ at the point $p$ that you already, intuitively, know has to
be central to the definition of a tangent approximation.

\begin{tcolorbox}
  \textbf{Approximate Tangent Planes, Intuitively}

  \bigskip

  The basic idea is that if we shift the point $p$ to the origin and
  then dilate the set by dividing by $r$ and let $r$ go to $0$, we
  will zoom into $M$ at $p$. If the changing value of the integral on
  the left converges to the integral on the right, and does this no
  matter what ``test function'' $\phi$ we choose, it says that, in the
  limit, as $r\rightarrow 0$, whatever difference there is between the
  zoomed in set and the plane $T$ is invisible to integration over
  those sets ... the set differences are invisible ``measure
  theoretically''.
\end{tcolorbox}

To master the idea of approximate tangent planes, convince yourself
that, in the case of the rectifiable set \textbf{C} shown in
Figure~\ref{fig:example-rectifiable-sets-fig}, the 2-dimensional
approximate tangent planes exist at all points except (1) at the boundary
points (the three circles from the cusps and the boundary of the
``bent'' rectangle) and (2) at points on the 1-dimensional lines that
are away from the cusps and away from the bent rectangle.

In the last two subsections of this section on area and co-area
formulas, we will explore rectifiability a bit more and make a few
notes on the references that go much deeper. Now, on to the general
area and co-area formulas.

\subsection{The Area and Co-area Formulas in the nonsmooth case}
\label{sec:area-and-coarea-generally}

Now that we have a bit of a feel for what Lipschitz maps and
rectifiable sets are like, we can write down the more general versions
which are essentially the same as the other ones you have already
seen. In the next section we will explore the non-trivial implications
of having the co-area formula hold true for maps that are merely
Lipschitz.

\begin{tcolorbox}
  \textbf{Area formula for $f:\R^n\rightarrow\R^m$, $n \leq m$ - Nonsmooth Case}

  \bigskip

  If $f:\R^n\rightarrow\R^m$ is Lipschitz, $\Hd^0(E)$, the
  $0$-dimensional Hausdorff measure of $E$, is the number of points in
  $E$, $\Omega\subset\R^n$, $g:\Omega\rightarrow\R$ is
  $\Hd^k$-integrable and
  $J_xf \equiv \sqrt{\det(D_xf^t\circ D_xf)}$, then
  \[ \int_\Omega g(x) J_xf \; dx = \int_{f(\Omega)} \left( \sum_{x\in f^{-1}(y)\cap\Omega} g(x) \right) \; d\Hd^ny \]
  noting that in the case that g = 1, we recover
    \[ \int_\Omega J_xf \; dx = \int_{f(\Omega)} \Hd^0(f^{-1}(y)\cap\Omega) \; d\Hd^ny \]
\end{tcolorbox}

\begin{tcolorbox}
  \textbf{Co-area formula for $f:\Omega\subset\R^n\rightarrow\R^m$, $n > m$ - Nonsmooth Case}

  \bigskip

  If $f:\R^n\rightarrow\R^m$ is Lipschitz, $g:\Omega\rightarrow\R$ is
  integrable, $\Omega\subset\R^n$ and $J_xf \equiv \sqrt{\det(D_xf\circ D_xf^t)}$,
  then
  \[ \int_\Omega g(x) \; J_xf \; dx = \int_{f(\Omega)} \left(
      \int_{f^{-1}(y)\cap\Omega} g(x) \; d\Hd^{n-m}x \right) \; dy \]
  noting that in the case that g = 1, we recover
  \[ \int_\Omega J_xf \; dx = \int_{f(\Omega)} \Hd^{n-m}(f^{-1}(y)\cap\Omega)\; dy \]
\end{tcolorbox}

The very general case where we are mapping between rectifiable sets, and we use $\min$ and $\max$
functions to combine the two formulas into one, is given by
\begin{tcolorbox}
  \textbf{Area/Co-area formula for $f:\Omega\subset M_k\rightarrow M_l$}

  \bigskip

  If $f:\Omega\subset M_k\rightarrow M_l$ is Lipschitz, $M_k$ and $M_l$ are,
  respectively, $k$-rectifiable and $l$-rectifiable subsets of $\R^n$, $g:\Omega\rightarrow\R$ is $\Hd^k$-integrable
  and $J_xf \equiv \sqrt{\det(D_xf\circ D_xf^t)}$, then
  \[ \int_\Omega g(x) \; J_xf \; d\Hd^kx = \int_{f(\Omega)} \left( \int_{f^{-1}(y)\cap\Omega} g(x) \; d\Hd^{\max(0,k-l)}x \right) \; d\Hd^{\min(l,k)}y \]
\end{tcolorbox}

\subsection{Examples and Notes on Calculus in the Wild}

When we open the door to functions which are merely Lipschitz
continuous and sets or spaces that are merely rectifiable, we are
opening the door to an enormous amount of beautiful complexity and
wonder. Those that have seen this panorama unfold in front of them,
are never quite the same (in a good way!). But the work to see this is
such that this vision probably only emerges as a result of a very
serious immersion into this new realm - it is not something that can
be transmitted easily.

As far as I am able to see, the only thing writing like this (that you
are reading) can do is to invite someone to dive in, to commit to a
deep exploration, to a decision to find that vision for themselves.

In this last section before the references, I will start with two
simple examples and then point out a beautiful Sard's Theorem like
conclusion for Lipschitz mappings from the co-area formula. After that
I look at an eclectic sampling from this new ``calculus in the wild''
universe we have opened up.

\subsubsection{Two Examples}
\label{sec:two-examples}

While applications of the area and co-area formulas abound, perhaps
the first two (that are always encountered in the typical training that
all scientists who use calculus) are (1) the areas of graphs and (2)
integration of radially symmetric functions.

\noindent \textbf{Areas of Graphs: The Area Formula}

If $f:\R^n\rightarrow\R$ define
$F(x)\equiv (x,f(x)) \in \R^n\times\R$.  Now, for any set
$\Omega\subset\R^n$, we have that $F(\Omega)$ is the graph of $f(x)$
over $\Omega$. A natural question that is asked and answered in the
calculus course that all physical science students take, is, given
$\Omega\subset\R^n$ what is the ``area'' (i.e. the n-volume) of the graph
$F(\Omega)\subset\R^{n+1}$? It is ...
\[  \Hd^n(F(\Omega)) = \int_{\Omega} \sqrt{1 + \nabla f\cdot\nabla f} dx \]
Where is the area formula here? Let's write out the area formula for this map
\[ \int_{\Omega} J_xF \;dx = \int_{F(\Omega)} \Hd^0(F^{-1}(y)) d\Hd^ny  \]
but then we notice that $\Hd^0(F^{-1}(y)) = 1$ on all of $F(\Omega)$ and so we
can simplify to 
\[ \int_{\Omega} J_xF \;dx = \int_{F(\Omega)} d\Hd^ny  \]
which simplifies further to
\[ \int_{\Omega} J_xF \;dx = \Hd^n(F(\Omega)) \]
which is the same as
\[ \Hd^n(F(\Omega)) = \int_{\Omega} J_xF \;dx \]
and we are done if we can show that $J_xF = \sqrt{1 + \nabla f\cdot\nabla f}$.
But $D_xF$ is $n+1$ by $n$ matrix 
\[  \left[
\begin{array}[htp!]{llll}
 1 & 0 & \cdots & 0\\
 0 & 1 & \cdots & 0\\
  \vdots & \vdots & & \vdots \\
  0 & 0 & \cdots & 1 \\
  f_{x_1}& f_{x_2}& \cdots & f_{x_n}
\end{array}
\right].
\]
Now, calculating $D_xF^t \circ D_xF$ we get

\[  D_xF^t \circ D_xF = \left[
\begin{array}[htp!]{llll}
 1 & 0 & \cdots & 0\\
 0 & 1 & \cdots & 0\\
  \vdots & \vdots & & \vdots \\
  0 & 0 & \cdots & 1 
\end{array}
\right] +  \left[
\begin{array}[htp!]{llll}
 f_{x_1}f_{x_1} & f_{x_1}f_{x_2}& \cdots & f_{x_1}f_{x_n} \\
 f_{x_2}f_{x_1} & f_{x_2}f_{x_2} & \cdots & f_{x_2}f_{x_n}\\
  \vdots & \vdots & & \vdots \\
  f_{x_n}f_{x_1} & f_{x_n}f_{x_2} & \cdots & f_{x_n}f_{x_n} 
\end{array}
\right].\]
This can be simplified to

\[  \left[
\begin{array}[htp!]{llll}
 1 & 0 & \cdots & 0\\
 0 & 1 & \cdots & 0\\
  \vdots & \vdots & & \vdots \\
  0 & 0 & \cdots & 1 
\end{array}
\right] +  \left[
\begin{array}[htp!]{l}
 f_{x_1}\\
 f_{x_2}\\
  \vdots\\
  f_{x_n} 
\end{array}
\right]
\left[
\begin{array}[htp!]{llll}
  f_{x_1} & f_{x_2} & \cdots & f_{x_n} 
\end{array}
\right] = I_n + \nabla f \cdot (\nabla f)^t.\]
where the last term is the \textit{outer product} of the
gradient and its transpose.

Now we choose an orthonormal basis $\{u_1,u_2, ... u_n\}$ such that
$u_n = \frac{\nabla f}{|\nabla f|}$, the unit vector in the direction
of $\nabla f$. Let U be the orthogonal matrix whose columns are these
basis vectors.

\begin{eqnarray*}
  I_n + \nabla f \cdot (\nabla f)^t &=& U\circ U^t\circ\left( I_n + \nabla f \cdot (\nabla f)^t\right)\circ U\circ U^t\\
                                    &=& U\circ \left(U^t\circ\left( I_n + \nabla f \cdot (\nabla f)^t\right)\circ U\right)  \circ U^t\\
   &=& U\circ \left[
\begin{array}[htp!]{llll}
 1 & 0 & \cdots & 0\\
 0 & 1 & \cdots & 0\\
  \vdots & \vdots & & \vdots \\
  0 & 0 & \cdots & 1+|\nabla f|^2 
\end{array}
\right] \circ U^t
\end{eqnarray*}

We therefore conclude that

\begin{eqnarray*}
\sqrt{\det(D_xF^t \circ D_xF)} &=& \sqrt{\det\left( U\circ \left[
\begin{array}[htp!]{llll}
 1 & 0 & \cdots & 0\\
 0 & 1 & \cdots & 0\\
  \vdots & \vdots & & \vdots \\
  0 & 0 & \cdots & 1+|\nabla f|^2 
\end{array}
                   \right] \circ U^t \right) }\\
  &=& \sqrt{ (\det(U)) (1+\nabla f\cdot\nabla f) (\det(U^t))  }\\ 
  &=& \sqrt{1+\nabla f\cdot\nabla f}
\end{eqnarray*}

\begin{figure}[htp!]
\centering
\includegraphics[width=0.65\textwidth]{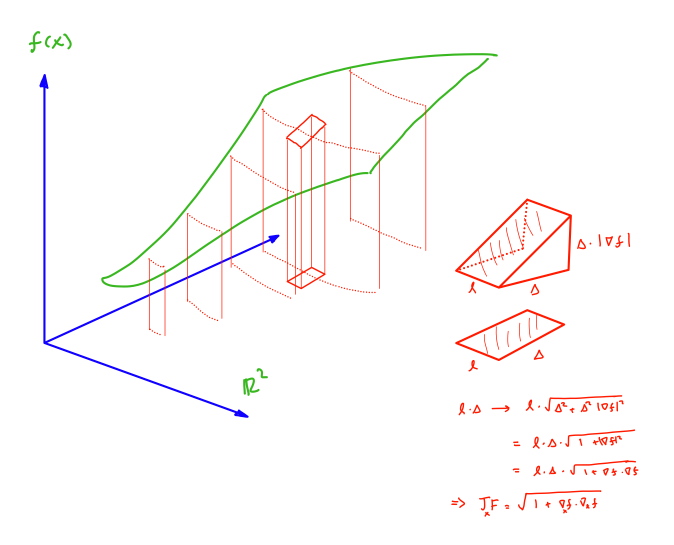} 
\caption{\label{fig:graph-volumes-fig} An illustration of the direct
  geometric calculation verifying
  $J_xF = \sqrt{1 + \nabla f\cdot\nabla f}$ in the case that $n=2$}
\end{figure}

There is an easy geometric route to this fact. Figure~\ref{fig:graph-volumes-fig} is an
illustration of this when $n=2$.

\begin{rem}
  We can also get the $n$-volume of the span of the n columns of
  $D_xF$ using the generalized Pythagorean theorem (see Chapter 3 of
  Evans and Gariepy~\cite{evans-2025-1}) to arrive at
  $J_xF = \sqrt{1 + \nabla f\cdot\nabla f}$.
\end{rem}

\noindent \textbf{Integrating Radially Symmetric Functions: The Co-area Formula}

When integrating a function $f(x)$ over $\R^n$ and $f$ depends only on
$r = \sqrt{x_1^2 + x_2^2 + \cdots + x_n^2}$, the integral can be
rewritten\footnote{the $\omega(n)$ in this integral is the $n$-volume
  of the unit ball in $\R^n$} as
\[\int_{\R^n} f(x) dx = \int_{\{r \geq 0\}} f(r) n\omega(n)r^{n-1}
  dr,\] something quite familiar to anyone who has taken a few courses
in physics, though few recognize this as the co-area formula in
action.

To see this, we start by noting that we are integrating over the level
sets of the distance from the origin $F(x) \equiv d(x,E)$ where
$E = \{0\}$. Now we recall or figure out that any distance function
has a gradient of length $1$ almost everywhere outside of $E$. So in
our case, we get that that $J_xF = 1$ except at the origin. We note
also that $F^{-1}(r)$ = the sphere of radius $r$ centered at the
origin and that $F(\R^n) = [0,\infty)$ so that the co-area formula
becomes
\begin{eqnarray*}
  \int_{\R^n} f(x) J_xF dx &=& \int_{F(\R^n)} \left(\int_{F^{-1}(r)} f(x) d\Hd^{n-1}x\right) dr\\
  \int_{\R^n} f(x)  dx &=& \int_0^\infty \left(\int_{\partial B(0,r)} f(x) d\Hd^{n-1}x\right) dr\\
  \int_{\R^n} f(x)  dx &=& \int_0^\infty f(r)\;n\omega(n)\;r^{n-1} dr
\end{eqnarray*}
where, again, $\omega(n)$ = the $n$-volume of the unit ball in $\R^n$,
(which implies that the $n-1$-volume of the sphere of radius $r$ in $\R^n$
is $n\omega(n)r^{n-1}$).

\begin{rem}
  \label{rem:nonlinear-fubini}
  In general, if $g:\R^n\rightarrow\R$, $\Omega\subset\R^n$,
  $F(x)\equiv d(x,\Omega)$ is the distance from $x$ to $\Omega$, and
  $E\subset\Omega^c$ we get that
  \[ \int_E g(x) dx = \int_0^\infty \left(\int_{F^{-1}(y)} g(x) d\Hd^{n-1}x\right) ds\]
a
  nonlinear version of Fubini's theorem! In the case that $g(x) = 1$, we get
  \[ \Hd^n(E) = \int_0^\infty \Hd^{n-1}(F^{-1}(s)) ds)\] 
\end{rem}

\subsubsection{Almost Sard's Theorem}
\label{sec:almost-sards}

Now we observe that if we define
$A = \{x \;| \;J_xF = 0\} \cup \{x \;| \;D_xF \text{ does not exist
}\}$ then we get that

\begin{eqnarray*}
  0 &=& \int_A J_xF dx \\
    &=& \int_{F(A)} \Hd^{n-m}(F^{-1}(y)\cap A) dy\\
    &=& \int_{R^m} \Hd^{n-m}(F^{-1}(y)\cap A) dy 
\end{eqnarray*}
implying that for any Lipschitz map $F:\R^n\rightarrow\R^m$ and for all but a measure
zero set of $y$ in the range space,

\[\Hd^{n-m}(F^{-1}(y)\cap A ) = 0\]

which should be compared to Sard's conclusion that for any smooth map
$F:\R^n\rightarrow\R^m$ and for all but a measure zero set of $y$ in the
range space

\[ F^{-1}(y)\cap A  = \emptyset.\]

\begin{rem}
  Finally, we can see that because 
  \[ \Hd^m(\{y \; | \Hd^{n-m}(F^{-1}(y)\cap A ) \neq 0 \}) = 0, \] we
  know that if $w$ is in the complement of this measure 0 set of ``bad
  values'' in the range, the corresponding level set $L_w = F^{-1}(w)$
  has at most some junk set $N_{w}$ (where the either the derivative
  does not exist or is not full rank) with $\Hd^{n-m}(N_{w}) =
  0$. Then, for any $x\in L_w$ that is not in $N_{w}$, $F$ has a full
  rank derivative $D_xF$. The null space of the linear operator $D_xF$
  is therefore the tangent plane for $L_x$ at $x$. By the
  ``rectifiability = measure-theoretically flat'' fact from above, we
  conclude that for all the good values $w$, the level set $L_w$ is an
  $n-m$-rectifiable subsets of the domain.
\end{rem}

\subsubsection{Level sets of the Distance Function}
\label{sec:level-distance-function}

Here is a somewhat surprising (at first glance) fact - the distance
function to any compact subset of $\R^n$ has rectifiable level sets for any
level $\alpha > 0$!

\begin{figure}[htp!]
\centering
\includegraphics[width=0.85\textwidth]{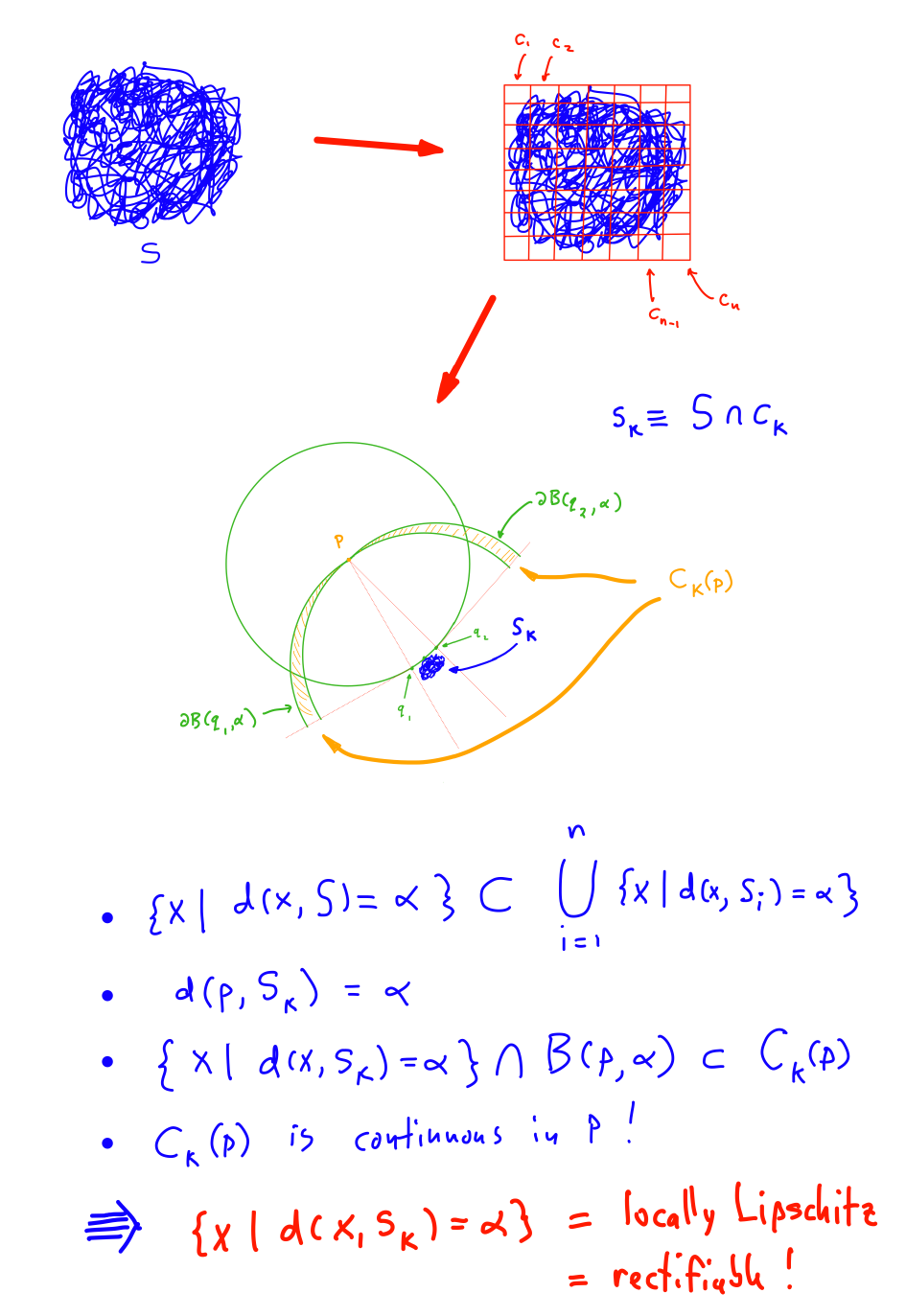} 
\caption{\label{fig:level-sets-of-distance-functions-are-rectifiable-fig}
  The key construction in proving that level sets of distance
  functions are rectifiable.}
\end{figure}

Figure~\ref{fig:level-sets-of-distance-functions-are-rectifiable-fig}
gives the correct insights you need to prove this. As far as I can remember, either
a conversation with Bill Allard, or a note in one of Chazal et al.'s papers, was where I first
saw this simple argument.
The crux of the matter is that this curved cone, shown in yellow
changes continuously as we move around the $\alpha$ level set of the
distance function from $S_k$. We can use this to get that that level
set lives in a collection of pieces which are Lipschitz graphs. (There
is some work to see this, but what is shown in the figure is enough,
with some added work, to get you there.)

\subsubsection{A Rectifiable Measure}
\label{sec:rectifiable-measure}

\begin{figure}[htp!]
\centering
\includegraphics[width=0.45\textwidth]{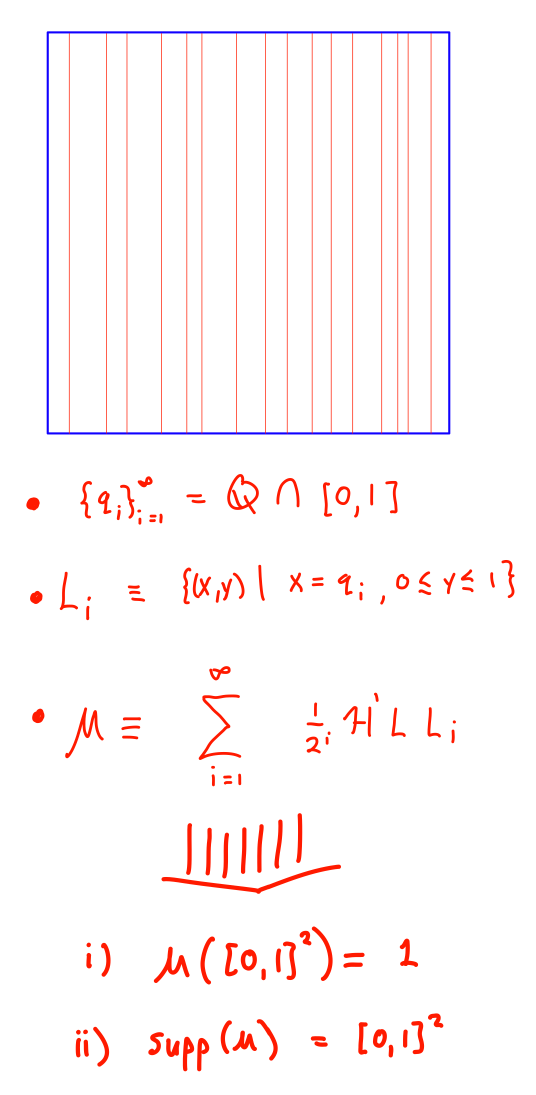} 
\caption{\label{fig:rectifiable-measure-fig} The measure $\mu$ uses
  non-integral densities to tame a rectifiable set that is not locally
  finite.}
\end{figure}

Figure~\ref{fig:rectifiable-measure-fig} shows the construction of a
``nice'' rectifiable measure from a rectifiable set that does not have
the local tangent plane property because it is not locally finite.
But with the addition of weights (or densities) this set is tamed and
now for any point $x\in L_i$, we get an approximate tangent plane with
density $\frac{1}{2^i}$. That is
\[\int_{\R^2} \phi(x) \;d\eta_{p,r}(\mu) \underset{r\rightarrow 0}{\rightarrow} \int_{L_i} \phi(x) \;d\left(\frac{1}{2^i}\myell\Hd^1\right)x\]
where, for any measurable $E$,
\[ \eta_{p,r}(\mu)(E) \equiv \frac{\mu(rE + p))}{r}. \] and as before
$\phi$ is an compactly supported $C^\infty$ function mapping $\R^2$ to
$\R$.

\begin{rem}[Tangent Measures and approximate tangent planes]
  Suppose that  $\{r_i\}_{i=1}^{\infty}$ converges monotonically to $0$
  and that $\alpha$ is a non-negative real number. Then a limit of
  \[ \eta_{p,r_i}(\mu)(E) \equiv \frac{\mu(r_iE + p))}{r_i^\alpha} \]
  is a tangent measure of $\mu$ at $p$. (There can be many different
  tangent measures at a point in the support of a measure.) In the
  case that every monotonic sequence generates the same limit measure
  \textit{and} that limit is equal to $\beta \Hd^k\myell L$ where $L$
  is some $k$-dimensional subspace of $\R^n$ and $\beta$ is some
  positive real number, we say that $\mu$ has $L$ as an
  approximate tangent plane with density $\beta$.
  
  Intuitively, we are zooming into the measure at $p$ by scaling space
  by $r$ and then compensating by scaling the measure to reverse the
  scaling of the measure induced by the dilation of space. The
  $\alpha$ that gives us a non-zero and non-infinite result will be the
  dimension of the measure at that point.
\end{rem}

\subsubsection{Local Approximation and Densities}
\label{sec:density}

Coming back to one of the motivating questions at the beginning of this section,
we encountered the reduced boundary. In order to discuss this, we need the notion
of the density of a set.

\begin{figure}[htp!]
\centering
\includegraphics[width=0.85\textwidth]{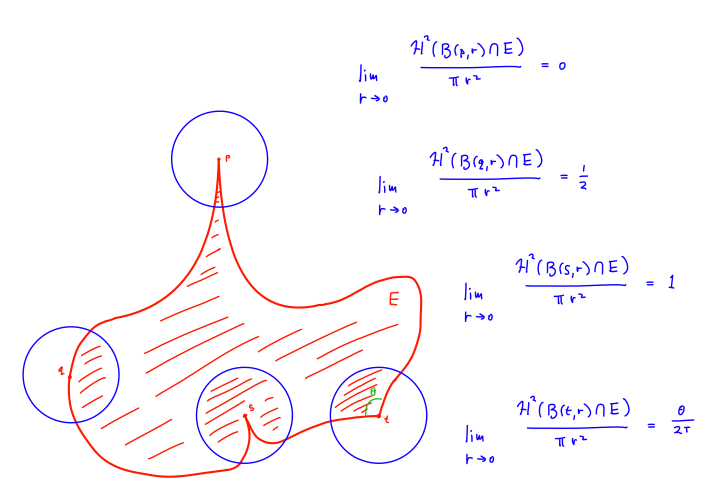} 
\caption{\label{fig:density-examples-1-fig} Densities illustrated with a set in $\R^2$}
\end{figure}

Figure~\ref{fig:density-examples-1-fig} illustrates the fact that the 2 dimensional density of a set at a point
on the topological boundary of a set need not be $\frac{1}{2}$.
Defining
\[\theta^{k}_*(E,x) \equiv \liminf_{r\rightarrow 0}\frac{\Hd^k(E\cap B(x,r))}{\omega(k)r^k}\]
\[\theta^{k,*}(E,x) \equiv \limsup_{r\rightarrow 0}\frac{\Hd^k(E\cap B(x,r))}{\omega(k)r^k}\]
and 
\[\theta^{k}(E,x) \equiv \lim_{r\rightarrow 0}\frac{\Hd^k(E\cap B(x,r))}{\omega(k)r^k}\]
when this limit exists, we have that one of the conditions to be a
point in the reduced boundary of a set $E\subset\R^k$ if for
$\theta^{k}(E,x) = \frac{1}{2}$. We define the measure theoretic
boundary  of a set $E\subset\R^k$ to be the points where both
\[\theta^{k,*}(E,x) > 0\]
and
\[\theta^{k,*}(E^c,x) > 0\]
are true. Here, $E^c$ is the complement of $E$, i.e. $\R^k\setminus E$
\begin{rem}
  Reminder: I use $\Hd^k$ even when $\mathcal{L}^k$ makes sense,
  because, when Lebesgue measure makes sense, the Hausdorff measure
  and the Lebesgue measure are identical.
\end{rem}

\subsubsection{Many Different Boundaries}
\label{sec:boundaries}

\begin{figure}[htp!]
  \centering
  \includegraphics[width=0.85\textwidth]{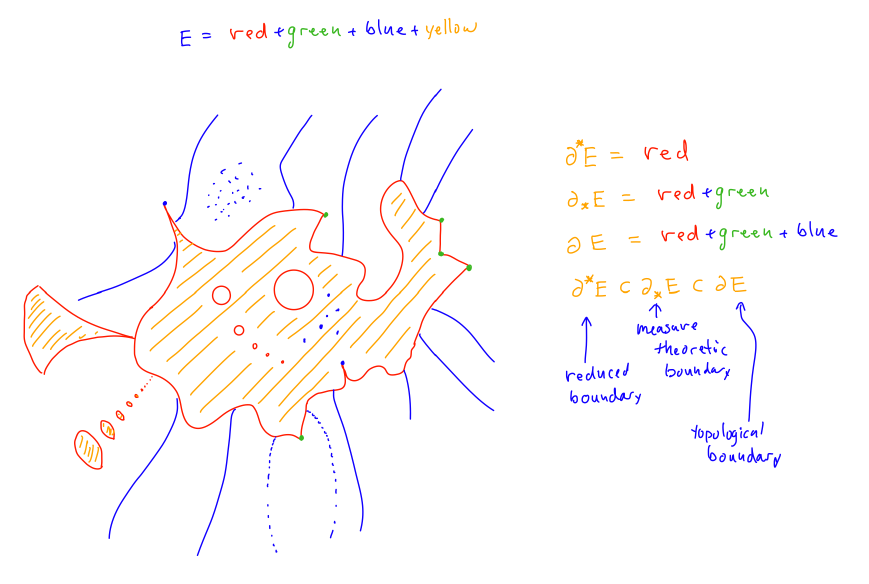}
  \caption{\label{fig:reduced-measure-theoretic-topological-boundary-fig}
    Topological, measure theoretic and reduced boundaries for a set in
    $\R^2$.}
\end{figure}

Mentioned in the opening of this section, the reduced boundary is
something that arises in the study of sets of finite
perimeter. Figure~\ref{fig:reduced-measure-theoretic-topological-boundary-fig}
illustrates the different notions of boundary on a subset of $\R^2$.

\newpage

\section{Integrating the Gaussian Curvature: Gauss-Bonnet}
\label{sec:gauss-bonnet}

We now put together the alternative version of the area formula from
Section~\ref{sec:two-area-formulas}, the determinant for normal flow
in Section~\ref{sec:normal-higher-dimensional} and what we learned
about the degree of a map in Section~\ref{sec:degree-theory} to get a
classical theorem in differential geometry for co-dimension-1
submanifolds of $\R^n$.

\subsection{Smoothly Homotopic $n-1$-Submanifolds}
\label{sec:gauss-bonnet-spheres}

All the previous work can be collected and turned into a proof of a
Gauss-Bonnet theorem for co-dimension 1 submanifolds in $\R^n$.

First there is the determinant of the Gauss map from
Section~\ref{sec:gauss-in-n-dim}, recalled here again
\begin{tcolorbox} Suppose that $M$ is an n-1 dimensional manifold in
  $\R^n$. Then the determinant of the derivative of the Gauss map
  $G:M\rightarrow\mathcal{S}^{n-1}$ at $x$ is given by
  \[ \det(D_xG) = \Pi_{i=1}^{n-1} \kappa_i(x) \]
where the $\kappa_i(x)$ are the principal curvatures at $x$.
This is also known as the Gauss curvature of $M$ at $x$.
\end{tcolorbox}

Next, in Section~\ref{sec:homotopy-invariance-n-dimensions} we looked closely at the fact that
the degree of maps between manifolds are invariant under smooth homotopies
concluding that
\begin{tcolorbox}
  \textbf{Degree Invariance for maps $f:\Omega\subset\R^n\rightarrow\R^n$}

  \bigskip

  Suppose that $H:\Omega\times[0,1]\rightarrow\R^n$ is a smooth
  homotopy between the maps $g:\Omega\rightarrow\R^n$ and
  $f:\Omega\rightarrow\R^n$, i.e. $H(\cdot,0) = g$ and
  $H(\cdot,1) = f$. Then, for all $y$ in the range space $\R^n$ such
  that $y\not\in H(\partial\Omega,t)$ for any $t\in [0,1]$, we have
  that
  \[ \deg(H(\cdot,t),\Omega, y) \text{ does not depend on }
    t \] (Here we have assume that we have extended the degree to
  values that are not regular as suggested at the end of
  section~\ref{sec:1-d-homotop-invariance} so that the degree is
  defined for all $t$ on all of the complement of
  $\cup_{t\in[0,1]}H(\partial\Omega,t)$ )
\end{tcolorbox}
(The subsection~\ref{sec:c11-spheres} illustrates this for degree of
the Gauss map for 1-manifolds smoothly homotopic to the 1-sphere.)
\begin{rem}
  We note that the invariance of degree under homotopy holds for
  n-manifolds and if they do not have boundaries, then we know that
  the degree is invariant under the homotopy at all points in the
  range manifold!
\end{rem}

Next we recalled, in Section~\ref{sec:area-review} the version of the
area formula we use here is
\begin{tcolorbox}
  \textbf{Mapping Degree Version of the Area formula}

  \bigskip
  
  \[ \int_\Omega \det(D_xf) dx = \int_{f(\Omega)} \deg(f,\Omega,y)  dy \]
where $\Omega\in\R^n$ and $f:\R^n\rightarrow\R^n$ is Lipschitz.
\end{tcolorbox}

Putting all this together we get

\begin{tcolorbox}
  \textbf{Gauss-Bonnet Theorem}\\
  \smallskip
  
  If $M$ and $N$ are smooth $n-1$-submanifolds in $\R^n$ and $M$ is smoothly
  homotopic to $N$, then
  \[\int_M  \Pi_{i=1}^{n-1} \kappa_i  \;d\Hd^{n-1}(x) = \int_N \Pi_{i=1}^{n-1} \kappa_i \;d\Hd^{n-1}(x)\]
  and in particular, if $N$ is smoothly homotopic to the $n-1$-sphere in
  $\R^n$, then
  \[ \int_N \Pi_{i=1}^{n-1} \kappa_i \; d\Hd^{n-1}(x) = n \omega(n)
    \text{, the $n-1$-measure of the unit sphere in } \R^n\]
\end{tcolorbox}

\begin{proof}
  $  $
  \begin{enumerate}
  \item Suppose that $H(\cdot,t)$ is a smooth (orientation
    preserving) homotopy mapping $M\subset\R^n$ into $\R^n$ and that
    $H(\cdot,0)= id$ (the identity) and $N = H(M,1)$ is an embedding
    of $M$.
  \item Let $G$ be the Gauss map.
    $G\circ H(\cdot,t)$ is therefore a smooth homotopy mapping $M$ into $\Sp^{n-1}$
    and $D(G\circ H) = DG\circ DH$
        and $\det(D(G\circ H)) = \det(DG)\det(DH)$.
      \item Because $H(\cdot,0)$ is the identity, the degree of $\deg(G\circ H(\cdot,0), M,y) = \deg(G,M,y)$
      \item\label{step:homotopy-detail-preserve} Because $H$ is orientation preserving, we have that
        \begin{eqnarray*}
          \deg(G,M,y) &=& \deg(G\circ H(\cdot,0), M,y) \text{ (by previous step) }\\
                      &=& \deg(G\circ H(\cdot,1), M,y) \text{ (by degree invariance under homotopy) }\\
                      &=&   \sum_{x\in(G\circ H(\cdot,1)^{-1}(y)}   \sign(\det(DG_{H(x,1)})\det(D_xH(\cdot,1)))\\ 
                      &=&    \sum_{x\in(G\circ H)^{-1}(y)\subset M}   \sign(\det(DG_{H(x,1)})) \text{ (because H is orientation preserving) }\\
                      &=&    \sum_{w\in(G)^{-1}(y)\subset N}   \sign(\det(DG_{H(x,1)})) \text{ (because N is an embedding of M) }\\
                      &=&    \deg(G,N,y)
        \end{eqnarray*}
        See Figure~\ref{fig:degree-invariance-M-N} for a schematic of this step.
        \begin{figure}[htp!]
          \centering
          \includegraphics[width=0.65\textwidth]{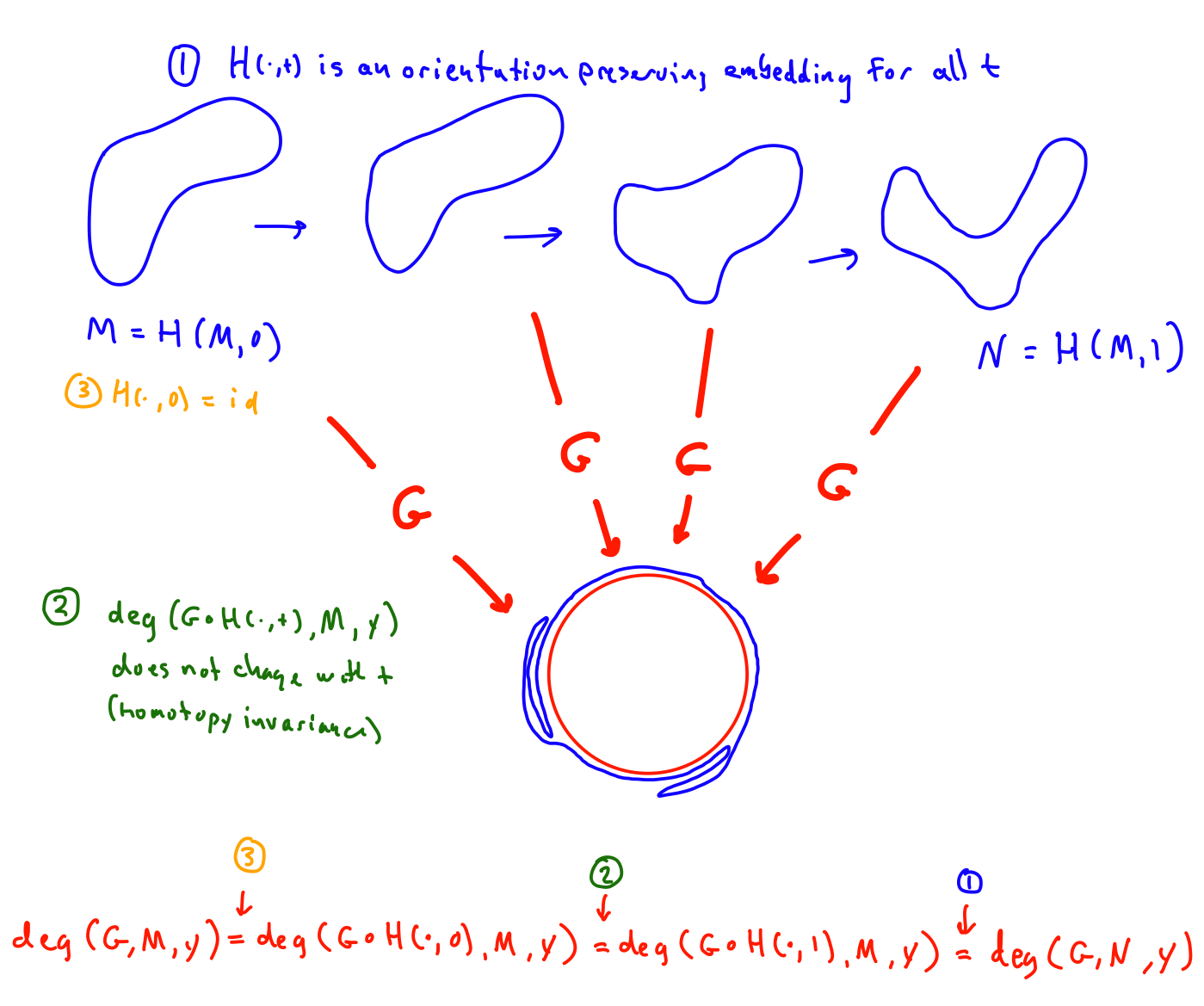}
          \caption{\label{fig:degree-invariance-M-N}}
        \end{figure}
  \item Since the determinant of $DG$ is $\Pi_{i=1}^{n-1} \kappa_i$,
    the previous step in the proof
    (step~\ref{step:homotopy-detail-preserve}) plus the alternate
    version of the area formula above tells us that
    \begin{eqnarray*}
      \int_{M}  \Pi_{i=1}^{n-1} \kappa_i d\Hd^{n-1}(x) &=&  \int_M DG d\Hd^{n-1}  \\
                                                       &=& \int_{\Sp^{n-1}}  \deg(G,M,y)  d\Hd^{n-1}(y) \text{ (area formula) }\\
                                                       &=& \int_{\Sp^{n-1}}  \deg(G,N,y)  d\Hd^{n-1}(y) \text{ (previous step in proof)}\\
                                                       &=&  \int_N DG d\Hd^{n-1}(x)  \text{ (area formula)} \\
                                                       &=& \int_{N}  \Pi_{i=1}^{n-1} \kappa_i d\Hd^{n-1}(x)
    \end{eqnarray*}
  \item Finally, because the Gaussian curvature of
    the unit sphere is 1 everywhere on the sphere, we get 
    \begin{eqnarray*}
      \int_{\Sp^{n-1}}  \Pi_{i=1}^{n-1} \kappa_i d\Hd^{n-1} &=& \int_{\Sp^{n-1}} 1\\
                                                &=& \Hd^{n-1}(\Sp^{n-1})\\
                                                &=& n\omega(n)
    \end{eqnarray*}
  \end{enumerate}
\end{proof}

\begin{rem}
  Instead of the last step, we could reason as follows ... using what
  we have already encountered, we know that the Gauss map on the
  sphere is the identity map of the sphere to the sphere and therefore
  has degree 1 everywhere.
    \begin{eqnarray*}
      \int_{\Sp^{n-1}}  \Pi_{i=1}^{n-1} \kappa_i \; d\Hd^{n-1}(x) &=& \int_{\Sp^{n-1}}\det(D_xG) \; d\Hd^{n-1}(x)\\
                                                                  &=&  \int_{\Sp^{n-1}} \deg(G,\Sp^{n-1},y) \; d\Hd^{n-1}(y)\\
                                                                  &=&    \int_{\Sp^{n-1}} 1 \; d\Hd^{n-1}(y)\\
                                                                  &=&     \Hd^{n-1}(\Sp^{n-1})\\
                                                                  &=& n\omega(n)
    \end{eqnarray*}
    and, because the sphere is perfectly symmetric (implying that
    $\Pi_{i=1}^{n-1} \kappa_i$ is constant), we have calculated -- in
    an unnecessarily and very complicated way -- that the Gaussian
    curvature of the unit sphere is 1!
\end{rem}
\subsection{Compact 2-dimensional Submanifolds of $\R^3$}
\label{sec:2-manifold-gauss-bonnet}

The previous section lets us know that the integral of the Gaussian
curvature over a manifold is known if this is known for a single member
of the equivalence class of submanifolds that are homotopically
equivalent. We used that to get that the integral of the Gaussian
curvature over manifolds smoothly equivalent to the $n-1$ sphere is
$n\omega(n)$.

In this section we show that for compact $2$-manifolds, that integral is
always is one of the numbers $\{4\pi, 0 -4\pi, -8\pi, -12\pi, ...\}$.

Using two facts,
\begin{enumerate}
\item homotopically equivalent co-dimension 1 submanifolds have the same integral of Gaussian curvature (the theorem we just proved), and
\item the only orientable 2-manifolds in $\R^3$ are the 2-sphere, the torus, the two hole ``torus'', the three hole ``torus'', etc.,
\end{enumerate}
we need only compute that integral for the sphere (we already
did that above!) and an n-hole torus (or, if you prefer, a sphere with
n-handles).

\begin{figure}[htp!]
  \centering
  \includegraphics[width=0.65\textwidth]{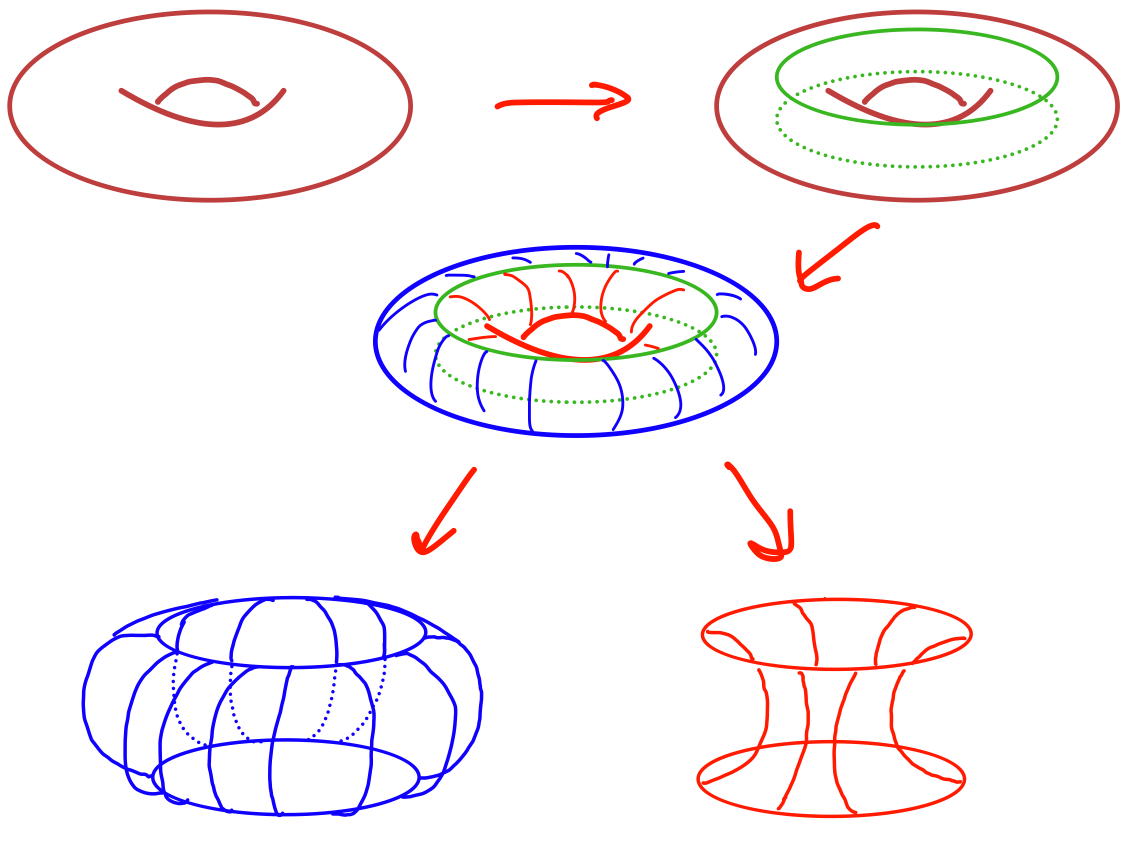}
  \caption{\label{fig:torus-take-apart} We partition the torus into
    two pieces that are each mapped onto the entire unit sphere by the
    Gauss map G. (Actually, denoting the red and blue pieces,
    respectively, $I$ and $O$, neither $\Sp^2\setminus G(I)$ nor
    $\Sp^2\setminus G(O)$ have more than 2 points in them.)}
\end{figure}

To do this we begin with the usual 1-hole torus. See
Figure~\ref{fig:torus-take-apart}. We can partition the torus into two
pieces (The blue and red pieces at the bottom of
Figure~\ref{fig:torus-take-apart}) and the Gauss map $G$ maps each of
these onto the unit sphere (Verify this!\footnote{It is true that it
  the top horizontal circle and bottom horizontal circles are all in
  one or the other of the blue and red pieces, then the normals
  pointing straight up and down are in the range of just one of the
  pieces under G. But this is a 0-measure issue and therefore effects
  nothing we compute.})  Now convince yourself that on the inside part
(red piece), the orientation is reversed by the Gauss map.

\begin{figure}[htp!]
  \centering
  \includegraphics[width=0.65\textwidth]{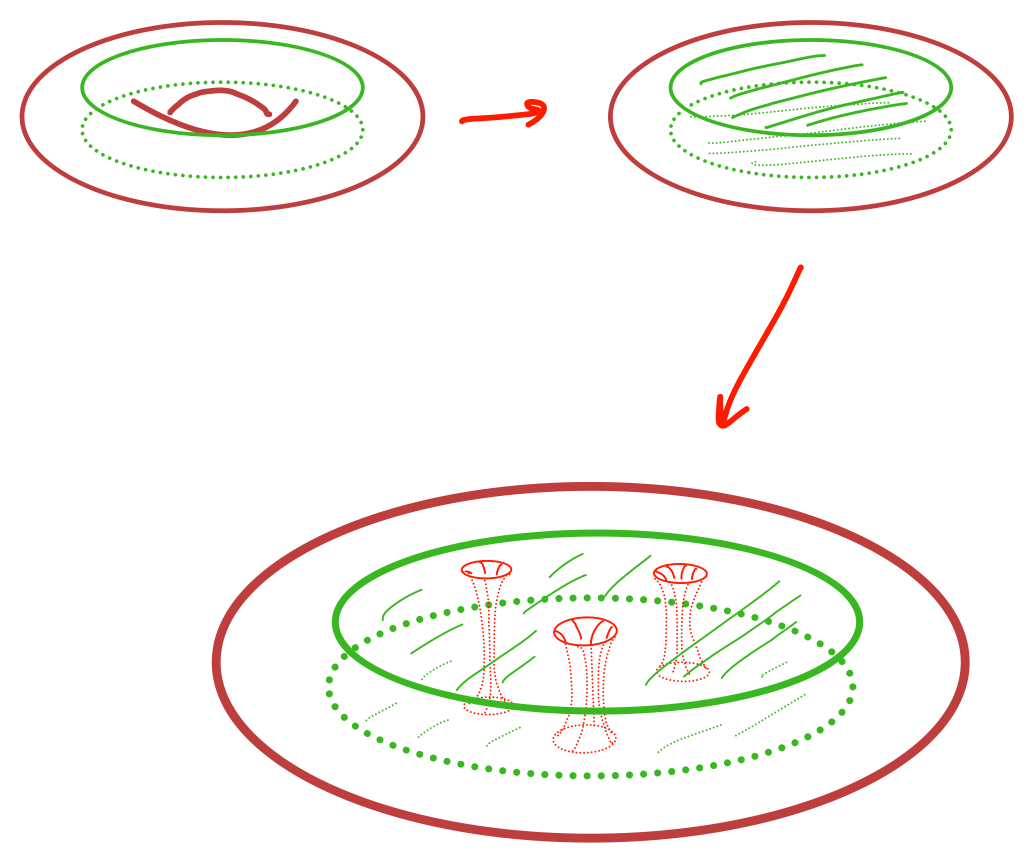}
  \caption{\label{fig:torus-sphere-three-holes} Use what we discussed
    just above, for the usual torus with one hole, to convince yourself
    the degree of the Gauss map $G$ on this 3-hole torus is exactly
    -2. The construction suggested by the figure is to cut the torus
    on the upper horizontal circle and the lower horizontal circle and
    glue in two disks to get a (topological) sphere. Then cut little
    holes and insert three skinny, scaled, inside torus pieces
    ... everything done smoothly.}
\end{figure}

Because each point of the range of G (the unit sphere) comes from two
points on the torus (except for a set with 2-dimensional measure
zero!) and one of those points comes from the outside piece and one
from the inside piece (the blue and red pieces at the bottom of
Figure~\ref{fig:torus-take-apart}), we have one point in $G^{-1}(y)$
where $DG$ is positive and one point in $G^{-1}(y)$ where $DG$ is
negative, so the degree is zero on the range of $G$, $\Sp^2$ Thus, the
integral of the Gaussian curvature on the torus is 0.
Once we have convinced ourselves that the degree of the Gauss map on
the torus is $0$ everywhere, working out that the Gauss map on the
3-hole torus shown in Figure~\ref{fig:torus-sphere-three-holes}
has degree $-2$, is relatively simple. It is then clear that for a
torus with $N$ holes, $N = 0,1,2,3,...$, the degree is $1-N$ and the
resulting integral of the Gaussian curvature is $4\pi(1-N)$. This
yields the set of possible Gaussian curvature integrals
promised above ... $4\pi\cdot \{1,0,-1,-2,-3,... \}$.

\newpage

\section{Evolving the Volume: Tube Formulas and Reach}
\label{sec:tubular}

The beautiful tube formula giving the volume swept out by the normal
flow of a surface using what we learned in
Section~\ref{sec:normal-higher-dimensional} is now accessible to us
using what we have learned up to this point. (These ideas date back to
Steiner and Minkowski in the 19th century, yet are still of interest
in more general contexts.)

\subsection{Positive Reach}
\label{sec:reach-and-flow}

\begin{figure}[htp!]
  \centering
  \includegraphics[width=0.65\textwidth]{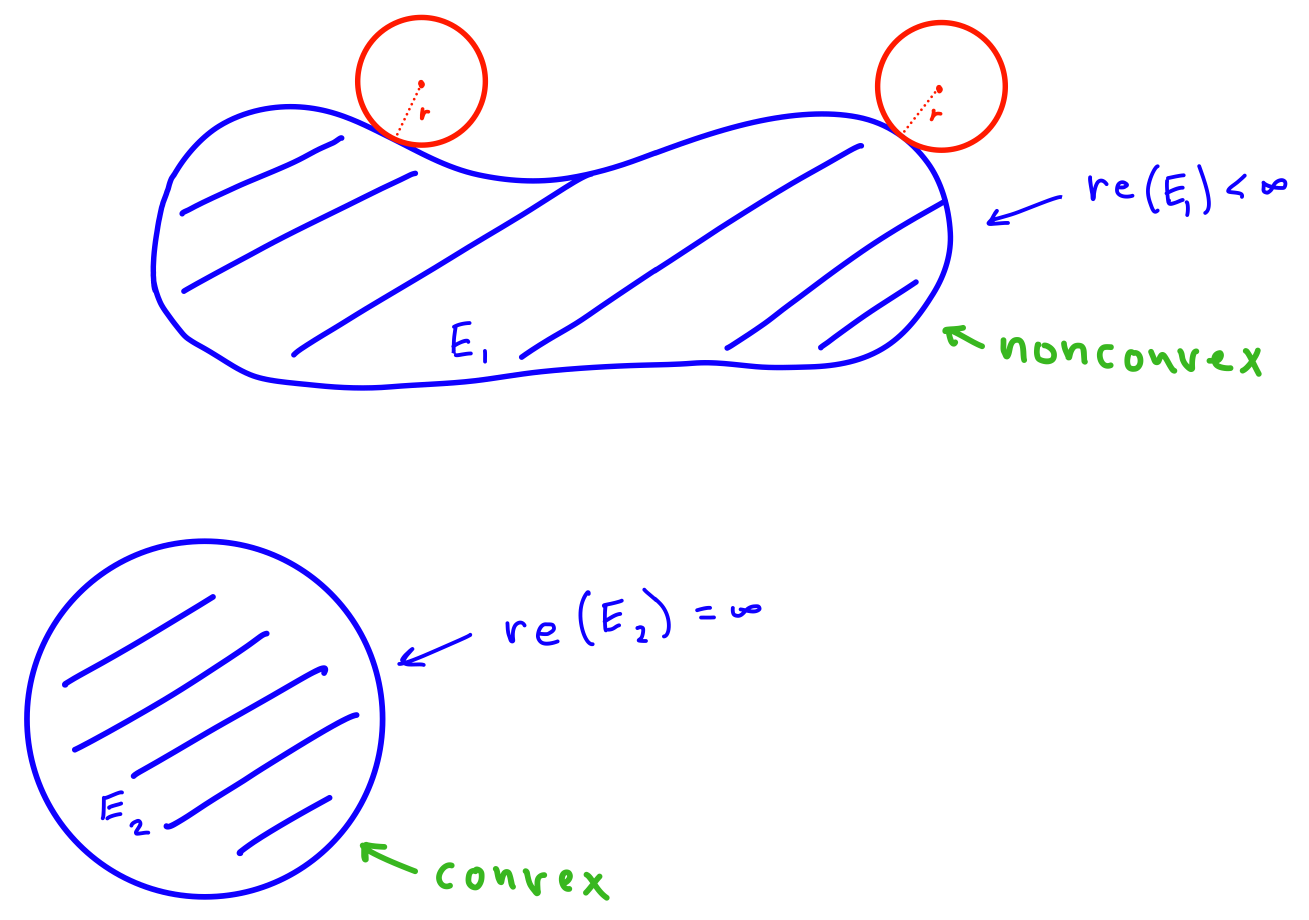}
  \caption{\label{fig:reach-via-unique-closest-points} The reach
    $\re(E_1)$ is bounded by
    $\frac{1}{\sup_{s\in\partial E_1} |\kappa(s)|}$. In the case of
    $E_1$, the point $s$ that maximizes $|\kappa(s)|$ is found on the top, in the negatively curved
    portion of the boundary. On the other hand, $E_2$ is a ball and clearly has infinite reach!}
\end{figure}

\begin{figure}[htp!]
  \centering
  \includegraphics[width=0.75\textwidth]{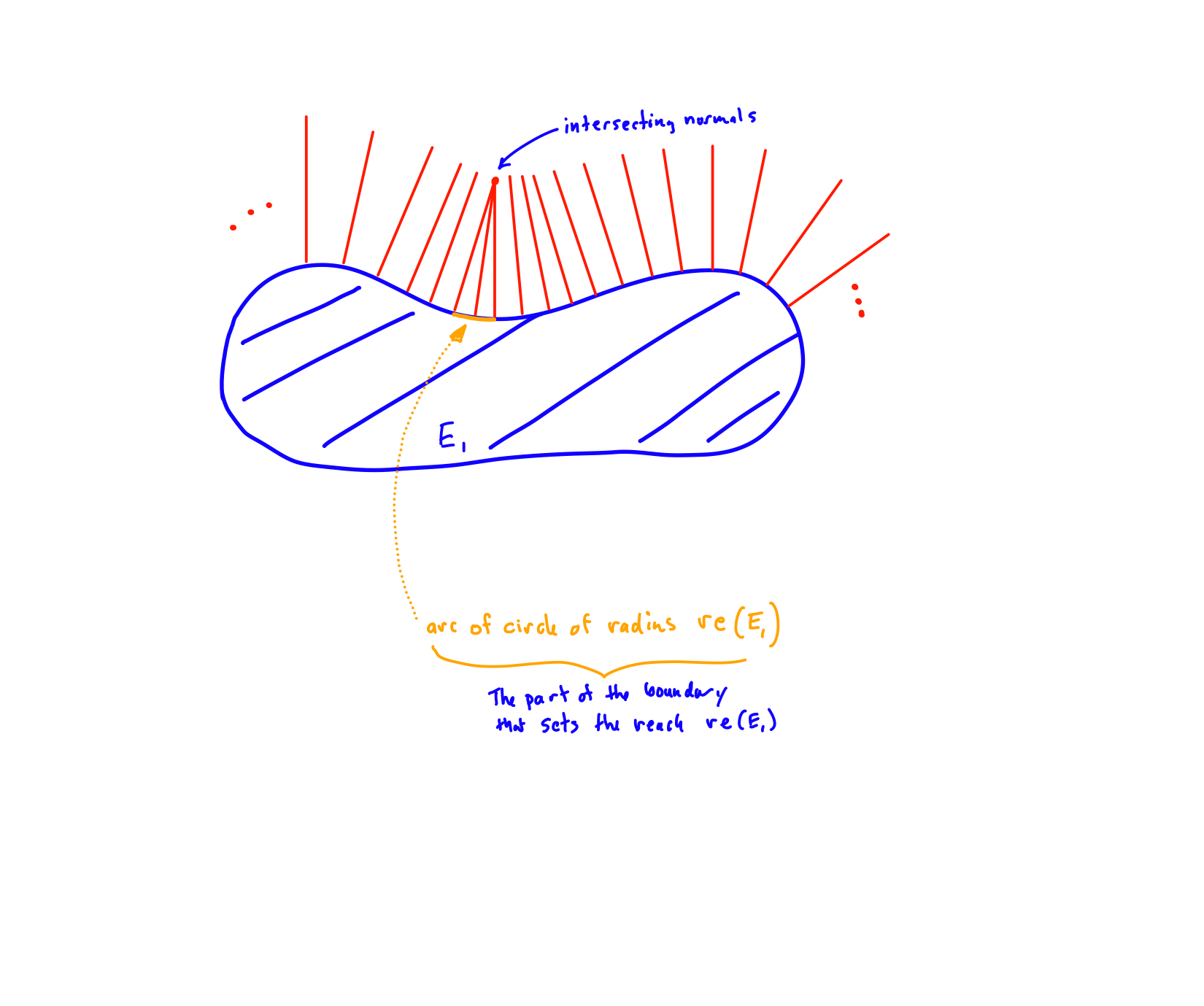}
  \caption{\label{fig:reach-via-intersecting-normals} Flowing along
    the normals, past a distance of $\re(E_1)$, introduces
    singularities into the flow induced map on $\partial E_1$. Up until
    $r=\re(E_1)$, the tube formula discussed in the
    Section~\ref{sec:swept-volumes} is valid.}
\end{figure}

In 1959, in a paper titled ``Curvature Measures'' Federer introduced
the notion of the $reach$ of a set $E$, $\re(E)$, the supremum of distances
from the set $E$ such that every point in $E^c$ whose distance is less than
or equal to $\re(E)$ has a unique closest point in $E$. A bit more succinctly,
\[ \re(E) \equiv \sup \{ r \; | \;  d(x,E) \leq r \text{ implies there is a unique closest point in E to x }\} \]
\begin{tcolorbox}
  An intuitively appealing and, simultaneously, precise, equivalent,
  definition is that the reach of a set is the supremum of the radii
  of balls that can be rolled around $\partial E$ and never touch more
  than one point of $\partial E$. See Figure~\ref{fig:reach-via-unique-closest-points}.
\end{tcolorbox}
The reach is also the infimum of the distance you must travel along a normal 
to find an intersection with another, separate normal to some other point. See
Figure~\ref{fig:reach-via-intersecting-normals}.

\begin{tcolorbox}
  We care about reach because, for a smooth set $E$, any normal flow
  that flows out less than the reach of the set yields a surface whose
  volume is the integral of the expansion factor encountered in
  Section~\ref{sec:normal-higher-dimensional}. In other words, the
  tube formula (the subject of the next section), works for any
  distance $r<\re(E)$\footnote{Actually, the volume of the expanded
    set $E+rB(0,1)$ is correct for all $r \leq \re(E)$ but the
    $n-1$-measure of the set $\partial(E+rB(0,1))$ is not necessarily
    valid for $r = \re(E)$}.
\end{tcolorbox}

\subsection{The Tube Formula for (Smooth) Normal Flow}
\label{sec:swept-volumes}

\begin{figure}[htp!]
  \centering
  \includegraphics[width=0.65\textwidth]{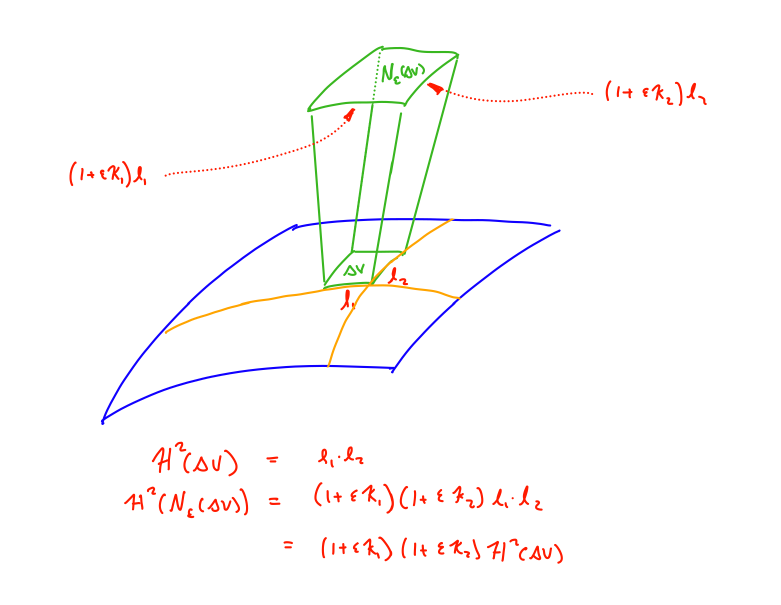}
  \caption{\label{fig:normal-flow-determinent-fig-again} Using the
    principal curvature directions as a basis, the expansion of the
    area is given by the product of the dilation in each direction.}
\end{figure}

Previously, using the simple observations about how lengths of curves
change as we push out along normals, we calculated how the
$2$-dimensional measure of a surface changes when we flow it out along
normals. (See Sections~\ref{sec:1-d-normal-flow} and
\ref{sec:normal-higher-dimensional}.) Figure~\ref{fig:normal-flow-determinent-fig-again},
repeated from Section~\ref{sec:normal-higher-dimensional}, is a
reminder of the result that says that any small piece of the surface at the point $x$,
pushed out along the normals by a distance $\epsilon$, experiences a
fractional change in area given by the product
$(1+\epsilon\kappa_1(x))(1+\epsilon\kappa_2(x))$.
Now suppose that $\Omega \subset\R^3$ that we expand by
$\epsilon < \re(\Omega)$. The change in the area of a boundary as we
move out along the normals is obtained by simply integrating this
product over the boundary: {\small
\begin{eqnarray*}
\mathcal{H}^{2}(\partial(\Omega &+& B_{\epsilon}))\\ &=& \!\int_{\partial \Omega} (1 + \epsilon\kappa_1)(1 + \epsilon\kappa_2) d\mathcal{H}^{2}\\
 &=& \!\int_{\partial \Omega} 1 d\mathcal{H}^{2} + \epsilon \!\int_{\partial \Omega} (\kappa_1 + \kappa_2) d\mathcal{H}^{2}  +  \epsilon^2\!\int_{\partial \Omega} \kappa_1\kappa_2 d \mathcal{H}^{2}\\
 &=&\!\mathcal{H}^{2}(\partial\Omega) + \epsilon\! \int_{\partial \Omega} \underbrace{(\kappa_1 + \kappa_2)}_{\text{ Mean Curvature }} d\mathcal{H}^{2} + \epsilon^2\! \int_{\partial \Omega} \underbrace{\kappa_1\kappa_2}_{\text{\parbox{.5in}{Gaussian Curvature}}} d \mathcal{H}^{2}
\end{eqnarray*}
}
\noindent Using the coarea formula (which, recalling
Remark~\ref{rem:nonlinear-fubini} in Section~\ref{sec:two-examples}, is a nonlinear version of
Fubini's Theorem) we get: 
\begin{eqnarray*}
\mathcal{H}^{3}(\Omega+B_{r}) &=&   \mathcal{H}^{3}(\Omega) + \int_{\epsilon=0}^{\epsilon=r} \mathcal{H}^{2}(\partial(\Omega + B_{\epsilon})) d\epsilon\\
      &=& \mathcal{H}^{3}(\Omega) + r\int_{\partial \Omega} 1 d\mathcal{H}^{2} + \frac{r^2}{2} \int_{\partial \Omega} (\kappa_1 + \kappa_2) d\mathcal{H}^{2}\\ 
      & & +  \frac{r^{3}}{3} \int_{\partial \Omega} \kappa_1\kappa_2 d\mathcal{H}^{2}\\
    & = & a_0 + a_1 r + a_2 r^2 + a_3 r^3
\end{eqnarray*}
where the $a_i$ are integrals of various curvature measures: $a_0$ = volume of $\Omega$, $a_1$ = area of the
boundary $\partial\Omega$, $a_2$ = integral of the mean curvature
over $\partial\Omega$, and $a_3$ = the integral of Gauss curvature over $\partial\Omega$. (Of course
we just saw, in Section~\ref{sec:gauss-bonnet}, that $a_3$ is a topological constant.)

\begin{tcolorbox}
  The formula for higher dimensions follows from integrating
$\Pi_{i=1}^{n-1} (1+\epsilon\kappa_i(x))$ over the boundary
$\partial \Omega$ and yields

\begin{eqnarray*}
\mathcal{H}^{n}(\Omega+B_{r}) &=&   \mathcal{H}^{n}(\Omega) + \int_{\epsilon=0}^{\epsilon=r} \mathcal{H}^{n-1}(\partial(\Omega + B_{\epsilon})) d\epsilon\\
      &=& \mathcal{H}^{n}(\Omega) + r\int_{\partial \Omega} 1 d\mathcal{H}^{n-1} + \frac{r^2}{2} \int_{\partial \Omega} (\sum_{i=1}^{n-1}\kappa_i) d\mathcal{H}^{n-1}\\ 
      & & +  ... + \frac{r^{n}}{n} \int_{\partial \Omega} \Pi_{i=1}^{n-1} \kappa_i d\mathcal{H}^{n-1}\\
    & = & a_0 + a_1 r + a_2 r^2 + ...+ a_n r^n
\end{eqnarray*}

where the $a_i$'s are the result of integrating the various curvatures over $\partial\Omega$.
\end{tcolorbox}

\subsection{Generalization to Convex Bodies}
\label{sec:convex-case-flow}

\begin{figure}[htp!]
  \centering
  \includegraphics[width=0.65\textwidth]{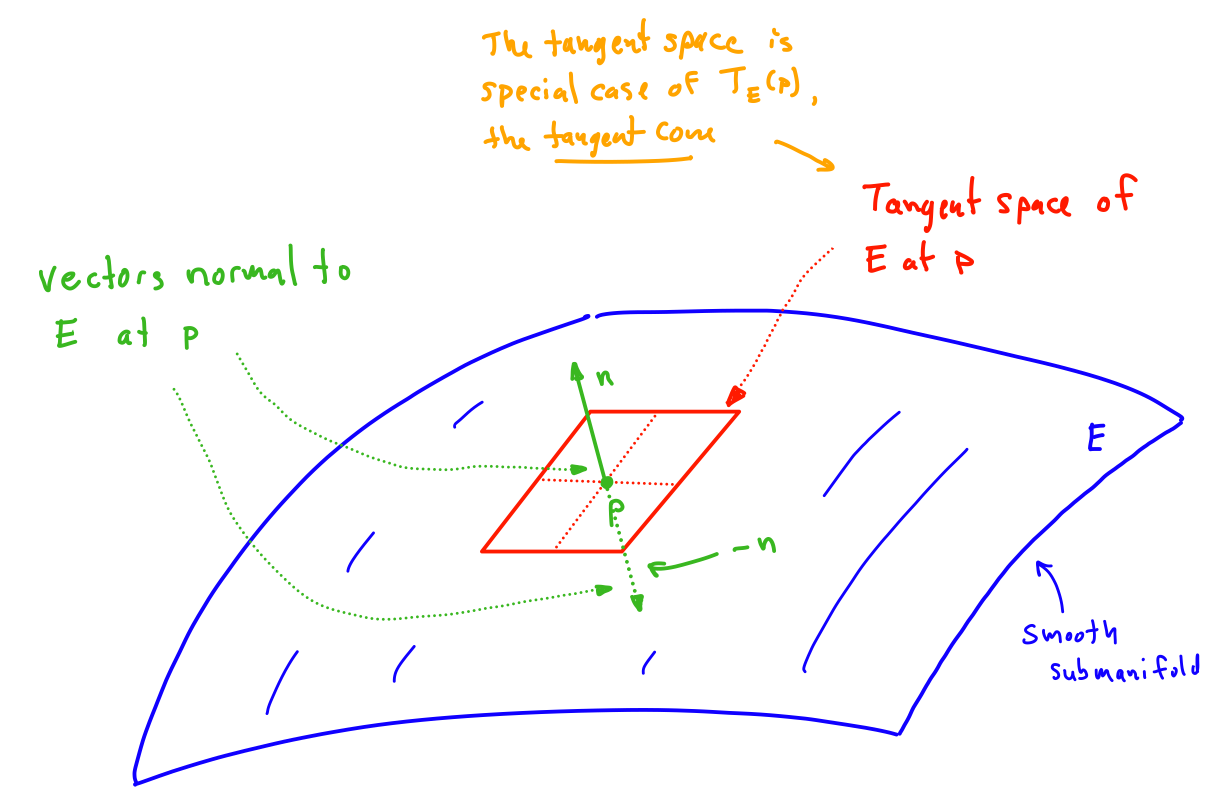}
  \caption{\label{fig:tangent-cones-1}The tangent spaces at points on a smooth manifold are special cases of tangent cones.}
\end{figure}

For a smooth submanifold $E$, we know that the normal vectors at a point $p\in E$ are vectors in
$T^{\perp}_{E}(p)$, the orthogonal complement to
$T_{E}(p)$, the tangent space of $E$ at $p$.
See Figure~\ref{fig:tangent-cones-1}.
In the case that $E$ is not smooth, the ``normal vector'' to
$E$ (or $\partial E$) at a point $p$ turns into a normal cone that can range from a
single point (the 0 vector) to a subspace to an entire half space. To
understand this, we must first understand \textit{tangent cones}, a
generalization of the notion of tangent space.

We say that \textit{C is the cone generated by E} if, to get $C$ we
simply take the union of all the rays from the origin that pass
through some point in E. We say \textit{C is the closed cone generated
  by E} if $C$ is the closure of the union of all the rays from the
origin that pass through some point in $E$. Now one version of the
definition of tangent cone.

\begin{tcolorbox}
$T_E(p)$, the tangent cone of $E$ at $p$ is set of rays from the origin that are,
for all $\epsilon$, in the closed cone generated by the set of
directions $\frac{x-p}{|x-p|}$ obtained from points
$x\in (B(p,\epsilon)\setminus \{p\})\cap E$.  
\end{tcolorbox}
Much more succinctly, defining $\R^+$ to be the set of real numbers in $[0,\infty)$,
\begin{tcolorbox}
  \[T_E(p)\equiv \R^+\cdot\left(\bigcap_n \;\clos\left\{ \frac{x-p}{|x-p|} \; :   x\in (B(p,\frac{1}{n})\setminus \{p\})\cap E \right\}\right)  \]
\end{tcolorbox}
Now we can define the normal cones very simply.
\begin{tcolorbox}
  $N_E(p)$, the normal cone to $E$ at $p$ is the set of vectors $\{n : \langle n, v \rangle \leq 0 \; \forall v\in T_E(p) \}$
\end{tcolorbox}

\begin{figure}[htp!]
  \centering
  \includegraphics[width=0.65\textwidth]{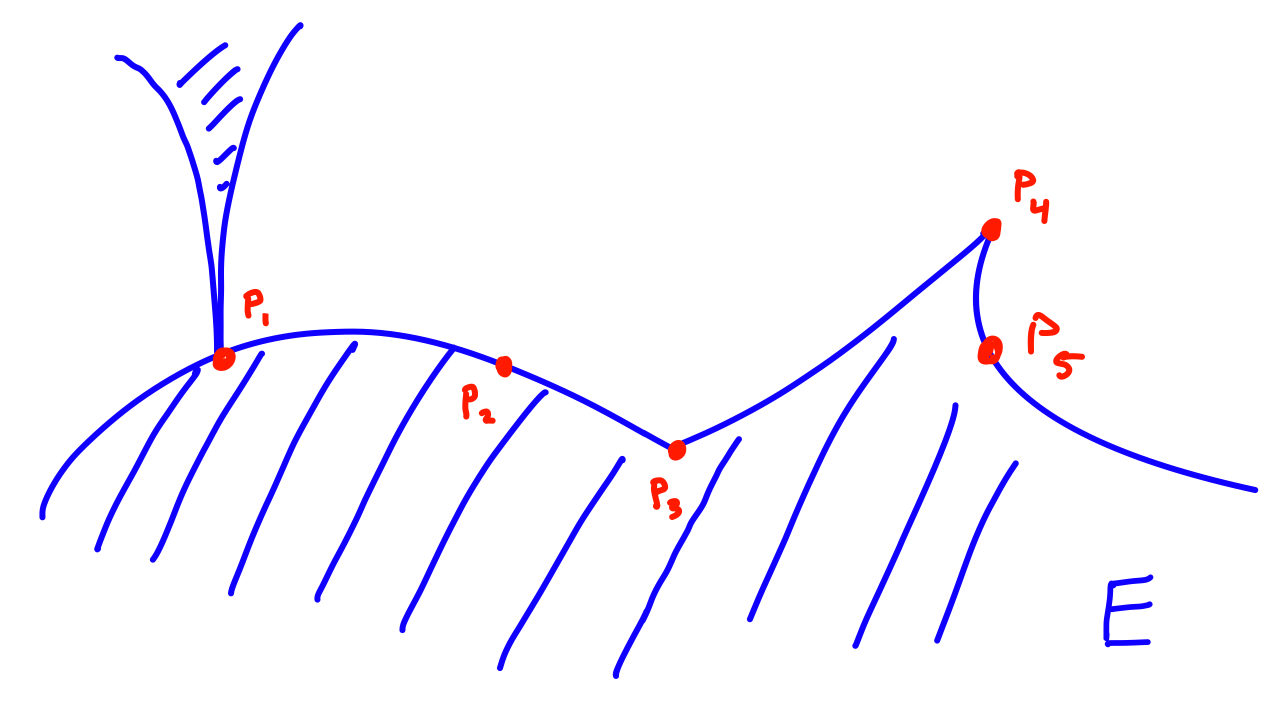}
  \caption{\label{fig:tangent-cones-2}A two dimensional set $E$ whose tangent
    and normal cones will be explored.}
\end{figure}

\begin{figure}[htp!]
  \centering
  \includegraphics[width=0.65\textwidth]{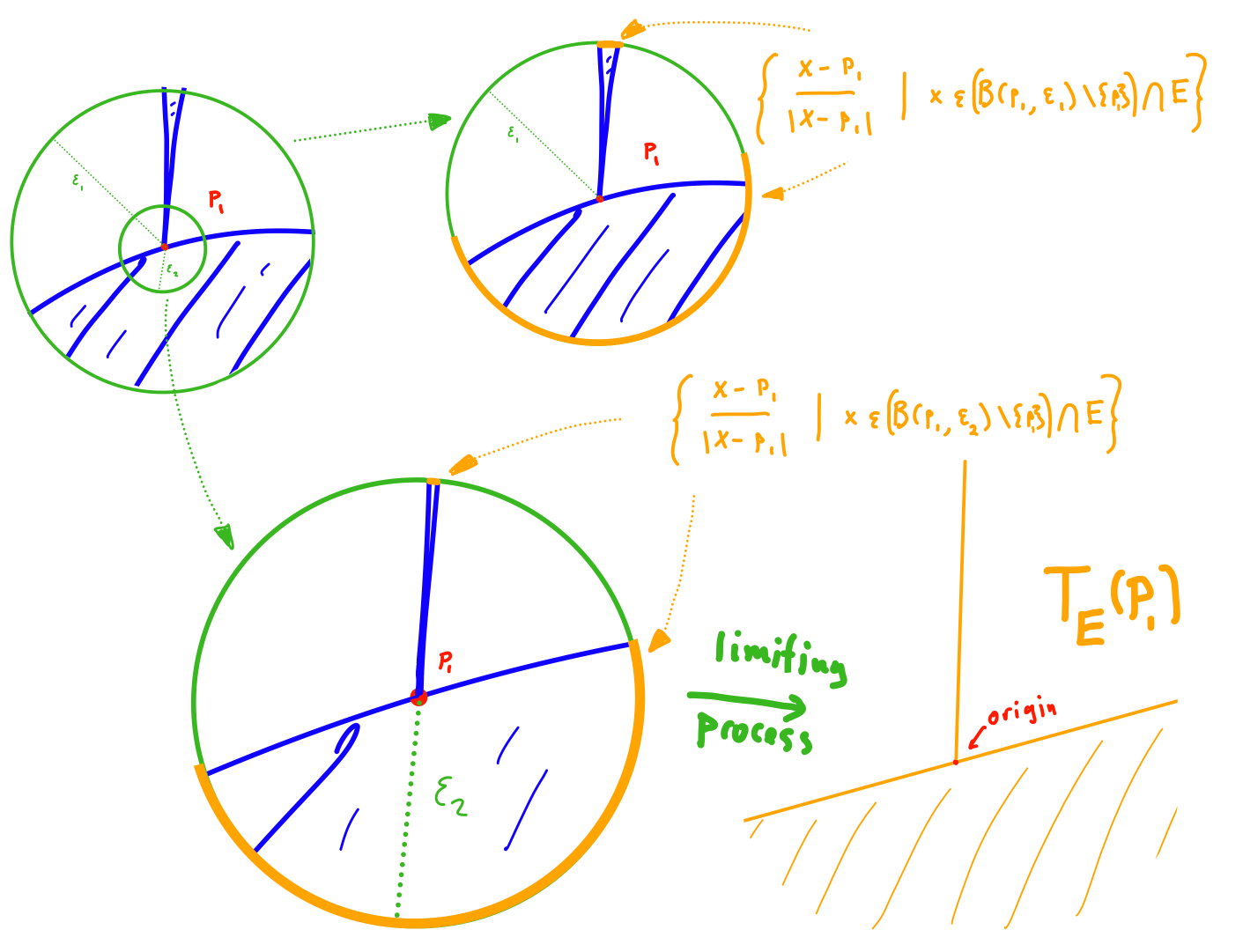}
  \caption{\label{fig:tangent-cones-2-the-construction}The
    construction of the limiting process in the definition of tangent
    cone $T_E(p)$.}
\end{figure}

\begin{figure}[htp!]
  \centering
  \includegraphics[width=0.65\textwidth]{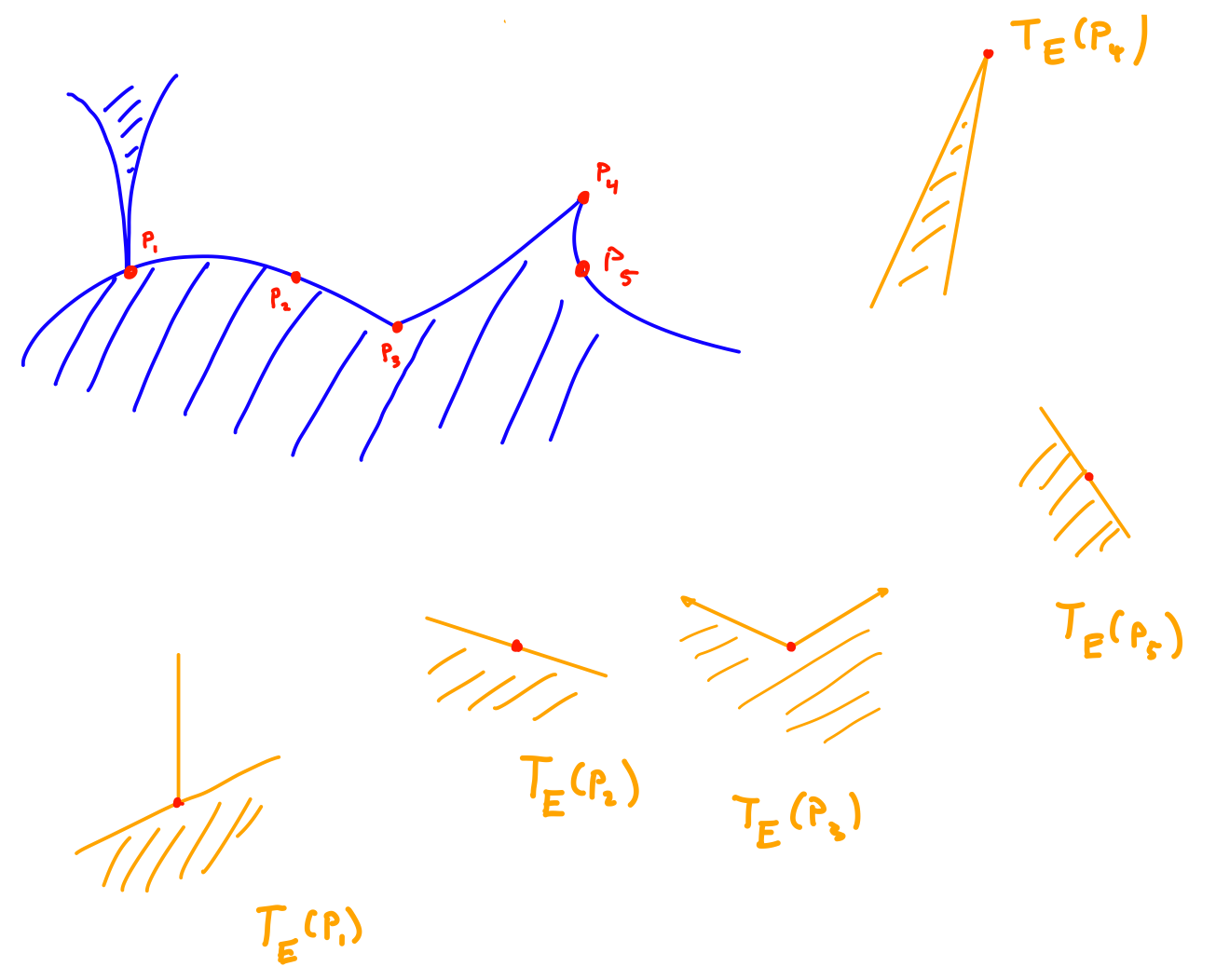}
  \caption{\label{fig:tangent-cones-2-tangent-cones}The tangent cones at $p_1$ - $p_5$  .}
\end{figure}

\begin{figure}[htp!]
  \centering
  \includegraphics[width=0.65\textwidth]{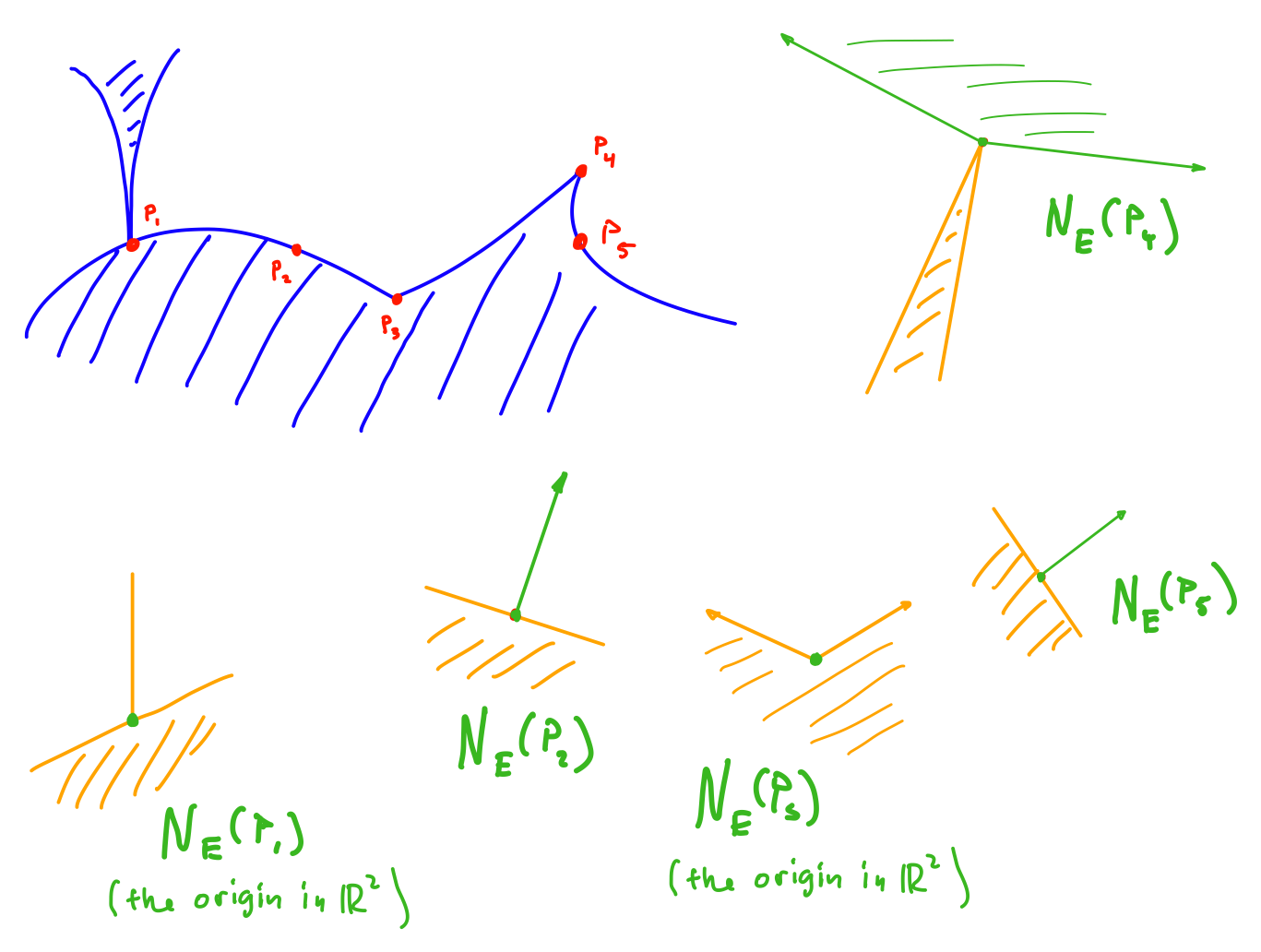}
  \caption{\label{fig:tangent-cones-2-normal-cones}The tangent cones and normal cones at $p_1$ - $p_5$.}
\end{figure}

At this point it will be helpful to study
Figures~\ref{fig:tangent-cones-2}-\ref{fig:tangent-cones-2-normal-cones}
which illustrates what we have said so far in this section.

While there are a huge number of generalization directions we could
take, I decided that a close look at the solid square in $\R^2$ and
the solid cube in $\R^3$ would be a good invitation to further
exploration.

The basic idea for convex sets is that because convex sets need not be
smooth, they can have normal cones which consist of more than one
direction. This leads to the curvatures (the things we integrate to
get volumes of tubes) needing to be generalized to include measures.

To help us look at this a bit more carefully, I give the 
formula for the smooth case in which we are interested in the area
generated by a piece of the boundary of the set $\Omega$.
\begin{tcolorbox}
  Let $N_{\epsilon}^{\partial\Omega}(E)$ denote the flow along the normals,
  for a distance of $\epsilon$, of the set $E\subset\partial\Omega$.  We can
  calculate the $n-1$-measure of this set by integrating
  $\Pi_{i=1}^{n-1} (1+\epsilon\kappa_i(x))$ over
  $E\subset \partial \Omega$ as follows
\begin{eqnarray*}
  \mathcal{H}^{n-1}(N^{\partial\Omega}_{\epsilon}(E))  &=& \!\int_{E\subset\partial \Omega} \Pi_{i=1}^{n-1}(1 + \epsilon\kappa_i) d\Hd^{n-1}\\
                                                       &=& \!\int_{E\subset\partial \Omega} 1 \;d\mathcal{H}^{n-1} + \epsilon \!\int_{E\subset\partial\Omega} \sum_{i=1}^{n-1}\kappa_i \;d\Hd^{n-1}  +  \epsilon^2\!\int_{E\subset\partial \Omega} \sum_{i\neq j}\kappa_i\kappa_j \; d\Hd^{n-1} + \cdots\\
                                                       &\cdots&\! + \epsilon^{n-1}\!\int_{E\subset\partial \Omega} \Pi_{i=1}^{n-1}\kappa_i \; d\Hd^{n-1}
\end{eqnarray*}
\end{tcolorbox}
Thinking about this formula for nonsmooth convex sets
$\Omega$ helps us get the correct generalization.

To avoid the even deeper waters that would lengthen this beyond the
initial look I am giving here, the approach I take here will be to
simply present the measures that replace the usual curvatures and then
discuss the results, leaving the door open for the reader to pose and
try to answer questions that come up.

\subsubsection{The Square}
\label{sec:the-square}

\begin{figure}[htp!]
  \centering
  \includegraphics[width=0.65\textwidth]{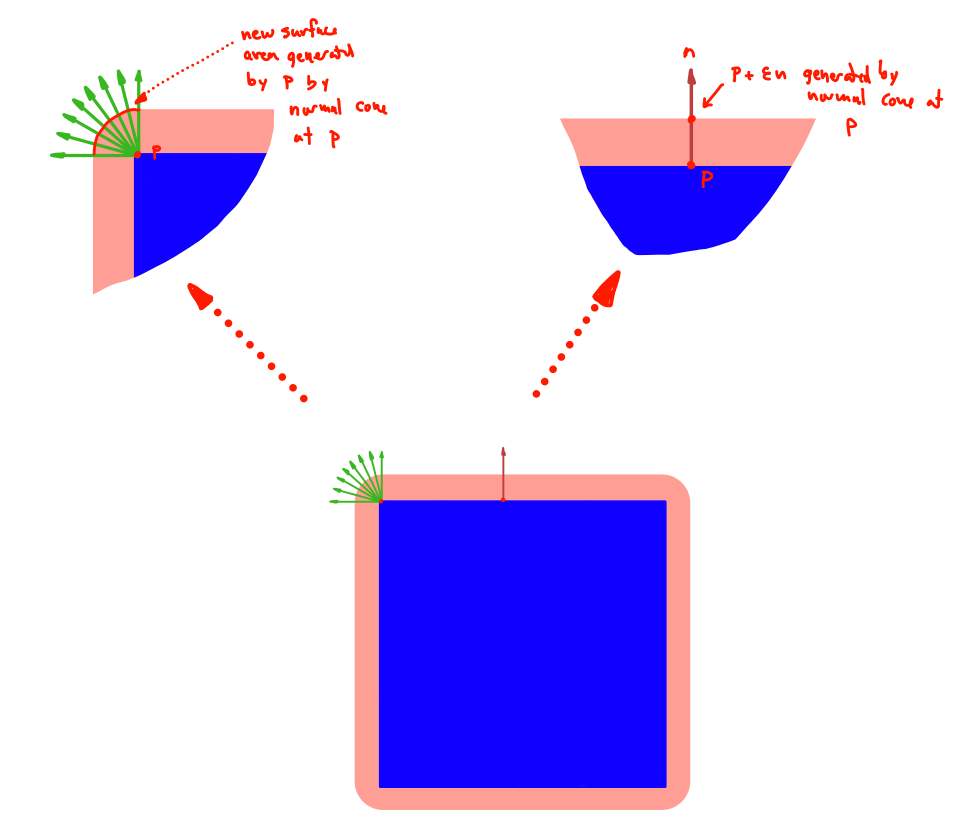}
  \caption{\label{fig:square-expand-details} The boundary generated by
    flowing out along the normal cones a distance of $\epsilon$ now
    calls for measures that are singular with respect to $\Hd^1$. In
    particular, we need point masses (Dirac delta ``functions'') at
    each of the corners of the blue square $S$. Instead of the
    curvature being distributed smoothly across $\partial S$, the
    boundary of $S$, it is concentrated at four points.}
\end{figure}

We begin with the unit square (see Figure~\ref{fig:square-expand-details}).
In that figure, the set we are expanding is the blue square and the formula
for the length of the boundary of the expanded $S$ is given by
\[ \Hd^1(\partial (S + \epsilon B)) = \int_{\partial S} 1 d\Hd^1(x) + \epsilon\int_{\partial S} d\mu(x)\]
where $B = B(0,1)$ and
\begin{eqnarray*}
  \mu &=& \sum_{c\in\text{corners of $S$}} \frac{\pi}{2}\delta(x-c)\\
      &=& \sum_{c\in\text{corners of $S$}} \frac{\pi}{2}\Hd^0\myell\{c\}\\
\end{eqnarray*}
So, in this case the mean curvature weighted $\Hd^1$ measure,
$\kappa\myell\Hd^1 = \kappa \; d\Hd^1$ is replaced by the measure
given by four point masses at each of the corners, each weighted by
$\frac{\pi}{2}$.

If we are just interested in $N_{\epsilon}^{\partial S}(F)$ for some  $F\subset \partial S$, we
 have instead
  \[ \Hd^1(N_{\epsilon}^{\partial S}(F)) = \int_{F} 1 d\Hd^1(x) + \epsilon\int_{F} d\mu(x). \]

\textbf{Exercise}: develop, using the square example for inspiration,
the correct formula for any given convex polygon in $\R^2$. What about
the case in which there are a countably infinite number of corners in
your polygon?

\subsubsection{The Cube}
\label{sec:the-cube}

\begin{figure}[htp!]
  \centering
  \includegraphics[width=0.85\textwidth]{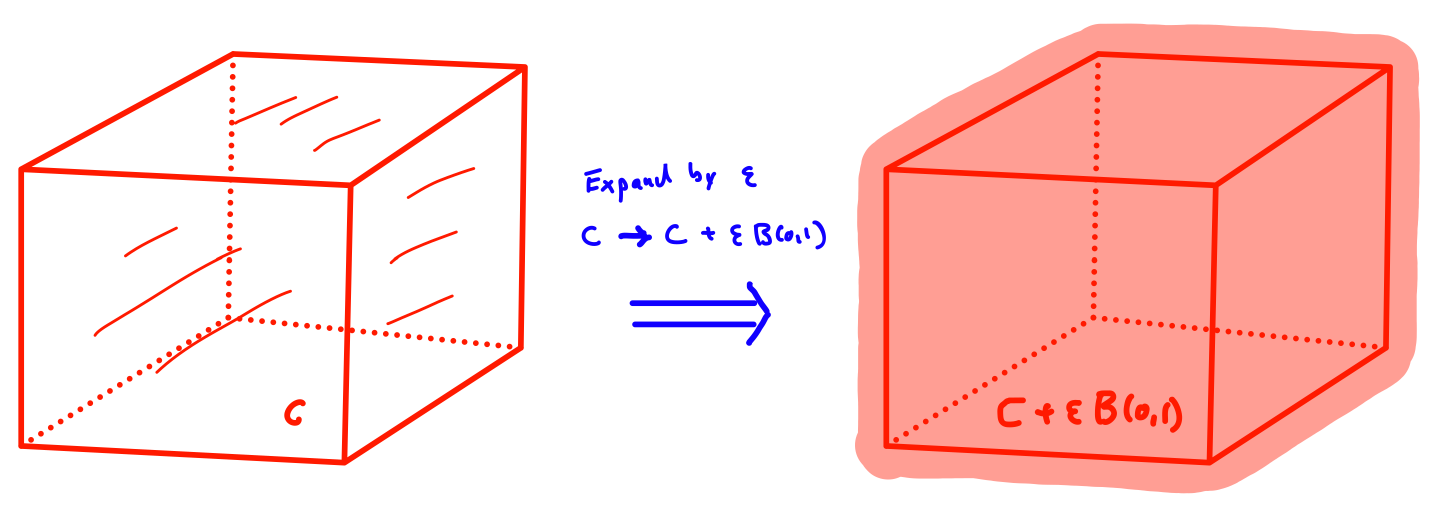}
  \caption{\label{fig:cube-expand} The cube, expanded by $\epsilon$.}
\end{figure}

\begin{figure}[htp!]
  \centering
  \includegraphics[width=0.85\textwidth]{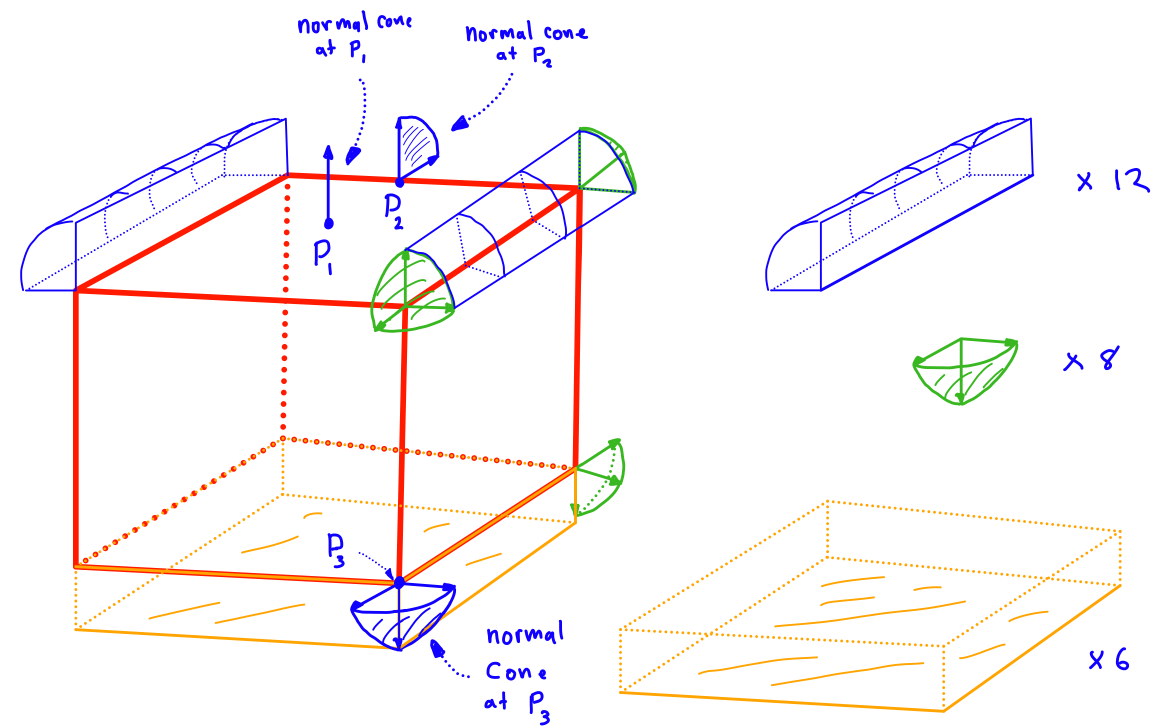}
  \caption{\label{fig:cube-expand-details} The details of the boundary
    and volume expansions. This should help with the justification for
    the formulas given just above. }
\end{figure}

In Figures~\ref{fig:cube-expand} and~\ref{fig:cube-expand-details},
the set we are expanding is the solid unit cube and the formula for
the area of the boundary of the expanded $C$ is given by
\[ \Hd^2(\partial (C + \epsilon B)) = \int_{\partial C} 1 d\Hd^1(x) + \epsilon\int_{\partial C} d\mu_1(x) + \epsilon^2\int_{\partial C} d\mu_2(x) \]
where again $B = B(0,1)$,
\[\mu_1 = \frac{\pi}{2} \Hd^1\myell\text{(Edge set of C) }\]
and
\begin{eqnarray*}
  \mu_2 &=& \sum_{c\in\text{(corners of C)}} \frac{4\pi}{8}\delta(x-c)\\
        &=&  \sum_{c\in\text{(corners of C)}} \frac{4\pi}{8}\Hd^0\myell\{c\}.
\end{eqnarray*}
If we are just interested in $N_{\epsilon}^{\partial C}(F)$ for some  $F\subset \partial C$, we
 have instead
\[ \Hd^1(N_{\epsilon}^{\partial C}(F)) = \int_{F} 1 d\Hd^1(x) + \epsilon\int_{F} d\mu_1(x) + \epsilon^2\int_{F} d\mu_2(x). \]

\textbf{Exercise}: Use what is shown in
Figure~\ref{fig:cube-expand-details} to justify for yourself the two
formulas given for the cube area expansions. What is the reach for the
unit square and unit cube? If $P$ is some convex $3$-dimensional polygon
in $\R^3$ with $N$ sides, what do you need to know about the polygon to
write down the the analogous curvature measures $\mu_1$ (involving
a weighted $\Hd^1$ measure) and $\mu_2$ (involving a weighted $\Hd^0$ measure)?

\newpage

\section{Comments and References for Further Study}
\label{sec:reference-comments}

I begin by will reiterating what I said at the beginning.

These notes are intended to spark an interest in further study of the
topics exposed and begin by seeing the connections between pieces not
always explained in such a way as to make the connections clear. I
have written an informal exposition that will undoubtedly leave
the more precise souls out there uneasy. The solution for them is
easy -- look at the references I highlight in this section and the
bibliography. All of them are at least a bit more precise.

For the rest of the readers, I claim that an informal introduction
such as these notes (which are absolutely much better presented by
someone in a lecture discussion format -- I recommend reading these
notes with someone like that at hand!) will help illuminate pieces of
non-linear analysis that are often not as well motivated or
illustrated as they could be.

Here are notes on references I recommend for deeper studies.

\begin{description}
\item[Milnor] \textit{Topology from the Differentiable Viewpoint}
  \cite{milnor-1965-1} is a beautiful little book (64 pages)
  containing a rich set of explanations of ideas in differential
  topology. I recommend it very highly.
\item[Deimling] I have used \textit{Nonlinear Functional Analysis}
  \cite{deimling-1985-1} for a detailed
  development of Brouwer degree. It is definitely worth having as a
  reference. It used to be available as a paperback from Dover but it
  appears that Springer (the original publisher) has started printing
  it again. You can still purchase the e-copy from Dover for 19\$.
\item[Needham] \textit{Visual Differential Geometry and Forms}
  \cite{needham-2021-visual} is an unusually beautiful book on
  geometry. I recommend it very, very strongly. Needham uses
  intuitions and visual exposition extraordinarily well.
\item[Morgan] Frank Morgan's beautiful \textit{Geometric Measure
    Theory: A Beginners Guide~\cite{morgan-2016-geometric}} is the
  best first look at geometric measure theory. If you read the first
  three chapters, you will get a very good, fairly fast introduction
  to rectifiability. The whole book is worth reading of course, but
  the first 5 chapters is a fast introduction to the geometric measure
  theory approach to minimal surfaces created by Federer and
  Fleming. I traditionally require my students to study (at least) the
  first five chapters, in order to get a good, intuitive grasp of
  the subject. The book is intended as an introduction to Federer's
  tome.
\item[Evans and Gariepy] I learned advanced measure theory from Evans
  and Gariepy's \textit{Measure Theory and Fine Properties of
    Functions~\cite{evans-2025-1}} and I recommend it very
  highly for all the things they cover. While they do cover sets of
  finite perimeter in detail (and this is one very effective way to
  approach important examples of co-dimension-1 rectifiable sets, they
  do not go into the theory of rectifiable sets that are not
  boundaries. But they cover a large amount of relevant material.
\item[Stein] Elias Stein was a master teacher and superb mathematician
  working in harmonic analysis. His \textit{Singular Integrals and
    Differentiability Properties of Functions}~\cite{stein-1970-1} is
  a classic and a model of clear, inspiring exposition. I think that
  everyone should at least read the first chapter to see both the
  contents of that chapter and find out if they feel compelled to
  read/study the rest of the book.
\item[Mattila] \textit{Geometry of Sets and Measures in Euclidean
    Space~\cite{mattila-1999-geometry}} is the standard reference on
  the rectifiable sets and measures approach (as opposed to the
  currents approach) to geometric measure theory and the main place
  harmonic analysis folk learn geometric measure theory. I have
  taught from the book and find it well written and very useful.
\item[Falconer] \textit{The Geometry of Fractal
    Sets~\cite{falconer-1986-geometry}} is a very nice, short (and
  advanced) book packed with information on rectifiability and
  fractals. I recommend it strongly.
\item[Simon] I think Leon Simon's \textit{Introduction to Geometric
    Measure Theory~\cite{simon-2018-introduction}} is now my favorite more advanced book on geometric
  measure theory. You should get the 2018 revision.
\item[Tu] I recently taught from both \textit{An Introduction to
    Manifolds} and \textit{Differential Geometry: Connections,
    Curvature and Characteristic Classes}
  (\cite{tu-an-introduction-to-manifolds-2011},
  \cite{tu-differential-geometry-connections-curvature-and-characteristic-classes-2017})
  and find that they are very well written (and would also work well for
  independent study). In the end, I may slightly prefer
  Boothby's book (also commented on here) but I think that these two
  books should be owned by anyone who wants to master the basics of
  differential geometry.
\item[Guillemin and Pollack] \textit{Differential Topology}
  \cite{guillemin-pollack-differential-topology-1974}. There is a sense
  in which this book is an unfolding of Milnor's little book
  \textit{Topology from the Differentiable Viewpoint}, something
  Guillemin and Pollack even admit to in the preface. Even though I
  have not taught from the book yet, every time I look at it I think
  that doing that would be a fantastic idea!
\item[Kesavan]I like some pieces of \textit{Nonlinear Functional
    Analysis}
  \cite{kesavan-nonlinear-functional-analysis-a-first-course-2022}
  and other pieces, not so much. It is inexpensive and short
  and also perhaps a bit clearer in presentation than average. I do
  recommend having it on hand because it is priced well and for some
  topics, it is quite good.
\item[Avez] I learned higher dimensional calculus (calculus in Banach
  spaces) first from \textit{Differential
    Calculus}\cite{avez-differential-calculus-2020} under the
  influence of John Erdman at Portland State University. John was an
  extraordinary teacher who taught with the Modified Moore Method that
  ambitious students found inspiring. Avez' recommendation (seen as I
  was writing this entry!) is also the reason I finally (in the last
  30 minutes!) took L.C. Young's book (also, now, in this list of
  books that I comment on) off the shelf. That alone would be reason
  enough to stick Avez in this list! The edition of Avez cited here is
  the 2020 Dover republication of the first English language 1986
  edition that I learned from in the 1990's.
\item[Young] L.C. Young's 1980 \textit{Lectures on the Calculus of
    Variations and Optimal Control
    Theory}~\cite{young-Lectures-on-the-calculus-of-variations-and-optimal-control-1980}
  is a gem (as implied by my short notes in Avez). I have read only a
  small part of the book, but that is enough to absolutely guarantee I
  will read the rest. He was Wendell Fleming's advisor at University
  of Wisconsin and Wendell was Bill Allard's advisor at Brown
  university ... and Bill is one of 2 primary people from whom I
  learned pieces of geometric measure theory, (in addition to lots of
  self-study).
\item[Lee] \textit{Introduction to Topological Manifolds},
  \textit{Introduction to Smooth Manifolds}, and \textit{Riemannian
    Manifolds: an Introduction to Curvature} \cite{lee-2000-2},
  \cite{lee-2012-smooth}, and \cite{lee-1997-1} are a trinity of books
  by an exceptional expositor. Every student of differential geometry
  and topology must own all three of these books. The only criticism
  is also a strength -- sometimes the explanations are a bit too long
  because they contain so much detail.
\item[Boothby] \textit{Introduction to Differential Manifolds and
    Riemannian Geometry} \cite{boothby-1975-1} I think this is still
  my favorite text on differential geometry, though I think that the
  fact it was the first text I studied figures into that
  estimation. At any rate, while it is not perfect, and I would not
  recommend studying the subject without Lee's books or Tu's books or
  Needham's book, I still recommend this book strongly. Something I
  can say in it's favor is that all the other options recommended here
  take longer to cover the same topics.
\item[De Lellis] \textit{Rectifiable Sets, Densities and Tangent
    Measures} \cite{de-lellis-2008-rectifiable} is my favorite book on
  things rectifiable even though it is an exposition aimed somewhat
  narrowly at David Preiss' masterful 1987 \textit{Geometry of
    Measures in $\R^n$: distribution, rectifiability and densities}
  and does not cover enough to claim it is a complete course on
  rectifiable sets and measures. On the other hand, there is something
  special about it and the paper it covers. Federer was reputed to
  have said he thought Preiss' paper was the most important
  mathematical paper -- ``in geometric analysis'' was implied, I
  suspect -- of the 20th century.
\item[Federer] For the material in Section~\ref{sec:tubular}, the 1959
  paper \textit{Curvature Measures} \cite{federer-1959-1} by Herbert
  Federer is the definitive source. Highly recommended. Not an easy
  read.
\item[Federer] \textit{Geometric Measure
    Theory~\cite{federer-1969-geometric}} is still the bible on much
  of geometric measure theory. It is recommended as a reference. It is
  not easy to read. Bill Allard was at Brown University while Federer
  was writing the book and read the entire thing, commenting on many
  pieces, all while he was a graduate student. Those that know the
  book cannot help but be impressed by this.
\end{description}

\section{Acknowledgments}
\label{sec:acknowledge}

A friend, Altaa Tumurbaatar (also a former PhD student of mine and
Matt Sottile's) read the entire manuscript and pointed out typos and
places where more clarity was desired. As always, my family and close
friends are the reason I have the space and inspiration needed to
think and write. Special appreciation to Beata (and Oliver, our
Standard Poodle-person and Charlie, our Maine Coon cat-person) for
providing constant love and connection ... and a constant reminder
that flow can be serene and deep at the same time.

\bibliographystyle{plain}
\bibliography{/home/kevin/pCloudDrive/KRV-Home/templates/the_bib}

\begin{thebibliography}{10}

\bibitem{avez-differential-calculus-2020}
A~Avez.
\newblock {\em Differential calculus}.
\newblock Dover Publications, Inc, Mineola, New York, 2020.

\bibitem{boothby-1975-1}
William~M. Boothby.
\newblock {\em An Introduction to Differentiable Manifolds and Riemannian
  Geometry}.
\newblock Academic Press, 1975.

\bibitem{de-lellis-2008-rectifiable}
Camillo De~Lellis.
\newblock {\em Rectifiable sets, densities and tangent measures}.
\newblock European Mathematical Society, 2008.

\bibitem{deimling-1985-1}
Klaus Deimling.
\newblock {\em Nonlinear functional analysis}, volume 478.
\newblock Springer-Verlag Berlin, 1985.
\newblock This was republished by Dover but Springer is printing it again. You
  can still get an inexpensive e-copy from dover.

\bibitem{evans-2025-1}
Lawrence~C Evans and Ronald~F Gariepy.
\newblock {\em Measure theory and fine properties of functions}.
\newblock Chapman and Hall/CRC, 2nd edition, 2025.

\bibitem{falconer-1986-geometry}
Kenneth~J Falconer.
\newblock {\em The geometry of fractal sets}, volume~85.
\newblock Cambridge university press, 1986.

\bibitem{federer-1959-1}
Herbert Federer.
\newblock Curvature measures.
\newblock {\em Transactions of the American Mathematical Society},
  93(3):418--491, 1959.

\bibitem{federer-1969-geometric}
Herbert Federer.
\newblock {\em Geometric Measure Theory.-Reprint of the 1969 Edition}.
\newblock Springer, 1996.

\bibitem{guillemin-pollack-differential-topology-1974}
Victor Guillemin and Alan Pollack.
\newblock {\em Differential Topology}.
\newblock Prentice-Hall, 1974.
\newblock ISBN 0-13-212605-2.

\bibitem{kesavan-nonlinear-functional-analysis-a-first-course-2022}
S.~Kesavan.
\newblock {\em Nonlinear functional analysis : a first course}.
\newblock Texts and Readings in Mathematics ; v.28. Springer, Singapore, 2nd
  ed. edition, 2022.

\bibitem{lee-1997-1}
John~M. Lee.
\newblock {\em Riemannian Manifolds: An Introduction to Curvature}, volume 176
  of {\em Graduate Texts in Mathematics}.
\newblock Springer-Verlag, 1997.
\newblock ISBN 0-387-98322-8.

\bibitem{lee-2000-2}
John~M. Lee.
\newblock {\em Introduction to Topological Manifolds}, volume 202 of {\em
  Graduate Texts in Mathematics}.
\newblock Springer-Verlag, 2000.
\newblock ISBN 0-387-95026-5.

\bibitem{lee-2012-smooth}
John~M. Lee.
\newblock {\em Introduction to Smooth manifolds}.
\newblock Springer, 2012.

\bibitem{mattila-1999-geometry}
Pertti Mattila.
\newblock {\em Geometry of sets and measures in Euclidean spaces: fractals and
  rectifiability}, volume~44.
\newblock Cambridge University Press, 1999.

\bibitem{milnor-1965-1}
John~W. Milnor.
\newblock {\em Topology From The Differentiable Viewpoint}.
\newblock University Press of Virginia, Charlottesville, 1965.
\newblock Eighth printing, 1990.

\bibitem{morgan-2016-geometric}
Frank Morgan.
\newblock {\em {G}eometric {M}easure {T}heory: {A} {B}eginner's {G}uide}.
\newblock Academic Press, 5th edition, 2016.

\bibitem{needham-2021-visual}
Tristan Needham.
\newblock {\em Visual Differential Geometry and Forms: A Mathematical Drama in
  Five Acts}.
\newblock Princeton University Press, 2021.

\bibitem{simon-2018-introduction}
Leon Simon.
\newblock {\em Introduction to Geometric Measure Theory}.
\newblock 2018 Revision of 1984 lectures, 2018.

\bibitem{stein-1970-1}
Elias~M. Stein.
\newblock {\em Singular integrals and differentiability properties of
  functions}.
\newblock Princeton University Press, 1970.

\bibitem{tu-an-introduction-to-manifolds-2011}
Loring~W. Tu.
\newblock {\em An Introduction to Manifolds}.
\newblock Universitext. Springer New York, New York, NY, 2nd ed. 2011. edition,
  2011.

\bibitem{tu-differential-geometry-connections-curvature-and-characteristic-classes-2017}
Loring~W. Tu.
\newblock {\em Differential Geometry : Connections, Curvature, and
  Characteristic Classes}.
\newblock Graduate Texts in Mathematics, 275. Springer International
  Publishing, New York, NY, 1st ed. 2017. edition, 2017.

\bibitem{young-Lectures-on-the-calculus-of-variations-and-optimal-control-1980}
L.~C. Young.
\newblock Lectures on the calculus of variations and optimal control theory,
  1980.

\end{thebibliography}

\end{document}